\documentclass[11pt,a4paper,reqno]{amsart}

\usepackage[left=2.7cm, right=2.7cm, top=2.6cm, bottom=2.6cm]{geometry}
\renewcommand{\baselinestretch}{1.16}
\usepackage[T1]{fontenc}
\usepackage{lmodern}
\usepackage{amsmath,amssymb,amsthm,mathtools}
\usepackage{microtype}
\usepackage{xcolor}

\usepackage[unicode,breaklinks=true,colorlinks=false,
  pdfborder={0 0 0.65},
  linkbordercolor={1 0 0},
  citebordercolor={0 0.6 0},
  urlbordercolor={0 0 1}]{hyperref}
\hypersetup{
  pdftitle={Closed geodesics and the growth of free loop homology},
  pdfauthor={Huagui Duan and Dong Xie},
  pdfkeywords={Closed geodesics, Finsler metrics, free loop spaces, cohomology suspension, Hopf algebras, local coefficients},
  pdfsubject={Finsler closed geodesics and ordinary free loop homology},
  pdfdisplaydoctitle=true}
\allowdisplaybreaks[2]
\numberwithin{equation}{section}

\newtheorem{theorem}{Theorem}[section]
\newtheorem{proposition}[theorem]{Proposition}
\newtheorem{lemma}[theorem]{Lemma}

\newtheorem*{question}{Question}
\theoremstyle{remark}
\newtheorem{remark}[theorem]{Remark}
\theoremstyle{plain}
\newcommand{\Q}{\mathbb Q}
\newcommand{\Z}{\mathbb Z}
\newcommand{\F}{\mathbb F}
\newcommand{\C}{\mathbb C}
\newcommand{\R}{\mathbb R}
\newcommand{\loc}{\mathcal L}
\newcommand{\one}{\mathbf{1}}
\DeclareMathOperator{\Hom}{Hom}
\DeclareMathOperator{\Ext}{Ext}
\DeclareMathOperator{\im}{im}
\newcommand{\doi}[1]{\href{https://doi.org/#1}{doi:#1}}
\newcommand{\arxiv}[1]{\href{https://arxiv.org/abs/#1}{arXiv:#1}}
\newcommand{\PP}{\mathrm{P}}
\newcommand{\QQ}{\mathrm{Q}}
\newcommand{\A}{\mathcal A}
\newcommand{\V}{\mathcal V}
\newcommand{\M}{\mathcal M}
\newcommand{\T}{\mathcal T}
\newcommand{\Tor}{\operatorname{Tor}}
\newcommand{\rank}{\operatorname{rank}}
\newcommand{\gr}{\operatorname{gr}}
\newcommand{\ann}{\operatorname{Ann}}
\newcommand{\cofib}{\operatorname{cofib}}
\newcommand{\id}{\operatorname{id}}
\hypersetup{bookmarksdepth=3}
\newcommand{\resultbookmark}[3][2]{%
  \leavevmode\pdfbookmark[#1]{#2~\ref*{#3}}{result.#3}\ignorespaces}
\newcommand{\proofbookmark}[3][2]{%
  \leavevmode\pdfbookmark[#1]{Proof of #2~\ref*{#3}}{proof.#3}\ignorespaces}
\newcommand{\proofref}[2][2]{\hyperlink{proof.#2.#1}{\ref*{#2}}}

\title[Closed geodesics and free loop homology]%
  {Closed geodesics and the growth of free~loop~homology}
\author{Huagui Duan}
\address{School of Mathematics, Jilin University,
  Changchun, Jilin 130012, The People's Republic of China}
\email{\href{mailto:duanhg@nankai.edu.cn}{duanhg@nankai.edu.cn}}

\author{Dong Xie}
\address{School of Mathematical Sciences, Nankai University,
  Tianjin 300071, The People's Republic of China;
  Centre de recherches math\'ematiques (CRM), Universit\'e de Montr\'eal,
  Montr\'eal, QC H3C 3J7, Canada}
\email{\href{mailto:dong.xie@nankai.edu.cn}{dong.xie@nankai.edu.cn}}

\date{}

\begin{document}

\begin{abstract}
Let \(M\) be a closed connected smooth manifold of dimension at least
two with finite fundamental group. We prove that if \(M\) admits a
Finsler metric with only finitely many distinct prime closed geodesics,
then its universal cover \(\widetilde M\) has the same integral
cohomology ring as a simply connected compact rank-one symmetric space.
Fix a prime \(p\). If \(M\) is simply connected and \(\pi_2(M)\) is
torsion-free, we show that the mod-\(p\) Betti numbers of the free loop
space \(LM\) are unbounded if and only if \(H^*(M;\F_p)\) requires at
least two algebra generators.
For any finite simply connected CW complex \(X\) with torsion-free
\(\pi_2(X)\), we prove that \(H_*(LX;\F_p)\) has polynomial growth
if and only if \(H_*(\Omega X;\F_p)\) does. In fact, both have
polynomial growth whenever
\(\log\bigl(\sum_{j=0}^N b_j(LX;\F_p)\bigr)=O(N^\alpha)\)
for some \(0<\alpha<1\).
\end{abstract}
\maketitle

% Only the title text of each contents entry is an active link.
\begingroup
\hypersetup{linktoc=none,hidelinks}
\let\plaincontentsline\contentsline
\renewcommand{\contentsline}[4]{%
  \def\tocdestination{#4}%
  \plaincontentsline{#1}{#2}{#3}{#4}}
\let\plaintocsection\tocsection
\renewcommand{\tocsection}[3]{%
  \plaintocsection{#1}{#2}{\hyperlink{\tocdestination}{#3}}}
\let\tocsubsection\tocsection
\makeatletter
\def\l@section{\@tocline{1}{2pt plus .5pt}{0pt}{}{\bfseries}}
\makeatother
\tableofcontents
\endgroup

\section{Introduction and main results}\label{sec:intro}

\subsection{Main results}\label{subsec:main-results}
Let \(M\) be a closed connected smooth manifold of dimension at least
two, and let \(F:TM\to[0,\infty)\) be a Finsler metric. We call \(F\)
\emph{reversible} if \(F(x,v)=F(x,-v)\) for every \((x,v)\in TM\),
and \emph{irreversible} otherwise. Every Riemannian metric \(g\)
defines a reversible Finsler metric by \(F(x,v)=\sqrt{g_x(v,v)}\).
For a closed geodesic
\(c:S^1=\mathbb R/\mathbb Z\to M\), its \(m\)-fold iterate is
\(c^m(t)=c(mt)\), where \(m\geq1\). The geodesic \(c\) is called
\emph{prime} if it is not a nontrivial iterate of another closed
geodesic. Two closed geodesics \(c_1\) and \(c_2\) are \emph{distinct}
if no \(s\in S^1\) satisfies \(c_2(t)=c_1(t+s)\) for all \(t\in S^1\).
(We count a closed geodesic and its reverse separately whenever
both are geodesics, even when \(F\) is reversible.)

Lyusternik and Fet proved that every closed Riemannian manifold has a
closed geodesic~\cite{LF,Fet}. Their variational argument
also applies to Finsler metrics. A basic question is whether
every closed Riemannian manifold of dimension at least two carries
infinitely many distinct prime closed geodesics. For recent progress
on this question, see \cite{OpenAI,CDZ,CDZfinite,YiWang}.

The analogous question for irreversible Finsler metrics
has a negative answer.
Katok's construction and Ziller's analysis give irreversible
Finsler metrics with only finitely many distinct prime closed
geodesics on every simply connected compact rank-one symmetric
space (CROSS), namely
the spheres \(S^{n}\), the complex and quaternionic
projective spaces \(\C P^{h}\) and \(\mathbb H P^{h}\), and the
Cayley plane \(\mathbb O P^2\) \cite{Katok,Ziller}.
Naturally one can ask the following question.

\begin{question}
Suppose that a closed connected Finsler manifold \((M,F)\)
of dimension at least two has only finitely many distinct prime closed geodesics.
Must \(\pi_1(M)\) be finite? If so, must the
universal cover \(\widetilde M\) of \(M\) have the same integral
cohomology ring as a simply connected CROSS? More strongly,
must \(\widetilde M\) be diffeomorphic to a simply connected CROSS?
\end{question}

For a topological space \(X\), let \(LX=C^0(S^1,X)\) denote its free
loop space with the compact-open topology. We write \(\Omega_x X\) for
the subspace of loops based at \(x\in X\), or simply \(\Omega X\) when
the base point is understood.
For any field \(\mathbb{K}\), we denote by
\(b_j(X;\mathbb{K})=\dim_{\mathbb{K}}H_j(X;\mathbb{K})\)
the \(j\)-th Betti number of \(X\) over \(\mathbb{K}\).

For a closed smooth manifold \(M\), let \(\Lambda M=H^1(S^1,M)\)
denote its Sobolev free loop space. The inclusion
\(\Lambda M\hookrightarrow LM\) is a homotopy equivalence~\cite[Theorem~1.2.10]{Kli}.
In particular, for any field \(\mathbb K\),
\[
 b_j(\Lambda M;\mathbb K)=b_j(LM;\mathbb K),
       \qquad j\ge0.
\]

Gromoll and Meyer proved that a closed simply connected Riemannian
manifold \(M\) carries infinitely many distinct prime closed geodesics
if the sequence \(\bigl(b_j(LM;\R)\bigr)_{j\ge0}\) is
unbounded~\cite{GM}.
Their argument works over any field~\cite[p.~311]{HV}.
For a closed simply connected Finsler manifold the same
criterion follows from Lu's theorem \cite[Theorem~1.15]{Lu}
applied to the identity isometry.
By \cite{McLean}, a closed Finsler manifold \((M,F)\)
with arbitrary fundamental group has infinitely many distinct
prime closed geodesics if, for some field \(\mathbb{K}\),
the Betti numbers \(b_j(LM;\mathbb{K})\) are unbounded for
\(j>\dim M\).

Suppose first that \(\pi_1(M)\) is infinite. Every nontrivial free
homotopy class contains a length-minimizing closed geodesic. Hence,
if there are only finitely many distinct prime closed geodesics,
every element of \(\pi_1(M)\) is conjugate to a power of one of
finitely many elements. This is property \(\mathrm{bCyc}\) \cite{vPW}.
For the analogous obstruction involving a single cyclic
subgroup, see \cite{Ikenaga} and \cite[Remark~1]{RTgeneric}.

Von Puttkamer and Wu ask whether every infinite finitely presented
group with property \(\mathrm{bCyc}\) is infinite cyclic or infinite
dihedral \cite[Question~B]{vPW}. A positive answer would settle the
infinitude problem for closed Finsler manifolds with infinite
fundamental group. Indeed, since \(\pi_1(M)\) is finitely
presented, property \(\mathrm{bCyc}\) would then imply that \(M\)
has a finite cover with fundamental group \(\Z\).
By the Finsler version
\cite{BJ} of the Bangert--Hingston theorem \cite{BH}, the lifted
metric would have infinitely many distinct prime closed geodesics,
and hence so would the metric on \(M\).
Barnea, Camina, Ershov and Lewis answered von Puttkamer and
Wu's question affirmatively for residually finite groups \cite{BCEL}. Thus every
Finsler metric on \(M\) has infinitely many distinct prime closed geodesics
whenever \(\pi_1(M)\) is infinite and residually finite.

Further infinitude results concern certain connected sums and closed
\(3\)-manifolds with infinite fundamental group \cite{RT3}.
Criteria involving the action of \(\pi_1(M)\) on higher homotopy
groups are given in \cite{SZ}. For Riemannian metrics, see
\cite{Taimanov} when \(\pi_1(M)\) is infinite and solvable,
and \cite{CM} for \(C^\infty\)-generic metrics with
\(b_1(M;\Q)>0\).

Suppose now that \(\pi_1(M)\) is finite. Rademacher and Taimanov
proved that a \(C^4\)-generic Finsler metric on \(M\) has infinitely
many distinct prime closed geodesics \cite{RTgeneric}.

For arbitrary Finsler metrics, we may work on the universal cover
\(\widetilde M\), which is closed and simply connected.
Indeed, if a metric on \(M\) has only finitely many distinct prime
closed geodesics, so does its lift to \(\widetilde M\)
(see Section~\ref{subsec:reduction}).
If \(H^*(\widetilde M;\Q)\) requires at least two algebra generators,
the theorem of Vigu\'e-Poirrier and Sullivan \cite{VS} gives
unbounded Betti numbers \(b_j(L\widetilde M;\Q)\), so every
Finsler metric on \(M\) has infinitely many distinct prime closed geodesics.

It remains to consider the case
\[
 H^*(\widetilde M;\Q)\cong\Q[x]/(x^{h+1}),
 \qquad |x|=d\ge2,\qquad h\ge1,\qquad dh=\dim M.
\]
The rational Betti numbers of \(L\widetilde M\) are then bounded.
The algebra \(H^*(\widetilde M;\F_p)\) is singly generated
for every prime \(p\) if and only if \(\widetilde M\) has the
same integral cohomology ring as a simply connected CROSS
(see the proof of \cite[\mbox{Proposition~2.5\,(iii)}]{FLS}).

We answer the second part of the question above about closed geodesics
in the affirmative.

\begin{theorem}\label{thm:integral}\label{main:A}
\resultbookmark[3]{Theorem}{thm:integral}
Let \(M\) be a closed connected smooth manifold of dimension at least
two with finite fundamental group. If a Finsler metric on \(M\) has
only finitely many distinct prime closed geodesics,
then
\[
       H^*(\widetilde M;\Z)\cong H^*(P;\Z)
\]
as graded rings, where \(\widetilde M\) is the universal cover of
\(M\) and \(P\) is a simply connected CROSS.
\end{theorem}

Theorem~\ref{thm:integral} leaves the first and third parts of the
question open. The integral cohomology condition alone
does not imply that \(\widetilde M\) is diffeomorphic to a
CROSS. For example, Milnor's exotic \(7\)-spheres are
homeomorphic but not diffeomorphic to \(S^7\)
\cite{Milnor1956}. In particular, a positive answer to the last
part of the question would imply that every Finsler metric on
an exotic \(7\)-sphere has infinitely many distinct prime closed geodesics.

For a prime \(p\), let \(g_p(X)\) denote the minimum number
of homogeneous generators of \(H^*(X;\F_p)\) as a unital algebra.
As we show in Section~\ref{subsec:geometric-proofs},
Theorem~\ref{thm:integral} has the following equivalent formulation.
If \(\pi_1(M)\) is finite and \(g_p(\widetilde M)\ge2\) for
some prime \(p\), every Finsler metric on \(M\) has infinitely many
distinct prime closed geodesics.

\begin{remark}\label{rem:unboundedness}
\resultbookmark[3]{Remark}{rem:unboundedness}
Let \(X\) be a finite simply connected CW complex and \(p\)
a prime. According to a conjecture stated by Halperin and
Vigu\'e-Poirrier~\cite[p.~312]{HV}, \(g_p(X)\ge2\)
implies that the mod-\(p\) Betti numbers of \(LX\) are unbounded.
Together with Lu's theorem~\cite[Theorem~1.15]{Lu} and the finite
covering argument in Section~\ref{subsec:reduction}, this implication
would yield Theorem~\ref{main:A}.

Saneblidze states this criterion in
\cite[Theorem~2]{San}. It seems to us, however, that one
step in the proof of Proposition~7 in the expanded version requires
further justification. Indeed, when \(H^*(X;\Q)\) is generated by
one element and \(g_p(X)\ge2\), the argument on p.~16
uses a nonzero class of odd degree in \(H^*(X;\F_p)\).

Consider the smooth quadric \(Q^3\subset\C P^4\)
and take \(p=2\). Its integral cohomology has an additive basis
\(1,x,y,xy\), where \(|x|=2\) and \(x^2=2y\).
Thus \(x\) generates \(H^*(Q^3;\Q)\) as an algebra.
Modulo \(2\), we have \(x^2=0\) and \(y\ne0\), so \(g_2(Q^3)=2\)
even though \(H^{\mathrm{odd}}(Q^3;\F_2)=0\).
The mod-\(2\) Betti numbers of \(LQ^3\) are unbounded
by \cite[\S3.4]{FHT} and \cite[\S4.4]{JM}.

Our proofs of Theorem~\ref{main:A} and Theorem~\ref{main:B}
below do not rely on \cite{San}.
\end{remark}

Fix a prime \(p\) for which \(g_p(\widetilde M)\ge2\), and let
\(r=\min\{j>0:H^j(\widetilde M;\F_p)\ne0\}\).
Halperin and Vigu\'e-Poirrier proved that the sequence
\(b_j(L\widetilde M;\F_p)\) is unbounded if
\(\widetilde M\) is \(\F_p\)-formal or
\(\dim\widetilde M\le p(r-1)\) \cite[Theorem~I]{HV}.
For \(\dim\widetilde M<3(2r-1)\), the same conclusion follows
from the \(A_\infty\)-section criterion of Ndombol and Thomas
\cite[Theorem~A(ii) and the proof of Theorem~C]{NT}.
Jones and McCleary proved unboundedness when
\(H_*(\Omega\widetilde M;\F_p)\) has polynomial growth
\cite[Theorems~1.1 and~1.5 and \S4.4]{JM}.
F\'elix, Halperin and Thomas proved that
\(H_*(\Omega\widetilde M;\F_p)\) has polynomial growth
whenever \(g_p(\widetilde M)=2\) \cite[\S3.4]{FHT}.
For connected sums of two simply connected closed manifolds,
Lambrechts~\cite{Lambrechts} proved that the free loop Betti numbers
are unbounded over any field for which both summands have nonzero
cohomology in intermediate degrees.

The criterion of Jones and McCleary applies, for instance,
when \(\widetilde M\) is a homogeneous space not diffeomorphic
to a CROSS. McCleary and Ziller showed that
\(g_p(\widetilde M)\ge2\) for some prime \(p\) \cite{MZ,MZcorr}.
F\'elix, Halperin and Thomas proved that
\(H_*(\Omega\widetilde M;\F_p)\) has polynomial growth for every
prime \(p\) \cite{FHT}.
Thus the mod-\(p\) Betti numbers of \(L\widetilde M\) are
unbounded for every prime \(p\) with \(g_p(\widetilde M)\ge2\).

The following theorem establishes the conjectured implication
in Remark~\ref{rem:unboundedness} for closed simply connected smooth
manifolds with torsion-free second homotopy group.
In the proof of Theorem~\ref{thm:integral}, we apply this criterion
to \(\widetilde M\) after ruling out torsion in \(\pi_2(\widetilde M)\).

\begin{theorem}\label{thm:ordinary}\label{main:B}
\resultbookmark[3]{Theorem}{thm:ordinary}
Let \(M\) be a closed simply connected smooth manifold such that
\(\pi_2(M)\) is torsion-free. For every prime \(p\),
the following statements are equivalent.
\begin{enumerate}
\renewcommand{\theenumi}{\roman{enumi}}
\renewcommand{\labelenumi}{\textup{(\theenumi)}}
\item\label{itm:ordinary-generators} \(g_p(M)\ge2\).
\item\label{itm:ordinary-betti} \(\sup_{j\ge0}b_j(LM;\F_p)=\infty\).
\end{enumerate}
\end{theorem}

The implication from~(\ref{itm:ordinary-betti})
to~(\ref{itm:ordinary-generators}) holds without any restriction on
\(\pi_2(M)\), as shown by Halperin and Vigu\'e-Poirrier
\cite[p.~312, Remark]{HV}.

The argument of Jones and McCleary~\cite[\S4.4]{JM}
reduces the proof of \(\textup{(\ref{itm:ordinary-generators})}
\Rightarrow\textup{(\ref{itm:ordinary-betti})}\) to showing that
boundedness of the mod-\(p\) Betti numbers of \(LM\) implies
polynomial growth of \(H_*(\Omega M;\F_p)\).
More generally, one may ask how the growth of free loop
homology compares with that of based loop homology.

In 1984, Vigu\'e-Poirrier~\cite[p.~415]{VPgrowth}
conjectured that for a simply connected CW complex \(X\) with
rational homology of finite type, the cumulative rational Betti
numbers of \(LX\) grow exponentially if and only if those of
\(\Omega X\) do. Guo, Huang, J.~Liu and Y.~Liu
recently proved this conjecture in a stronger form~\cite[Theorem~A]{GHLL}.
If either sequence grows at most exponentially, the logarithms
of the \(N\)-th terms of the two sequences differ by \(o(N)\).

We now consider polynomial growth over \(\F_p\).
A space \(Y\) is of \emph{finite type} over a field \(\mathbb K\)
if \(H_j(Y;\mathbb K)\) is finite-dimensional for every \(j\ge0\).
Fix a prime \(p\). For \(Y\) of finite type over \(\F_p\) and
each integer \(N\ge0\), put
\begin{equation}\label{eq:sums}
 B_Y(N)\mathrel{\coloneqq}\sum_{j=0}^N b_j(Y;\F_p).
\end{equation}
We say that \(H_*(Y;\F_p)\) has polynomial growth if \(B_Y\) is
polynomially bounded, i.e., if \(B_Y(N)=O((1+N)^a)\) for some \(a\ge0\).

For a finite simply connected CW complex \(X\), the Serre
spectral sequence of the evaluation fibration
\(\Omega X\to LX\to X\) shows that \(B_{LX}\) is polynomially
bounded whenever \(B_{\Omega X}\) is (see~\eqref{eq:evaluation}).
In the proof of Theorem~\ref{main:B}, we use the converse
when \(\pi_2(X)\) is torsion-free. In fact, for such \(X\)
we prove that \(B_{\Omega X}\)
is polynomially bounded even under the weaker assumption that
\(\log B_{LX}(N)=O(N^\alpha)\) for some \(0<\alpha<1\).

\begin{theorem}\label{main}
\resultbookmark[3]{Theorem}{main}
Let \(X\) be a finite simply connected CW complex
such that \(\pi_2(X)\) is torsion-free.
For every prime \(p\), the following statements are equivalent.
\begin{enumerate}
\renewcommand{\theenumi}{\roman{enumi}}
\renewcommand{\labelenumi}{\textup{(\theenumi)}}
\item\label{itm:based-growth} \(B_{\Omega X}\) is polynomially bounded.
\item\label{itm:free-growth} \(B_{LX}\) is polynomially bounded.
\item\label{itm:log-growth} \(\log B_{LX}(N)=O(N^\alpha)\) for some \(0<\alpha<1\).
\end{enumerate}
\end{theorem}

\begin{remark}\label{rem:loop-growth}
\resultbookmark[3]{Remark}{rem:loop-growth}
For \(X\) and \(p\) as in Theorem~\ref{main}, either
\(B_{\Omega X}\) and \(B_{LX}\) are both polynomially bounded, or
\[
 \limsup_{j\to\infty}
       \frac{b_j(LX;\F_p)}{\exp(cj^\alpha)}=\infty
       \qquad\text{for every \(0<\alpha<1\) and \(c>0\).}
\]
If the second alternative fails, then
\(b_j(LX;\F_p)=O(\exp(cj^\alpha))\) for
some \(0<\alpha<1\) and \(c>0\).
Thus \(B_{LX}(N)=O((N+1)\exp(cN^\alpha))\), so
\(\log B_{LX}(N)=O(N^\alpha)\).
By Theorem~\ref{main}, both \(B_{\Omega X}\) and \(B_{LX}\)
are then polynomially bounded.

The rational analogue of Theorem~\ref{main} holds for every
finite simply connected CW complex \(X\), without any restriction
on \(\pi_2(X)\)~\cite[Corollary~1.1 and \S7.1]{GHLL}.
\end{remark}

\begin{remark}\label{rem:primitive-growth}
\resultbookmark[3]{Remark}{rem:primitive-growth}
Let \(X\) be a finite simply connected CW complex and \(p\)
a prime. Suppose that \(H_*(\Omega X;\F_p)\) does not have polynomial
growth. F\'elix, Halperin and Thomas~\cite[p.~26]{FHT} conjectured
that its primitive subspace then grows exponentially.
For \(2\)-connected \(X\), Proposition~\ref{three} shows that the
cumulative dimensions of this subspace are not polynomially bounded.
We use this weaker conclusion in the proof of Theorem~\ref{main}.
\end{remark}

\subsection{Outline of the proofs}\label{subsec:outline}

We now outline the proofs of our main results in five steps.
In the first two steps, we reduce Theorems~\ref{thm:integral}
and~\ref{thm:ordinary} to Theorem~\ref{main}.
To apply Theorem~\ref{thm:ordinary} to \(\widetilde M\),
we must rule out torsion in \(\pi_2(\widetilde M)\), which rational
cohomology does not detect.

In Steps~3--5 we prove Theorem~\ref{main}.
The main difficulty is to deduce \textup{(\ref{itm:based-growth})}
from \textup{(\ref{itm:log-growth})}. After reducing to the
\(2\)-connected case, we fix a minimal set of homogeneous algebra
generators of \(H^*(\Omega X;\F_p)\). We first obtain a polynomial
bound on the number of generators of degree at most \(N\).
We then use the finite depth of \(H_*(\Omega X;\F_p)\) to
show that only \(O(\log N)\) of these generators have
degrees in \((N/2,N]\).

\medskip
\noindent\emph{Step~1. Torsion in \(\pi_2(\widetilde M)\).}
\medskip

Under the hypotheses of Theorem~\ref{thm:integral}, the
lifted metric on \(\widetilde M\) has only finitely many distinct
prime closed geodesics (Section~\ref{subsec:reduction}).
By Lu's theorem \cite[Theorem~1.15]{Lu}, the Betti numbers
of \(L\widetilde M\) are bounded over every field.
The theorem of Vigu\'e-Poirrier and Sullivan~\cite{VS} then implies that
\(H^*(\widetilde M;\Q)\) is generated by a single class of degree \(d\).
By the Hurewicz theorem, \(\pi_2(\widetilde M)\)
is finite for \(d>2\) and has rank one for \(d=2\).

Suppose first that \(d>2\) and \(\pi_2(\widetilde M)\ne0\).
Choose a prime \(p\) dividing \(|\pi_2(\widetilde M)|\)
and a nonzero class \(a\in H^2(\widetilde M;\F_p)\).
The associated rank-one complex local system \(\loc_a\) on
\((\Lambda\widetilde M)_{S^1}\) is trivial on the Borel construction
of a small invariant neighborhood of each nonconstant critical orbit
(Lemma~\ref{lem:character}).
Hence the twisted and untwisted Morse numbers agree.
The Morse inequalities and iteration estimates
then give the same alternating average for the twisted and
untwisted equivariant Betti numbers of \((\Lambda\widetilde M,\widetilde M)\)
(Proposition~\ref{prop:morse}).
For \(\loc_a\) the average is \(-\chi(\widetilde M)/2\), while Rademacher's
calculation \cite{RadM} gives a strictly larger value for the constant
system (see \eqref{eq:slope}). Hence \(\pi_2(\widetilde M)=0\)
(Theorem~\ref{thm:main}).

When \(d=2\), Rademacher's formula gives precisely
\(-\chi(\widetilde M)/2\), so the comparison yields no contradiction.
Write \(\pi_2(\widetilde M)\cong\Z\oplus T\) with \(T\) finite.
A primitive class \(e\) in \(H^2(\widetilde M;\Z)\)
determines an infinite cyclic cover \(\overline{L\widetilde M}\to L\widetilde M\)
with \(\pi_1(\overline{L\widetilde M})\cong T\).
If \(T\ne0\), choose a prime divisor \(p\) of \(|T|\) and a surjection
\(\chi\colon T\twoheadrightarrow\langle\zeta_p\rangle\), where
\(\zeta_p\) is a primitive \(p\)-th root of unity.
The character \(\chi\) defines a rank-one local system on \(\overline{L\widetilde M}\)
over \(\mathcal O=\Z_p[\zeta_p]\), where \(\Z_p\)
denotes the \(p\)-adic integers.
The twisted homology is torsion over \(\mathcal O\) by
\eqref{eq:annihilation49}, whereas \(H_j(\overline{L\widetilde M};\mathcal O)\)
has rank \(b_j(\overline{L\widetilde M};\Q)\).

The twisted and constant systems both reduce modulo
\(\zeta_p-1\) to the constant system \(\F_p\).
For either system, each cyclic torsion summand in degree
\(k\) contributes \(1\) to both \(b_k(\overline{L\widetilde M};\F_p)\) and
\(b_{k+1}(\overline{L\widetilde M};\F_p)\).
For \(k<2N\) these contributions cancel in the alternating sum
through degree \(2N\).
Since the rational homology of \(\overline{L\widetilde M}\) is concentrated in even
degrees, \eqref{eq:ranks49} and \eqref{eq:tworeductions49} give
\[
 b_{2N}(\overline{L\widetilde M};\F_p)\ge\sum_{j=0}^N b_{2j}(\overline{L\widetilde M};\Q)\ge N+1.
\]
By \eqref{eq:cover-betti}, \(b_{2N}(L\widetilde M;\F_p)\) also
grows at least linearly in \(N\) (Proposition~\ref{thm:cover49}).
This contradicts Lu's theorem, so \(T=0\).

\medskip
\noindent\emph{Step~2. Reduction to Theorem~\ref{main}.}
\medskip

By Step~1, \(\pi_2(\widetilde M)\) is torsion-free.
Lu's theorem and Theorem~\ref{thm:ordinary} now give
\(g_p(\widetilde M)=1\) for every prime \(p\), which implies
Theorem~\proofref[3]{thm:integral} (see Section~\ref{subsec:geometric-proofs}).

It remains to deduce the implication \(\textup{(\ref{itm:ordinary-generators})}\Rightarrow
\textup{(\ref{itm:ordinary-betti})}\) in Theorem~\proofref[3]{thm:ordinary}
from Theorem~\ref{main}.
Suppose that the mod-\(p\) Betti numbers of \(LM\) are bounded.
We have \(B_{LM}(N)=O(N+1)\), so Theorem~\ref{main} gives polynomial growth of \(H_*(\Omega M;\F_p)\).
The argument of Jones and McCleary \cite[\S4.4]{JM}
then rules out \(g_p(M)\ge2\).

\medskip
\noindent\emph{Step~3. Passage to the \(2\)-connected case.}
\medskip

In Theorem~\ref{main}, the implications
\(\textup{(\ref{itm:based-growth})}\Rightarrow
\textup{(\ref{itm:free-growth})}\Rightarrow
\textup{(\ref{itm:log-growth})}\) follow from \eqref{eq:evaluation}
and the definition of polynomial growth.
To prove \(\textup{(\ref{itm:log-growth})}\Rightarrow
\textup{(\ref{itm:based-growth})}\),
we apply the cyclic cover construction of Step~1 to \(LX\).
If \(\pi_2(X)\ne0\), choose a primitive class \(e\in H^2(X;\Z)\).
Besides the infinite cyclic cover \(\overline{LX}\to LX\), the class \(e\)
determines a principal circle bundle \(E\to X\).
The free loop space \(LE\) fits into a fibration \(S^1\to LE\to \overline{LX}\).

By \eqref{eq:circle-lower9} and \eqref{eq:basedcircle}
in Theorem~\ref{thm:circle-loop-comparison9},
condition~(\ref{itm:log-growth}) passes from \(X\) to \(E\)
and condition~(\ref{itm:based-growth}) from \(E\) to \(X\).
The space \(E\) is simply connected, and \(\pi_2(E)\) is free abelian
of rank one less than that of \(\pi_2(X)\).
Iterating this construction reduces the proof to
the \(2\)-connected case (Section~\ref{subsec:main-reduction}).

\medskip
\noindent\emph{Step~4. A polynomial bound on the number of generators.}
\medskip

\textup{(\ref{itm:log-growth})}. Let \(Q_{\Omega X}(N)\) count
the chosen generators of \(H^*(\Omega X;\F_p)\) in degrees \(\le N\).
By duality, \(Q_{\Omega X}(N)\) is also the total dimension
of the primitive subspace of \(H_*(\Omega X;\F_p)\) in degrees
at most \(N\) (see Section~\ref{sssec:borel}).
For \(d\ge3\), the number of generators in degree \(d\) equals
the rank \(r(d)\) plus the nullity of the double cohomology
suspension on indecomposables (see~\eqref{eq:rank-kernel}).

Fix \(d\ge3\) with \(r=r(d)>0\) and choose \(y_1,\ldots,y_r\in H^d(\Omega X;\F_p)\)
whose images under the double cohomology suspension are linearly
independent.
The \(2^r\) squarefree products of the \(y_i\) are also
linearly independent.
If the \(y_i\) extended to \(LX\), we would have
\(2^r\le B_{LX}(dr)\).

To estimate \(r\) without assuming such extensions, we use
a filtration of local systems of cochain complexes on \(X\).
The initial stage is \(x\mapsto C^*(\Omega_x X;\F_p)\), whose
global sections compute \(H^*(LX;\F_p)\) (Section~\ref{subsec:sections}).
At the final stage, each squarefree product determines a
section with \(r\) tensor factors.
The \(i\)-th factor corresponds to \(y_i\) if \(y_i\) occurs
in the product and to \(1\) otherwise.
At the base point we choose a lift of each factor to \(C^*(\Omega X;\F_p)\).

The classes of these \(2^r\) sections lift to stage
\(\min(n,r)\) of the filtration, where \(n=\dim X\) (Lemma~\ref{lift}).
For a CW model of \(X\) with a single vertex, the \(n\)-skeleton
of \(X^r\) lies in the union of the coordinate subspaces on which
at most \(n\) coordinates vary.
We use the original sections in the varying coordinates and
the chosen lifts in those fixed at the base point.
The resulting sections are compatible up to coherent homotopy and
define a section on the union. Pulling it back along a cellular
approximation to the diagonal \(X\to X^r\) gives the required lift.

The \(2^r\) lifted classes have degree at most \(dr\) and are
linearly independent (Section~\ref{subsec:independence}).
The initial stage and at most \(n\) successive filtration quotients
give the estimate
\[
 2^r\le B_{LX}(dr)\bigl(1+rB_{\Omega X}(d-1)\bigr)^n
 \le B_{LX}(dr)\exp\bigl(O(d)\bigr)
\]
(see Proposition~\ref{prop:double}). The last inequality uses
\eqref{eq:based-exponential} and \(r\le B_{\Omega X}(d)\).
Taking logarithms and applying \textup{(\ref{itm:log-growth})},
we obtain \(r\le C_1d+C_2(dr)^\alpha\).
Since \(\alpha<1\), \(r(d)\) is polynomially bounded.

Together with the kernel estimates of Section~\ref{sec:susp},
this gives \eqref{eq:generator-recursion}, which bounds
\(Q_{\Omega X}(N+1)\) in terms of values \(Q_{\Omega X}(N')\)
with \(N'\le1+N/2\).
Induction on dyadic intervals then yields a polynomial
bound on \(Q_{\Omega X}\) (Proposition~\ref{two}).

\medskip
\noindent\emph{Step~5. Polynomial growth of based loop homology.}
\medskip

The upper bound for \(B_{\Omega X}(N)\) in
\eqref{eq:generator-count} is exponential in \(Q_{\Omega X}(N)\),
so Step~4 does not immediately give condition~(\ref{itm:based-growth}).
We use the finite depth of \(H_*=H_*(\Omega X;\F_p)\)
to bound the number of generators with degrees in \((N/2,N]\).

Fix a nonzero class \([\phi]\in\Ext_{H_*}^*(\F_p,H_*)\).
By Lemma~\ref{ext}, its image remains nonzero after changing
coefficients to a fixed finite-dimensional Hopf quotient \(A_*(N_0)\).
For \(N>2N_0\), the map \(H_*\to A_*(N_0)\) factors through
the Hopf quotient \(A_*(N)\).

For each Borel generator \(x_\ell\) of \(H^*(\Omega X;\F_p)\)
with \(N/2<|x_\ell|\le N\), let \(\xi_\ell\in A_*(N)\) be its
dual basis element as in Section~\ref{subsec:quotients}.
The squarefree products of the \(\xi_\ell\) are linearly independent
in \(A_*(N)\). They act by right multiplication on the graded
subspace \(M(N)\subseteq\Ext_{H_*}^*(\F_p,A_*(N))\) defined in
Section~\ref{subsec:finite-depth}. This subspace contains the image
of \([\phi]\).
By Step~4, \eqref{eq:top-degree} and Lemma~\ref{lem:ext-dimension},
\(\dim M(N)\) is polynomially bounded.

Suppose there are more than \(C\log N\) such generators, with \(C\)
sufficiently large. We can then partition the
\(\xi_\ell\) into a fixed number of sets, each giving more than
\(\dim\operatorname{End}_{\F_p}(M(N))\) squarefree products of
positive even degree. Within each set, the induced endomorphisms
are linearly dependent. Thus a nonzero linear combination of the
products in each set annihilates \(M(N)\). Since the action is graded,
we may take these combinations to be homogeneous.
The Koszul argument in Section~\ref{subsec:koszul} then forces
the image of \([\phi]\) in \(\Ext_{H_*}^*(\F_p,A_*(N_0))\) to
vanish, a contradiction. Thus
\(Q_{\Omega X}(N)-Q_{\Omega X}(N/2)=O(\log N)\) (see~\eqref{thin}).

Summing over dyadic intervals gives
\(Q_{\Omega X}(N)=O(\log^2 N)\), so \eqref{eq:generator-count}
yields \(B_{\Omega X}(N)\le\exp(O(\log^2 N))\).
Since \((\log N)^2=o(\sqrt N)\), the growth alternative of
F\'elix, Halperin and Thomas~\cite[Theorem~A]{FHT}
implies that \(B_{\Omega X}\) is polynomially bounded
(Proposition~\ref{three}).
This proves Theorem~\proofref[3]{main}.

\section{Closed geodesics and the second homotopy group}\label{sec:local}

\subsection{Reduction to the simply connected case}\label{subsec:reduction}
Let \(M\) and its Finsler metric be as in
Theorem~\ref{thm:integral}.
Since \(\pi_1(M)\) is finite, the universal cover
\(\widetilde M\) is closed. Lift the metric to this cover.
Let \(c_1,\ldots,c_r\) represent the
distinct prime closed geodesics on \(M\). Up to time translation,
every prime closed geodesic on \(\widetilde M\) projects to some \(c_i^m\).
Lifting \(c_i\) induces a permutation of the finite fiber over
\(c_i(0)\). If \(x\) belongs to a cycle of length \(\ell\), the lift
of \(c_i^m\) starting at \(x\) is closed if and only if \(\ell\mid m\).
It is then the \((m/\ell)\)-fold iterate of the lift of \(c_i^\ell\)
starting at \(x\). Thus for each pair \((i,x)\) only \(m=\ell\)
can give a prime closed geodesic.

The lifted metric has only finitely many distinct prime
closed geodesics. By \cite[Theorem~1.15]{Lu} applied to the identity
isometry, the ordinary Betti numbers of \(L\widetilde M\)
are bounded over each field. By \cite{VS},
\(H^*(\widetilde M;\Q)\) is generated by a single homogeneous class.
The covering projection and the Hurewicz isomorphism give
\(\pi_2(M)\cong\pi_2(\widetilde M)\cong H_2(\widetilde M;\Z)\).
Thus, if \(d\) is the degree of the rational cohomology generator,
then \(\pi_2(\widetilde M)\) is finite for \(d>2\) and has rank one for \(d=2\).
We first consider the case in which \(\pi_2(M)\) is finite and
nontrivial.

For each prime divisor \(p\) of the order of \(\pi_2(M)\), the universal
coefficient theorem yields
\[
 H^2(\widetilde M;\F_p)\ne0
 \qquad\text{and}\qquad
 H^3(\widetilde M;\F_p)\ne0.
\]
Since \(H^1(\widetilde M;\F_p)=0\), the algebra
\(H^*(\widetilde M;\F_p)\) requires at least two generators.

Theorem~\ref{thm:ordinary} does not apply to \(\widetilde M\),
as \(\pi_2(\widetilde M)\cong\pi_2(M)\).
We prove the following result directly by equivariant Morse theory.

\begin{theorem}\label{thm:main}
\resultbookmark[3]{Theorem}{thm:main}
Let \(M\) be a smooth closed simply connected manifold with
finite nontrivial \(\pi_2(M)\). Every Finsler metric on \(M\)
has infinitely many distinct prime closed geodesics.
\end{theorem}

By Theorem~\ref{thm:main} applied to \(\widetilde M\) and the finite
covering argument above,
the same conclusion holds when \(\pi_1(M)\) is finite and \(\pi_2(M)\)
is finite and nontrivial.

\subsection{Equivariant Morse theory with local coefficients}\label{subsec:equiv-morse}
Throughout the rest of this section, \(M\) is smooth, closed and simply connected.

The circle \(S^1=\R/\Z\) acts on both \(\Lambda M\) and \(LM\) by
\((s\cdot\gamma)(t)=\gamma(t+s)\).
We identify \(M\) with the fixed point set of each action, consisting
of the constant loops.

For a space \(X\) with a continuous left \(S^1\)-action, let
\(X_{S^1}=ES^1\times_{S^1}X\) be its Borel construction, where
\(ES^1=S^\infty\to BS^1=\C P^\infty\) is the universal circle bundle
\cite[\S2]{RadFR} and \((e\cdot s,x)\sim(e,s\cdot x)\).
For an invariant subspace \(V\subset X\) and a local system
\(\mathcal E\) on \(X_{S^1}\), we define
\[
 H_j^{S^1}(X,V;\mathcal E):=H_j(X_{S^1},V_{S^1};\mathcal E).
\]
When \(V\) is empty, we write \(H_j^{S^1}(X;\mathcal E)\).

The inclusion \(\Lambda M\hookrightarrow LM\) is \(S^1\)-equivariant
and hence induces a map of Borel fibrations over \(BS^1\).
The map on each fiber is the homotopy equivalence recalled in the
Introduction. It follows that the induced map
\((\Lambda M)_{S^1}\to(LM)_{S^1}\) is also a homotopy equivalence.
For the constant loops we have \(M_{S^1}=M\times BS^1\).

Let \(R\) be a commutative ring with unit. On a path-connected
space \(Y\), a rank-one local system of free \(R\)-modules is
determined up to isomorphism by its monodromy character
\(\rho\colon\pi_1(Y)\to R^\times\) \cite{AFO}.
The trivial character gives the constant system.

We will use the following observation here and in the proof of
Proposition~\ref{thm:cover49} (cf.~\cite[Proposition~3]{AFO}).
Let \(A\) be a path-connected \(H\)-space with a strict two-sided unit,
and let \(\mathcal L\) be a rank-one local system of free \(R\)-modules
on \(A\) with monodromy \(\rho\). For a loop \(\gamma\) based at the unit,
the maps \(a\mapsto\gamma(t)a\) give a homotopy from the
identity to itself. At the unit, parallel transport along this
homotopy is multiplication by \(\rho([\gamma])\). The same holds at
every \(a\in A\), since transport along a path from the unit to \(a\)
intertwines the two automorphisms.
Homotopy invariance with local coefficients gives
\begin{equation}\label{eq:monodromy}
 \bigl(\rho([\gamma])-1\bigr)H_*(A;\mathcal L)=0.
\end{equation}

For a manifold with nonzero Hurewicz map \(\pi_2(M)\to H_2(M;\Z)\),
Albers, Frauenfelder and Oancea \cite{AFO} constructed local systems
on the space of contractible loops such that homology with these
coefficients vanishes.
We describe the corresponding construction on \((LM)_{S^1}\).

The evaluation fibration
\(\Omega M\to LM\xrightarrow{\operatorname{ev}_0}M\)
has a section given by the constant loops. The constant loop at
the base point gives a section of the Borel fibration
\(LM\to(LM)_{S^1}\to BS^1\).
Since both fibrations admit sections and their bases are simply
connected, the homotopy exact sequences show that the inclusions
of the fibers induce isomorphisms on fundamental groups. Thus
\[
 \pi_2(M)\cong\pi_1(\Omega M)\cong\pi_1(LM)
            \cong\pi_1((LM)_{S^1}).
\]

Let \(p\) be a prime such that \(H^2(M;\F_p)\ne0\).
Choose \(0\ne a\in H^2(M;\F_p)\) and a primitive \(p\)-th root of
unity \(\zeta_p\in\C\). By the Hurewicz and universal coefficient
theorems, we may regard \(a\) as a homomorphism \(\pi_2(M)\to\F_p\).
Under the above identifications, \(a\) defines a rank-one complex
local system \(\loc_a\) on \((LM)_{S^1}\) with monodromy
\[
 \rho_a\colon\pi_1((LM)_{S^1})\longrightarrow\C^\times,
 \qquad \rho_a(g)=\zeta_p^{\,a(g)}.
\]
The character \(\rho_a\) has order \(p\).
We also write \(\loc_a\) for the restrictions to \(LM\) and
\(\Omega M\). We use the same notation for the pullback along
\((\Lambda M)_{S^1}\to(LM)_{S^1}\) and for its restriction to
\(\Lambda M\).

\begin{lemma}\label{lem:character}
\resultbookmark[3]{Lemma}{lem:character}
The restriction of \(\loc_a\) to \(M\times BS^1\) is trivial.
For every \(j\ge0\),
\begin{equation}\label{eq:twisted}
 H_j^{S^1}(\Lambda M;\loc_a)=0,\qquad
 H_j^{S^1}(\Lambda M,M;\loc_a)\cong H_{j-1}(M\times BS^1;\C),
\end{equation}
where \(H_{-1}=0\).

For every prime closed geodesic \(c\) and every \(m\ge1\), the
critical circle \(S^1\cdot c^m\) has an \(S^1\)-invariant neighborhood
\(U\) in \(\Lambda M\) such that \(\loc_a|_{U_{S^1}}\) is trivial.
\end{lemma}

\begin{proof}
The space \(M\times BS^1\) is simply connected, so \(\loc_a\) is trivial
there. The pullback of \(\rho_a\) under the isomorphism
\(\pi_1(\Omega M)\to\pi_1((LM)_{S^1})\) also has order \(p\).
Since \(M\) is simply connected, \(\Omega M\) is path-connected.
We use the Moore loop model of \(\Omega M\), in which the constant
loop of length zero is a strict unit. Reparametrization to the
unit interval gives a homotopy equivalence from this model to
\(\Omega M\). Hence the pullback of \(\loc_a\) has monodromy \(\zeta_p\)
along some loop based at the unit. Since \(\zeta_p-1\) is invertible
in \(\C\), \eqref{eq:monodromy} and homotopy invariance give
\(H_*(\Omega M;\loc_a)=0\).

For the evaluation fibration \(\Omega M\to LM\to M\),
the homological Serre spectral sequence with local coefficients
\cite{AFO} has
\[
 E^2_{i,j}\cong H_i(M;H_j(\Omega M;\loc_a))=0.
\]
Each subsequent page is the homology of the preceding one,
so \(E^\infty_{i,j}=0\) for all \(i,j\). For each \(d\ge0\), the terms
\(E^\infty_{i,d-i}\), \(0\le i\le d\), are the successive quotients
of a finite filtration of \(H_{d}(LM;\loc_a)\). Thus \(H_*(LM;\loc_a)=0\). The same argument for the Borel
fibration gives \(H_*^{S^1}(LM;\loc_a)=0\).
Since \((\Lambda M)_{S^1}\to(LM)_{S^1}\) is a homotopy
equivalence, \(H_*^{S^1}(\Lambda M;\loc_a)=0\).
The long exact sequence of the pair
\(((\Lambda M)_{S^1},M\times BS^1)\) now gives
the isomorphism in \eqref{eq:twisted}.

Define the loop \(\Gamma\) by
\(\Gamma(s)=(s/m)\cdot c^m\) for \(0\le s\le1\), so that
\(\Gamma(s)(t)=c(mt+s)\). As \(c\) is prime, \(\Gamma\)
traverses the critical circle \(S^1\cdot c^m\) once and hence
represents a generator of \(\pi_1(S^1\cdot c^m)\).
Since \(M\) is simply connected, choose a smooth homotopy \(c_u\) from \(c\) to a constant
loop. Then \(\Gamma_u(s)(t)=c_u(mt+s)\) contracts \(\Gamma\) in
\(\Lambda M\), so the monodromy of \(\loc_a\) along \(\Gamma\) is trivial.
Since \(S^1\cdot c^m\cong S^1/(\Z/m)\), its Borel construction
\((S^1\cdot c^m)_{S^1}\cong ES^1/(\Z/m)\) is a model for \(B(\Z/m)\).
The fiber inclusion \(S^1\cdot c^m\hookrightarrow (S^1\cdot c^m)_{S^1}\)
induces a surjection on fundamental groups since \(BS^1\) is simply connected.
Thus \(\loc_a\) is trivial on \((S^1\cdot c^m)_{S^1}\).

Finally, embed \(M\) smoothly in \(\R^b\). The tubular projection
\(P\) onto the compact smooth orbit \(S^1\cdot c^m\) in \(H^1(S^1,\R^b)\)
commutes with rotations, which act by isometries.
For \(\gamma\) in a small invariant neighborhood \(U\subset\Lambda M\)
of this orbit, join \(\gamma(t)\) to \(P(\gamma)(t)\)
by the unique short geodesic of an auxiliary Riemannian metric.
The embedding \(H^1\hookrightarrow C^0\) and smooth dependence on
the endpoints give an equivariant homotopy in \(\Lambda M\) from
the inclusion of \(U\) to \(P|_U\). Thus the inclusion
\(U_{S^1}\hookrightarrow(\Lambda M)_{S^1}\) factors up to homotopy
through \((S^1\cdot c^m)_{S^1}\), so \(\loc_a|_{U_{S^1}}\) is trivial.
\end{proof}

For a rank-one complex local system \(\mathcal E\) on
\((\Lambda M)_{S^1}\), write
\[
 \beta_j(\mathcal E):=\dim_{\C}H_j^{S^1}(\Lambda M,M;\mathcal E).
\]
For the trivial system \(\one\), extension of scalars gives
\(\beta_j(\one)=\dim_{\Q}H_j^{S^1}(\Lambda M,M;\Q)\).
Since \(H_*(\Omega M;\Q)\) has finite type, the Serre spectral
sequences of the evaluation and Borel fibrations show that
\(H_*^{S^1}(LM;\Q)\) has finite type. By the homotopy equivalence
of the Borel constructions, the same holds for \(H_*^{S^1}(\Lambda M;\Q)\).
The equivariant homology exact sequence of \((\Lambda M,M)\) then gives
\(\beta_j(\one)<\infty\) for every \(j\).

We now compare the local homology groups of the critical circles
with coefficients in \(\one\) and \(\loc_a\).
Let \(F\) be a Finsler metric on \(M\) with energy functional
\(E(\gamma)=\tfrac12\int_0^1 F(\gamma(t),\dot\gamma(t))^2\,dt\) on \(\Lambda M\).
The critical circles of positive energy are the orbits \(S^1\cdot c^m\),
where \(c\) is a prime closed geodesic and \(m\ge1\).

Fix a prime closed geodesic \(c\) and an integer \(m\ge1\) such that
the critical circle \(S^1\cdot c^m\) is isolated. By Lemma~\ref{lem:character},
we may choose an \(S^1\)-invariant isolating neighborhood \(U\) of this circle
such that \(\loc_a\) is trivial on \(U_{S^1}\).
Put \(U^-=\{\gamma\in U:E(\gamma)<E(c^m)\}\).
By excision, the \(S^1\)-critical module of \(c^m\) with complex
coefficients (cf.~\cite[\S6.1]{RadM}) is given by
\[
 \bar C_j(E,c^m)\mathrel{\cong}H_j\bigl((U^-\cup S^1\cdot c^m)/S^1,U^-/S^1;\C\bigr).
\]
For either \(\mathcal E=\one\) or \(\mathcal E=\loc_a\), we have
\[
 H_j^{S^1}(U^-\cup S^1\cdot c^m,U^-;\mathcal E)\cong\bar C_j(E,c^m).
\]
Indeed, the order \(m\) of the stabilizer \(\Z/m\) is invertible in \(\C\).
After trivializing \(\mathcal E\) on \(U_{S^1}\), we identify
both groups with the \(\Z/m\)-invariant part of the local homology
of \(E\) restricted to a transverse slice at \(c^m\). The \(\Z/m\)-action on local homology
includes the action on the orientation line of the negative spectral subspace.

Suppose now that all iterates of \(c\) have isolated critical circles.
Write \(i(c^m)\) for the Morse index of \(c^m\),
\(\nu(c^m)=\dim\ker E''(c^m)-1\) for its transverse nullity, and
\(\hat{\imath}(c)=\lim_{m\to\infty}i(c^m)/m\) for the mean index.
Here \(E''(c^m)\) denotes the index form on the full
tangent space \(T_{c^m}\Lambda M\).
Rademacher's estimates \cite[Theorem~4.6 and Satz~6.13]{RadM} give
\[
 |i(c^m)-m\hat{\imath}(c)|\le \dim M-1,\qquad
 \bar C_j(E,c^m)=0\quad\text{if }j\notin[i(c^m),i(c^m)+\nu(c^m)],
\]
and \(\nu(c^m)\) is bounded independently of \(m\).
For the local splitting of the Finsler energy on \(H^1\), see also
\cite[Theorem~1.7 and \S6.2]{Lu}.

If \(\hat{\imath}(c)=0\), these estimates imply that
\(\bar C_j(E,c^m)=0\) for all sufficiently large \(j\), uniformly in \(m\).
If \(\hat{\imath}(c)>0\), then by \cite[Satz~7.3(b)]{RadM},
\[
 \sup_{j\ge0}\sum_{m\ge1}\dim_{\C}\bar C_j(E,c^m)<\infty.
\]

Write \(\Lambda^{<t}=\{\gamma\in\Lambda M:E(\gamma)<t\}\) for \(t>0\).
Fix a positive regular value \(T\) of \(E\) and set
\(\beta_j^T(\mathcal E):=\dim_{\C}H_j^{S^1}(\Lambda^{<T},M;\mathcal E)\)
for \(\mathcal E\in\{\one,\loc_a\}\).
Suppose that the critical circles with energy in \((0,T)\) are
isolated and finite in number. Since the local groups for both
systems are isomorphic to \(\bar C_j(E,c^m)\), the two
coefficient systems have the same Morse numbers
\[
 M_j^T:=\sum_{0<E(c^m)<T}\dim_{\C}\bar C_j(E,c^m),
\]
where \(c\) runs over prime closed geodesics modulo time translation
and \(m\) over the positive integers.

For sufficiently small \(0<\epsilon<T\), the equivariant inclusion
\(M\hookrightarrow\Lambda^{<\epsilon}\) is a homotopy equivalence
\cite[\S6.2]{Lu} and induces one on Borel constructions.
Hence \(H_*^{S^1}(\Lambda^{<\epsilon},M;\mathcal E)=0\).
Choose a finite filtration by regular sublevels from \(\Lambda^{<\epsilon}\)
to \(\Lambda^{<T}\) with at most one critical value between successive
levels. For each successive pair \(A\subset B\), deformation and
excision identify \(H_j^{S^1}(B,A;\mathcal E)\) with the direct
sum of the local groups of the critical circles in \(B\setminus A\).
This holds even if several critical circles have the same energy.
See \cite[\S\S5.2 and 6.1]{RadM}.
In the deformation lemma, one can use the negative gradient flow
of \(E\) with respect to the rotation-invariant Sobolev metric,
together with invariant cutoffs.
These equivariant deformations induce homotopies on the Borel
constructions. Parallel transport in \(\mathcal E\) identifies the
fibers at the endpoints of each path traced by these homotopies.
Since the local groups at each critical circle are isomorphic for
\(\one\) and \(\loc_a\), the direct sum decomposition gives the same
equivariant Betti numbers for \((B,A)\) with either system.

For the triple \((B,A,M)\), consider the connecting map
\[
 \partial_{j+1}\colon H_{j+1}^{S^1}(B,A;\mathcal E)
 \longrightarrow H_j^{S^1}(A,M;\mathcal E).
\]
Let \(r_j^T(\mathcal E)\) be the sum of the ranks of \(\partial_{j+1}\)
over all steps of the filtration. By exactness, passing from \(A\)
to \(B\) changes the \(j\)-th equivariant Betti number relative
to \(M\) by
\(\dim_{\C}H_j^{S^1}(B,A;\mathcal E)
 -\operatorname{rank}\partial_{j+1}-\operatorname{rank}\partial_j\).
Summing over the filtration gives
\begin{equation}\label{eq:morse}
 M_j^T-\beta_j^T(\mathcal E)=r_j^T(\mathcal E)+r_{j-1}^T(\mathcal E),
 \qquad 0\le r_j^T(\mathcal E)\le M_j^T,\qquad r_{-1}^T(\mathcal E)=0.
\end{equation}

\subsection{Alternating averages and the proof of Theorem~\ref*{thm:main}}\label{subsec:averages}
By \eqref{eq:twisted},
\[
 \beta_j(\loc_a)=\dim_{\Q}H_{j-1}(M\times BS^1;\Q).
\]
Thus \(\beta_j(\loc_a)\) is finite and independent of the choice of
\(p\) and \(a\). We may therefore set
\[
 D_N:=\sum_{j=0}^{N}(-1)^j\bigl(\beta_j(\one)-\beta_j(\loc_a)\bigr)
 \qquad(N\ge0).
\]

\begin{proposition}\label{prop:morse}
\resultbookmark[3]{Proposition}{prop:morse}
Suppose \(H^2(M;\F_p)\ne0\) for some prime \(p\). If \(M\) admits a
Finsler metric \(F\) with only finitely many distinct prime closed
geodesics, then the sequence \((D_N)_{N\ge0}\) is bounded. In particular,
\[
 \lim_{N\to\infty}\frac{1}{N}\sum_{j=0}^{N}(-1)^j
         \beta_j(\one)=-\frac{\chi(M)}{2}.
\]
\end{proposition}

\begin{proof}
Fix such a prime \(p\) and choose \(0\ne a\in H^2(M;\F_p)\).
Since \(E(c^m)=m^2E(c)\), the finiteness assumption implies that
only finitely many critical circles lie below any given energy.
They are isolated, so \eqref{eq:morse} applies at every positive
regular value \(T\).

By Rademacher's iteration estimates, the iterates of each prime closed
geodesic \(c\) with \(\hat{\imath}(c)=0\) contribute only in bounded degrees.
For \(\hat{\imath}(c)>0\), the sum
\(\sum_{m\ge1}\dim_{\C}\bar C_j(E,c^m)\) is bounded
uniformly in \(j\). Thus there exist \(J\ge1\) and \(C_F\) such that
\begin{equation}\label{eq:uniform}
 M_j^T\le C_F\qquad(j\ge J-1)
\end{equation}
for every positive regular value \(T\).

Fix \(N\ge J\). For \(J\le j\le N+1\), \(M_j^T\)
is nondecreasing and integer-valued as \(T\) ranges over
the positive regular values of \(E\). By \eqref{eq:uniform},
we can choose a single regular value \(T>0\) so that
\(M_j^{T'}=M_j^T\) for every regular value \(T'>T\) and all
\(J\le j\le N+1\).
No critical circle above \(T\) contributes in these degrees.
Thus for either system \(\mathcal E\) and any regular \(T'>T\),
the filtration by regular sublevels used to derive \eqref{eq:morse} gives
\(H_j^{S^1}(\Lambda^{<T'},\Lambda^{<T};\mathcal E)=0\) for \(J\le j\le N+1\).
For \(J\le j\le N\), the vanishing in degrees \(j\) and \(j+1\)
and the exact sequence of the triple
\((\Lambda^{<T'},\Lambda^{<T},M)\)
show that inclusion induces an isomorphism
\[
 H_j^{S^1}(\Lambda^{<T},M;\mathcal E)
 \longrightarrow H_j^{S^1}(\Lambda^{<T'},M;\mathcal E).
\]
Taking the direct limit over regular values \(T'>T\) gives
\(\beta_j^T(\mathcal E)=\beta_j(\mathcal E)\) for \(J\le j\le N\).

Since the Morse numbers agree, subtracting the identity for
\(\one\) from that for \(\loc_a\) in \eqref{eq:morse} and
summing with alternating signs from \(J\) to \(N\) gives
\[
 \begin{aligned}
 D_N-D_{J-1}
 &=(-1)^N\bigl(r_N^T(\loc_a)-r_N^T(\one)\bigr)\\
 &\quad+(-1)^J\bigl(r_{J-1}^T(\loc_a)-r_{J-1}^T(\one)\bigr).
 \end{aligned}
\]
Since \(0\le r_j^T(\mathcal E)\le M_j^T\) for both systems,
each difference has absolute value at most \(C_F\) by \eqref{eq:uniform}.
Thus \(\lvert D_N-D_{J-1}\rvert\le 2C_F\).

For \(2j>\dim M\), \eqref{eq:twisted} and the K\"unneth formula express
\(\beta_{2j}(\loc_a)\) and \(\beta_{2j+1}(\loc_a)\) as the sums of the rational
Betti numbers of \(M\) in odd and even degrees, respectively.
Thus \(\beta_{2j}(\loc_a)-\beta_{2j+1}(\loc_a)=-\chi(M)\), and hence
\(\sum_{j=0}^{N}(-1)^j \beta_j(\loc_a)=-N\chi(M)/2+O(1)\).
The boundedness of \(D_N\) now gives the asserted limit.
\end{proof}

We compare the limit in Proposition~\ref{prop:morse} with
Rademacher's formula for the same alternating average.
To do so, we first relate the equivariant Betti numbers
\(\beta_j(\one)\) to those of the pair \((\Lambda M/S^1,M)\).
Since nonconstant loops have finite stabilizers, the projection
\([e,\gamma]\mapsto S^1\cdot\gamma\) induces an isomorphism
\(H_j^{S^1}(\Lambda M,M;\Q)\cong H_j(\Lambda M/S^1,M;\Q)\).
The same comparison holds over \(\C\).
We give some details since the action on the constant loops is trivial.
For an auxiliary Riemannian metric, consider the map
\[
 (x,\xi)\longmapsto\bigl(t\longmapsto\exp_x\xi(t)\bigr),
 \qquad \xi\in H^1(S^1,T_xM),\qquad \int_0^1\xi(t)\,dt=0.
\]
At \((x,0)\) its differential sends \((v,\eta)\) to the loop
\(t\mapsto v+\eta(t)\). This is an isomorphism by the decomposition of
\(H^1(S^1,T_xM)\) into constant loops and loops of mean zero.
By the inverse function theorem
and compactness, a small disk bundle maps diffeomorphically onto
an invariant neighborhood \(U\) of \(M\). The homotopy
\(\xi\mapsto(1-s)\xi\), \(0\le s\le1\), gives an equivariant
deformation retraction of \(U\) onto \(M\). Replacing
\((\Lambda M,M)\) by \((\Lambda M,U)\) and then excising \(M\) reduces
the comparison to the pair \((\Lambda M\setminus M,U\setminus M)\).

On each of these invariant open sets of nonconstant loops, the projection from the Borel construction
to the orbit space is a rational homology isomorphism.
Let \(W\) be either of these open sets. Embed \(M\) in \(\R^b\) and
apply a tubular projection pointwise to loops in the tubular
neighborhood. The inverse image of \(W\) is open in \(H^1(S^1,\R^b)\),
contains no constant loops and admits \(W\) as an equivariant deformation
retract. It suffices to prove the comparison for this inverse image.
For any loop in this inverse image, choose a
nonzero Fourier coefficient of one of its coordinate functions
at a frequency \(\ell\ne0\). The loops for which the
corresponding coefficient has the same phase form a slice. The
slice is open in a real hyperplane
and is invariant under the group of \(|\ell|\)-th roots of unity.
Let \(K\) be the stabilizer
of the chosen loop in this finite group. A sufficiently small
ball in the slice centered at the chosen loop is \(K\)-invariant
and disjoint from its translates by the \(\lvert\ell\rvert\)-th
roots of unity outside \(K\). The
image of the chosen loop in the orbit space thus has a
basis of contractible neighborhoods. The inverse image
of each such neighborhood in the Borel construction has
the homotopy type of \(BK\). Since \(K\)
is finite, the Leray spectral sequence of the projection gives the
cohomology comparison over \(\Q\), and duality over the field gives
the homology statement.

Suppose that
\begin{equation}\label{eq:ring}
 H^*(M;\Q)\cong\Q[x]/(x^{h+1}),\qquad
 d=|x|\ge2,\qquad h\ge1,\qquad \dim M=dh.
\end{equation}
If \(d\) is odd, graded commutativity forces \(h=1\).
Rademacher \cite[Satz~7.8(a)]{RadM} computed the alternating average
of the Betti numbers of the pair \((\Lambda M/S^1,M)\) over \(\Q\)
(see also \cite[(2.11)]{Wang}).
By the comparison above, \(\beta_j(\one)=\dim_{\Q}H_j(\Lambda M/S^1,M;\Q)\).
Hence
\[
 B(d,h):=\lim_{N\to\infty}\frac{1}{N}\sum_{j=0}^N
 (-1)^j \beta_j(\one)
 =
 \begin{cases}
 \displaystyle-\frac{dh(h+1)}{2((h+1)d-2)},& d\ \text{even},\\[5pt]
 \displaystyle\frac{d+1}{2(d-1)},& d\ \text{odd}\quad(h=1).
 \end{cases}
\]

Here \(\chi(M)=h+1\) for even \(d\) and \(\chi(M)=0\) for odd \(d\).
It follows that
\begin{equation}\label{eq:slope}
 B(d,h)>-\frac{\chi(M)}{2}\qquad\text{for }d>2.
\end{equation}

\begin{proof}[Proof of Theorem~\ref{thm:main}]
\proofbookmark[3]{Theorem}{thm:main}
Suppose that \(M\) admits a Finsler metric with only finitely many
distinct prime closed geodesics. Applying \cite[Theorem~1.15]{Lu}
to the identity isometry, we see that the rational Betti numbers
of \(LM\) are bounded. By the theorem of Vigu\'e-Poirrier
and Sullivan \cite{VS}, the algebra \(H^*(M;\Q)\) is generated by a
single homogeneous class \(x\).
By Hurewicz, \(H_2(M;\Z)\cong\pi_2(M)\) is finite and nontrivial.
Hence \(H^2(M;\Q)=0\), so \(d=|x|>2\) by simple connectivity.
Finite dimensionality and Poincar\'e duality give \eqref{eq:ring}.

Choose a prime divisor \(p\) of \(\lvert\pi_2(M)\rvert\). The universal coefficient
theorem gives
\(H^2(M;\F_p)\cong\Hom(\pi_2(M),\F_p)\ne0\).
Proposition~\ref{prop:morse} gives \(B(d,h)=-\chi(M)/2\),
contrary to \eqref{eq:slope}.
\end{proof}

When \eqref{eq:ring} holds with \(d=2\), Rademacher's
formula gives \(B(2,h)=-\chi(M)/2\). Thus the comparison
with Proposition~\ref{prop:morse} yields no contradiction.
In this case, \(\pi_2(M)\) has rank one. If it has nontrivial
torsion, we shall use an infinite cyclic cover of \(LM\) to show
that the mod-\(p\) Betti numbers of \(LM\) are unbounded for some
prime \(p\) (Proposition~\ref{thm:cover49} in Section~\ref{subsec:rank-one}).

\section{Circle bundles and infinite cyclic covers of free loop spaces}\label{sec:bundles}

\subsection{Comparison of Betti numbers}\label{subsec:circle}
For a finite simply connected CW complex \(X\), a primitive class in
\(H^2(X;\Z)\) determines both a principal circle bundle over \(X\) and an
infinite cyclic cover of \(LX\).
In Section~\ref{subsec:rank-one} we use the cyclic cover to treat
the rank-one case with torsion in the proof of Theorem~\ref{thm:integral}.
Passing to the total space of the circle bundle reduces the rank of
\(\pi_2(X)\) by one. We use this fact in Section~\ref{subsec:main-reduction}
to reduce Theorem~\ref{main} to the \(2\)-connected case.

We recall two facts about the Serre spectral sequence
that we need for these bundles and covers.
Write \(PX\)
for the space of continuous paths in \(X\) starting at the base
point, and let \(\operatorname{ev}_t(\gamma)=\gamma(t)\).
Since \(PX\) is contractible, we may apply \cite[Lemma~1.9]{Hat}
first to the path fibration \(\Omega X\to PX\xrightarrow{\operatorname{ev}_1}X\)
and then to the evaluation fibration
\(\Omega X\to LX\xrightarrow{\operatorname{ev}_0}X\).
Thus \(H_j(\Omega X;\Z)\) and \(H_j(LX;\Z)\) are finitely
generated for every \(j\ge0\).
By the universal coefficient theorem,
\(\Omega X\) and \(LX\) are of finite type over every field.

Let \(F\to Y\to B\) be a fibration with path-connected base \(B\),
and let \(\mathbb K\) be a field. Suppose that \(B\) and \(F\) are
of finite type over \(\mathbb K\) and that the action of \(\pi_1(B)\) on
\(H_*(F;\mathbb K)\) induced by transport along loops is trivial.
The homological Serre spectral sequence \cite[Theorem~1.3]{Hat} has
\[
 E^2_{i,j}\cong H_i(B;\mathbb K)\otimes_{\mathbb K}H_j(F;\mathbb K).
\]
For each \(d\ge0\), the terms \(E^\infty_{i,d-i}\), \(0\le i\le d\), are the
successive quotients of an increasing filtration of
\(H_{d}(Y;\mathbb K)\).
In particular, if \(H_i(B;\mathbb K)=0\) for \(i>n\), this
filtration has at most \(n+1\) nonzero quotients.
Thus \(Y\) is of finite type over \(\mathbb K\), and
\begin{equation}\label{eq:serre-betti}
 b_{d}(Y;\mathbb K)
 =\sum_{i+j=d}\dim_{\mathbb K} E^\infty_{i,j}
 \le\sum_{i+j=d}\dim_{\mathbb K} E^2_{i,j}
 =\sum_{i+j=d}b_i(B;\mathbb K)b_j(F;\mathbb K).
\end{equation}

Let \(X\) be a finite simply connected
CW complex of dimension \(n\), and let
\(e\in H^2(X;\Z)\) induce a surjection \(\pi_2(X)\to\Z\).
Let \(E\to X\) be the principal circle bundle with Euler class
\(e\). Its total space is simply connected by the homotopy exact
sequence.

The total space \(E\) has the homotopy type of a finite CW complex.
Indeed, over the \(0\)-skeleton of \(X\) the bundle is a finite disjoint
union of circles. Its pullback to each characteristic disk is trivial.
Thus, in passing from the \((k-1)\)-skeleton to the \(k\)-skeleton,
we attach finitely many copies of \(D^k\times S^1\) along
\(S^{k-1}\times S^1\). Since the inclusion
\(S^{k-1}\times S^1\hookrightarrow D^k\times S^1\) is a cofibration,
we may replace the preceding stage by a finite CW model and the
attaching maps by cellular approximations without changing the homotopy
type of the resulting space. The claim follows by induction on \(k\).

Since the constant loops give a section of the
evaluation fibration and \(X\) is simply connected, the inclusion
\(\Omega X\hookrightarrow LX\) induces an isomorphism on
fundamental groups. Let \(\overline{LX}\to LX\) be the connected
infinite cyclic cover corresponding to the kernel of
\[
 \pi_1(LX)\cong\pi_2(X)
       \xrightarrow{\ \langle e,-\rangle\ }\Z.
\]
We set \(H_j(Y;\mathbb K)=0\) and \(b_j(Y;\mathbb K)=0\) for \(j<0\).

\begin{theorem}\label{thm:circle-loop-comparison9}
\resultbookmark[3]{Theorem}{thm:circle-loop-comparison9}
For every field \(\mathbb K\) and every \(j\ge0\),
\begin{align}
 b_j(\overline{LX};\mathbb K)&\le(n+1)b_j(LX;\mathbb K),
                   \label{eq:cover-betti}\\
 b_j(LE;\mathbb K)&\le(n+1)\bigl(b_j(LX;\mathbb K)+b_{j-1}(LX;\mathbb K)\bigr),
                   \label{eq:circle-lower9}\\
 b_j(\Omega X;\mathbb K)&\mathrel{=} b_j(\Omega E;\mathbb K)+b_{j-1}(\Omega E;\mathbb K).
                   \label{eq:basedcircle}
\end{align}
\end{theorem}

\begin{proof}
Represent \(e\) by a based map \(f:X\to K(\Z,2)\), using a topological
abelian group model for the Eilenberg--Mac Lane space. We model the total
space \(E\) by the homotopy fiber of \(f\).

\emph{Step~1. The circle fibration over \(\overline{LX}\).}
A free loop in
this model consists of a loop \(\gamma\) in \(X\) together with a
path in \(LK(\Z,2)\) from \(f\circ\gamma\) to the constant
loop at the base point. Thus \(LE\) is the
homotopy fiber of \(Lf\). In the abelian group model
for \(K(\Z,2)\), the map \(\eta\mapsto(\eta(0),\eta-\eta(0))\)
gives the isomorphism
\[
 LK(\Z,2)\cong K(\Z,2)\times \Omega K(\Z,2).
\]
Here \(\Omega K(\Z,2)\simeq K(\Z,1)\simeq S^1\).
Write \(Lf=(f\circ\operatorname{ev}_0,g)\),
where \(\operatorname{ev}_0(\gamma)=\gamma(0)\).
The first component represents \(\operatorname{ev}_0^*e\).
Since \(g|_{\Omega X}=\Omega f\), we have \(g_*=\pm\langle e,-\rangle\)
under the identifications \(\pi_1(LX)\cong\pi_2(X)\) and
\(\pi_1(\Omega K(\Z,2))\cong\Z\). The homotopy fiber of \(g\)
is therefore modeled by \(\overline{LX}\).
Since \(Lf=(f\circ\operatorname{ev}_0,g)\), \(LE\) is homotopy
equivalent to the homotopy fiber of the composite
\(\overline{LX}\to LX\xrightarrow{\operatorname{ev}_0}X\xrightarrow{f}K(\Z,2)\).
Thus we have a circle fibration
\[
 S^1\longrightarrow LE\longrightarrow \overline{LX}
\]
whose Euler class is the pullback of \(e\) along
\(\overline{LX}\to LX\xrightarrow{\operatorname{ev}_0}X\).

\emph{Step~2. The action of the deck group.}
Let \(\tau\) generate the group of deck transformations of \(\overline{LX}\to LX\).
We show that \((\tau_*-\id)^{n+1}=0\) on \(H_*(\overline{LX};\mathbb{K})\).

Evaluation at zero gives a fibration
\[
 \overline{\Omega X}\longrightarrow\overline{LX}\longrightarrow X,
\]
where \(\overline{\Omega X}\to\Omega X\) is the restriction of
\(\overline{LX}\to LX\) to \(\Omega X\).
Since \(\Omega X\hookrightarrow LX\) induces an isomorphism on
\(\pi_1\), the restricted cover is connected and its deck group
is generated by \(\tau|_{\overline{\Omega X}}\).
By Step~1, \(\overline{\Omega X}\) is a model for the homotopy fiber
of \(g|_{\Omega X}\). Since \(g|_{\Omega X}=\Omega f\),
we have \(\overline{\Omega X}\simeq\Omega E\)
(compare \cite[\S\S6.1--6.2, proof of Theorem~7, Claims~1--3]{Rit}).

We apply \cite[Lemma~1.9]{Hat} first to the path fibration over \(E\)
and then to the evaluation fibration above.
Thus \(H_j(\overline{\Omega X};\Z)\) and \(H_j(\overline{LX};\Z)\)
are finitely generated for every \(j\ge0\).
In particular, both covers are of finite type over every field.

The restriction \(\tau|_{\overline{\Omega X}}\) is homotopic to the identity.
To see this, use based Moore loops, whose product
has a strict unit. We use the same notation for the pullback of
\(\overline{\Omega X}\to\Omega X\) to this model. The natural map from the pullback to
\(\overline{\Omega X}\) is a homotopy equivalence and commutes with the deck transformations.
Choose a lift \(a_0\in \overline{\Omega X}\) of the unit.
The product on \(\Omega X\) induces addition on \(\pi_1(\Omega X)\).
Since the subgroup \(\ker((\Omega f)_*)\) corresponding to \(\overline{\Omega X}\) is
closed under addition, the product lifts to a map
\(\overline{\Omega X}\times \overline{\Omega X}\to \overline{\Omega X}\) sending \((a_0,a_0)\) to \(a_0\).
By uniqueness of lifts, \(a_0\) is a two-sided unit.
Both \(\tau|_{\overline{\Omega X}}\) and left multiplication by \(\tau(a_0)\)
lift the projection \(\overline{\Omega X}\to\Omega X\). They agree at \(a_0\) and
hence coincide. Left multiplication along a path
from \(a_0\) to \(\tau(a_0)\) in \(\overline{\Omega X}\) gives the required homotopy.

The homological Serre spectral
sequence of \(\overline{\Omega X}\to \overline{LX}\to X\) has \(E^2\)-page
\(H_*(X;\mathbb K)\otimes H_*(\overline{\Omega X};\mathbb K)\).
As \(\tau\) covers the identity on \(X\) and \(\tau|_{\overline{\Omega X}}\) is homotopic
to the identity, \(\tau_*\) acts trivially on \(E^2\) and hence on
\(E^\infty\). Thus \(U=\tau_*-\id\) lowers the Serre filtration
on \(V=H_j(\overline{LX};\mathbb{K})\) by at least one.
Since \(\dim X=n\), we obtain \(U^{n+1}=0\).

\emph{Step~3. The Betti number estimates.}
For \(0\le a\le n\), the map \(U^a\) induces a surjection
\(V/UV\to U^a V/U^{a+1}V\).
Hence
\(\dim V\le(n+1)\dim(V/UV)\). The homology exact sequence
of \(\overline{LX}\to LX\) gives an injection
\(V/UV\hookrightarrow H_j(LX;\mathbb{K})\).
This proves \eqref{eq:cover-betti}.
In the circle bundle \(S^1\to LE\to \overline{LX}\), the structure
group acts by rotations and hence acts trivially on the
homology of the fiber. Thus \eqref{eq:serre-betti} gives
\[
 b_j(LE;\mathbb K)\le b_j(\overline{LX};\mathbb K)+b_{j-1}(\overline{LX};\mathbb K).
\]
Together with \eqref{eq:cover-betti}, this proves
\eqref{eq:circle-lower9}.

By Step~2, \((\tau|_{\overline{\Omega X}})_*-\id=0\).
The long exact sequence in homology for the cover
\(\overline{\Omega X}\to\Omega X\) therefore gives a short exact sequence
\[
 0\longrightarrow H_j(\overline{\Omega X};\mathbb K)
 \longrightarrow H_j(\Omega X;\mathbb K)
 \longrightarrow H_{j-1}(\overline{\Omega X};\mathbb K)
 \longrightarrow 0
\]
for every \(j\ge0\). Taking dimensions and using
\(\overline{\Omega X}\simeq\Omega E\), we obtain \eqref{eq:basedcircle}.
\end{proof}

\subsection{Torsion in rank-one second homotopy groups}\label{subsec:rank-one}
Let \(M\) be as in Theorem~\ref{thm:integral} and suppose that
\eqref{eq:ring} holds for \(\widetilde M\) with \(d=2\).
By Section~\ref{subsec:reduction}, \(\pi_2(\widetilde M)\) has rank one.
In Section~\ref{subsec:geometric-proofs} we rule out torsion in
\(\pi_2(\widetilde M)\) by applying Proposition~\ref{thm:cover49}
to \(\widetilde M\).

\begin{proposition}\label{thm:cover49}
\resultbookmark[3]{Proposition}{thm:cover49}
Suppose \(M\) is closed and simply connected,
\(H^*(M;\Q)\cong\Q[x]/(x^{h+1})\) with \(|x|=2,\,h\ge1\), and
\(\pi_2(M)\cong\Z\oplus T\) for a nontrivial finite abelian group \(T\).
For each prime divisor \(p\) of the order of \(T\) and
every integer \(N\ge0\), we have
\[
 b_{2N}(LM;\F_p)\ge\frac{N+1+\lfloor N/h\rfloor}{2h+1}.
\]
\end{proposition}

\begin{proof}
Fix such a prime \(p\). We have \(\dim M=2h\).
Choose a primitive class \(e\in H^2(M;\Z)\).
Let \(E\to M\) and \(\overline{LM}\to LM\) be the circle bundle and
the infinite cyclic cover associated to \(e\) as in
Theorem~\ref{thm:circle-loop-comparison9}.
Since \(e\) is primitive, \(\langle e,-\rangle\colon\pi_2(M)\to\Z\)
induces an isomorphism \(\pi_2(M)/T\cong\Z\).
By the definition of the cover in Section~\ref{subsec:circle},
\(\pi_1(\overline{LM})\cong\ker\langle e,-\rangle\cong T\).

Evaluation at zero gives a fibration
\[
                   \overline{\Omega M}\longrightarrow \overline{LM}\longrightarrow M,
             \qquad \overline{\Omega M}\simeq\Omega E .
\]
Since \(M\) is simply connected and the constant loops lift to
a section, the inclusion of the fiber induces an isomorphism
\(\pi_1(\overline{\Omega M})\to\pi_1(\overline{LM})\).

\emph{Step~1. The rational Betti numbers of \(\overline{LM}\).}
The Gysin sequence shows that \(E\) has the rational homology of
\(S^{2h+1}\). With rational coefficients, the homological Serre spectral
sequence for \(\Omega E\to PE\to E\) has only two nonzero
columns, \(0\) and \(2h+1\).
Since the path space is contractible, \(d_{2h+1}\)
identifies \(H_{j}(\Omega E;\Q)\) with \(H_{j+2h}(\Omega E;\Q)\)
for every \(j\ge0\), and \(H_{j}(\Omega E;\Q)=0\) for \(1\le j<2h\).
The rational Serre spectral sequence for \(\overline{\Omega M}\to \overline{LM}\to M\)
therefore collapses by parity. Thus
\begin{equation}\label{eq:ranks49}
 b_{2j+1}(\overline{LM};\Q)=0,\qquad
 \sum_{j=0}^{N} b_{2j}(\overline{LM};\Q)=N+1+\lfloor N/h\rfloor .
\end{equation}
Indeed \(b_{2j}(\overline{LM};\Q)\) counts the representations \(j=i+mh\) with
\(0\le i\le h\) and \(m\ge0\).

\emph{Step~2. Homology with local coefficients.}
Let \(\zeta_p\in\overline{\Q_p}\) be a primitive \(p\)-th root of unity and put
\[
     \mathcal O=\Z_p[\zeta_p],\qquad \varpi=\zeta_p-1 .
\]
Here \(\Z_p\) denotes the \(p\)-adic integers. The polynomial
\(\Phi_p(1+t)=((1+t)^p-1)/t\) is Eisenstein at \(p\), so \(\mathcal O\) is a
discrete valuation ring with uniformizer \(\varpi\) and residue
field \(\F_p\). For \(p=2\) we have \(\zeta_2=-1\) and \(\varpi=-2\).
Since \(T\) is abelian and \(p\mid |T|\), choose a surjection
\(\chi\colon T\to\langle\zeta_p\rangle\).
Via \(\pi_1(\overline{LM})\cong T\), this character defines a rank-one
local system \(\loc_\chi\) of \(\mathcal O\)-modules on
\(\overline{LM}\). Its reduction modulo \(\varpi\) is the constant system \(\F_p\).

As in Step~2 of the proof of Theorem~\ref{thm:circle-loop-comparison9},
we pull back \(\overline{\Omega M}\to\Omega M\) to the Moore loop space.
The lifted multiplication has a strict two-sided unit.
Since \(\pi_1(\overline{\Omega M})\to\pi_1(\overline{LM})\) is an isomorphism, we can choose a loop
\(\gamma\) in \(\overline{\Omega M}\) based at the unit such that the holonomy
along \(\gamma\) is \(\zeta_p\).
By \eqref{eq:monodromy} and homotopy invariance,
\(\varpi H_*(\overline{\Omega M};\loc_\chi|_{\overline{\Omega M}})=0\). Thus \(\varpi\) annihilates every term
on the \(E^2\)-page of the Serre spectral sequence for
\(\overline{\Omega M}\to \overline{LM}\to M\) with coefficients in \(\loc_\chi\).
There are at most \(2h+1\) filtration quotients in each degree, so
\begin{equation}\label{eq:annihilation49}
                \varpi^{2h+1} H_j(\overline{LM};\loc_\chi)=0 .
\end{equation}

\emph{Step~3. Reduction modulo \(\varpi\).}
Write \(G_j=H_j(\overline{LM};\loc_\chi)\) for \(j\ge0\) and set \(G_{-1}=0\).
The coefficient sequence for multiplication by \(\varpi\) gives
\begin{equation}\label{eq:reduction49}
 0\longrightarrow G_j/\varpi G_j
 \longrightarrow H_j(\overline{LM};\F_p)
 \longrightarrow G_{j-1}[\varpi]\longrightarrow0 ,
\end{equation}
where \(G[\varpi]=\ker(\varpi:G\to G)\).
By Step~2 of the proof of Theorem~\ref{thm:circle-loop-comparison9},
the integral homology of \(\overline{LM}\) is finitely generated in each degree.
Hence \(H_j(\overline{LM};\F_p)\) is finite-dimensional, and so is
\(G_j/\varpi G_j\) by \eqref{eq:reduction49}.
Let \(L\)
be the \(\mathcal O\)-submodule of \(G_j\) generated by lifts of a basis
of \(G_j/\varpi G_j\). Then \(G_j/L=\varpi(G_j/L)\), so
\eqref{eq:annihilation49} gives \(G_j/L=0\).
Thus \(G_j\) is a finite direct sum of cyclic torsion modules.

The \(\mathcal O\)-module \(H_j(\overline{LM};\mathcal O)\) has rank \(b_j(\overline{LM};\Q)\).
Let \(a_j\) and \(c_j\) denote the numbers of nonzero cyclic summands
in the torsion submodule of \(H_j(\overline{LM};\mathcal O)\) and in \(G_j\),
respectively. On each nonzero cyclic torsion
summand, the kernel and cokernel of multiplication by \(\varpi\)
are both one-dimensional over \(\F_p\). Using \eqref{eq:reduction49} for \(\loc_\chi\)
and the analogous sequence for the constant system \(\mathcal O\), we obtain
\begin{equation}\label{eq:tworeductions49}
 b_j(\overline{LM};\F_p)=b_j(\overline{LM};\Q)+a_j+a_{j-1}=c_j+c_{j-1},
 \qquad a_{-1}=c_{-1}=0 .
\end{equation}
Taking the alternating sum in \eqref{eq:tworeductions49}
through degree \(2N\) and using \eqref{eq:ranks49} gives
\[
 c_{2N}-a_{2N}
       =\sum_{j=0}^{2N}(-1)^j b_j(\overline{LM};\Q)
       =N+1+\lfloor N/h\rfloor .
\]
By \eqref{eq:cover-betti} with \(n=2h\) and \(\mathbb K=\F_p\),
and by \eqref{eq:tworeductions49},
\[
 (2h+1)b_{2N}(LM;\F_p)\ge b_{2N}(\overline{LM};\F_p)
       \ge c_{2N}\ge N+1+\lfloor N/h\rfloor.\qedhere
\]
\end{proof}

\subsection{Proofs of Theorems~\ref*{thm:ordinary} and~\ref*{thm:integral} assuming Theorem~\ref*{main}}\label{subsec:geometric-proofs}
We shall use only the implication
\(\textup{(\ref{itm:free-growth})}\Rightarrow
\textup{(\ref{itm:based-growth})}\) of Theorem~\ref{main}.
We prove Theorem~\ref{main} in Sections~\ref{sec:cube}--\ref{sec:depth}.

\begin{proof}[Proof of Theorem~\ref{thm:ordinary}]
\proofbookmark[3]{Theorem}{thm:ordinary}
Fix a prime \(p\). The implication from~(\ref{itm:ordinary-betti})
to~(\ref{itm:ordinary-generators}) follows from \cite[p.~312, Remark]{HV}.

We prove the converse by contraposition. Suppose that
the mod-\(p\) Betti numbers of \(LM\) are bounded.
Then \(B_{LM}(N)=O(N+1)\). Since \(\pi_2(M)\) is torsion-free,
Theorem~\ref{main} applies to \(M\) and gives polynomial growth
of \(H_*(\Omega M;\F_p)\).
The argument of Jones and McCleary \cite[\S4.4, proof of Theorem~1.2]{JM}
then rules out \(g_p(M)\ge2\).
\end{proof}

\begin{proof}[Proof of Theorem~\ref{thm:integral}]
\proofbookmark[3]{Theorem}{thm:integral}
Let \(M\) and its Finsler metric be as in
Theorem~\ref{thm:integral}.
By Section~\ref{subsec:reduction}, the universal cover
\(\widetilde M\) is closed and the lifted metric has only finitely
many distinct prime closed geodesics. In particular, the Betti
numbers of \(L\widetilde M\) are bounded over each field and \(H^*(\widetilde M;\Q)\)
is generated by one homogeneous class.
If the generator has degree greater than two,
\(\pi_2(\widetilde M)\) is finite and hence trivial by Theorem~\ref{thm:main}.
If the generator has degree two, \(\pi_2(\widetilde M)\) has rank one and
\(H^*(\widetilde M;\Q)\cong H^*(\C P^{h};\Q)\) for some \(h\ge1\).
Any nonzero torsion in \(\pi_2(\widetilde M)\)
would then imply, by Proposition~\ref{thm:cover49}, that the mod-\(p\)
Betti numbers of \(L\widetilde M\) are unbounded for some prime \(p\).
Thus \(\pi_2(\widetilde M)=0\) or \(\pi_2(\widetilde M)\cong\Z\).
Theorem~\ref{thm:ordinary} now gives \(g_p(\widetilde M)=1\) for every prime \(p\).

We shall show that this condition on \(g_p(\widetilde M)\) is equivalent
to the conclusion of Theorem~\ref{thm:integral}.
If \(H^*(\widetilde M;\Z)\) is isomorphic as a graded ring to the integral
cohomology ring of a simply connected CROSS, it is torsion-free
and singly generated. Reduction modulo \(p\) then gives \(g_p(\widetilde M)=1\)
for every prime \(p\).

Conversely, suppose that \(g_p(\widetilde M)=1\) for every prime \(p\).
We first rule out torsion in \(H^*(\widetilde M;\Z)\).
If \(H^*(\widetilde M;\Z)\) had \(p\)-torsion in degree \(j\),
then \(H^{j-1}(\widetilde M;\F_p)\) and \(H^j(\widetilde M;\F_p)\) would both be
nonzero by universal coefficients. Since \(H^1(\widetilde M;\F_p)=0\),
a homogeneous algebra generator of \(H^*(\widetilde M;\F_p)\) must have degree
at least two. Hence \(H^*(\widetilde M;\F_p)\) can be nonzero only in degrees
divisible by the degree of this generator. This contradicts the
nonvanishing in degrees \(j-1\) and \(j\).
Thus the integral
cohomology is torsion-free.

Let \(d\) be the least positive integer with \(H^d(\widetilde M;\Z)\ne0\).
Since the integral cohomology is torsion-free and \(g_p(\widetilde M)=1\) for
every prime \(p\), the nonzero integral cohomology groups
have rank one and occur in degrees \(0,d,\ldots,hd=\dim \widetilde M\).
A generator \(x\) of \(H^d(\widetilde M;\Z)\) therefore reduces to an algebra
generator modulo every prime. For \(1\le i\le h\), the class \(x^i\)
generates \(H^{id}(\widetilde M;\Z)\), since its coefficient in an integral
basis is nonzero modulo every prime. Hence
\(H^*(\widetilde M;\Z)\cong\Z[x]/(x^{h+1})\).
By \cite[proof of Proposition~2.5(iii)]{FLS},
\(H^*(\widetilde M;\Z)\) is isomorphic as a graded ring to the integral
cohomology ring of a simply connected CROSS.
\end{proof}

\section{Comparing the growth of free and based loop homology}\label{sec:cube}

\subsection{Reduction to the \texorpdfstring{\(2\)}{2}-connected case}\label{subsec:main-reduction}
We now turn to the proof of Theorem~\ref{main}.
Let \(X\) be a finite simply connected CW complex.
Fix a prime \(p\).
By Section~\ref{subsec:circle}, \(LX\) and \(\Omega X\)
are of finite type over \(\F_p\).
Since \(X\) is simply connected, the monodromy action on
\(H_*(\Omega X;\F_p)\) is trivial.
Applying \eqref{eq:serre-betti} to the evaluation fibration
and summing over \(0\le d\le N\), we obtain
\begin{equation}\label{eq:evaluation}
\begin{aligned}
 B_{LX}(N)
 &\le\sum_{i+j\le N}b_i(X;\F_p)b_j(\Omega X;\F_p)\\
 &\le\bigl(\dim H^*(X;\F_p)\bigr)B_{\Omega X}(N).
\end{aligned}
\end{equation}
Since \(\dim H^*(X;\F_p)<\infty\), \eqref{eq:evaluation} gives
\(\textup{(\ref{itm:based-growth})}\Rightarrow
\textup{(\ref{itm:free-growth})}\) in Theorem~\ref{main}. If \(B_{LX}\) is polynomially
bounded, then \(\log B_{LX}(N)=O(\log(2+N))\), so
\(\textup{(\ref{itm:log-growth})}\) holds with \(\alpha=1/2\).

For \(\textup{(\ref{itm:log-growth})}\Rightarrow
\textup{(\ref{itm:based-growth})}\), assume that \(\pi_2(X)\)
is torsion-free. The Hurewicz isomorphism \(\pi_2(X)\cong
H_2(X;\Z)\) shows that \(\pi_2(X)\) is finitely generated.
We may therefore fix an isomorphism \(\pi_2(X)\cong\Z^r\).
We show by induction on \(r\) that it suffices to prove this
implication for \(r=0\), i.e., for \(2\)-connected \(X\).

Suppose that \(r>0\) and that the implication holds for
every finite simply connected CW complex \(Y\) with
\(\pi_2(Y)\cong\Z^{r-1}\).
The universal coefficient
theorem gives
\[
 H^2(X;\Z)\cong\Hom(\pi_2(X),\Z).
\]
Let \(E\to X\) be the principal circle bundle whose Euler class
corresponds to the first coordinate projection \(\Z^r\to\Z\).
The homotopy exact
sequence shows that \(E\) is simply connected and
\(\pi_2(E)\cong\Z^{r-1}\). As shown in Section~\ref{subsec:circle},
\(E\) has the homotopy type of a finite CW complex.
Summing \eqref{eq:circle-lower9} and \eqref{eq:basedcircle}
over \(0\le j\le N\) with \(\mathbb K=\F_p\) gives
\[
 B_{LE}(N)\le 2(\dim X+1)B_{LX}(N),\qquad
 B_{\Omega X}(N)\le 2B_{\Omega E}(N).
\]
If \(\log B_{LX}(N)=O(N^\alpha)\) for some \(0<\alpha<1\),
the first inequality gives \(\log B_{LE}(N)=O(N^\alpha)\).
Applying the induction hypothesis to a finite CW model of \(E\), we
obtain a polynomial bound on \(B_{\Omega E}\). The second inequality
then gives a polynomial bound on \(B_{\Omega X}\).

\subsection{Two estimates from the path fibration}\label{sssec:loop-fibrations}
It remains to prove \(\textup{(\ref{itm:log-growth})}\Rightarrow
\textup{(\ref{itm:based-growth})}\) for \(2\)-connected \(X\).
From now on, \(X\) is a finite \(2\)-connected CW complex
of dimension \(n\), and \(p\) is fixed.
We take homology and cohomology with coefficients in \(\F_p\)
unless otherwise stated.

We use the cohomological Serre spectral sequence of the path fibration
\[
 \Omega X\longrightarrow PX\xrightarrow{\operatorname{ev}_1} X
\]
in two ways. The ranks of the differentials give
an exponential upper bound on \(B_{\Omega X}\),
which we use in Section~\ref{sec:double} to estimate the rank
of the double cohomology suspension.
The multiplicative structure gives a uniform bound on the
nilpotence index of positive-degree classes in \(H^*(\Omega X)\).
We use this bound to count monomials in Section~\ref{sssec:borel}.

We recall the properties of the Serre spectral sequence needed
here and for the fibration over \(S^1\) in Section~\ref{subsec:loop-cover}.
Let \(F\to Y\to B\) be a fibration with path-connected base \(B\),
and let \(\mathbb K\) be a field. Suppose that \(B\) is of finite
type over \(\mathbb K\) and that the action of \(\pi_1(B)\) on
\(H^*(F;\mathbb K)\) induced by transport along loops is trivial.
Then the local system with fiber \(H^j(F;\mathbb K)\) is constant
for each \(j\). By \cite[Theorem~1.14]{Hat}, the cohomological
Serre spectral sequence has
\[
 E_2^{i,j}\cong H^i(B;H^j(F;\mathbb K))
       \cong H^i(B;\mathbb K)\otimes_{\mathbb K} H^j(F;\mathbb K),
       \qquad i,j\ge0,
\]
where \(i\) and \(j\) are the cohomological degrees on the
base and the fiber, respectively.
The second isomorphism follows from the universal coefficient
theorem since \(H_i(B;\mathbb K)\) is finite-dimensional.

For \(r\ge2\), the differential on the \(E_r\)-page has bidegree
\((r,1-r)\), i.e.,
\[
 d_r\colon E_r^{i,j}\longrightarrow E_r^{i+r,j-r+1}.
\]
Taking cohomology with respect to \(d_r\) gives the next page,
\[
 E_{r+1}^{i,j}=
 \frac{\ker(d_r\colon E_r^{i,j}\to E_r^{i+r,j-r+1})}
      {\im(d_r\colon E_r^{i-r,j+r-1}\to E_r^{i,j})}.
\]
Thus \(\dim E_{r+1}^{i,j}\le\dim E_r^{i,j}\).
For fixed \(i,j\ge0\), no differential enters or leaves
\(E_r^{i,j}\) once \(r>\max\{i,j+1\}\), since terms with a
negative index vanish. We denote the stable value of
\(E_r^{i,j}\) by \(E_\infty^{i,j}\).
In particular,
\[
 \dim E_\infty^{i,j}\le\dim E_2^{i,j}.
\]

The spectral sequence converges to \(H^*(Y;\mathbb K)\).
More precisely, for each \(d\ge0\), there is a finite filtration
\[
 0=\mathcal F^{d+1}\subseteq\mathcal F^{d}\subseteq\cdots
 \subseteq\mathcal F^1\subseteq\mathcal F^0=H^{d}(Y;\mathbb K)
\]
such that
\[
 E_\infty^{i,d-i}\cong\mathcal F^i/\mathcal F^{i+1},
       \qquad 0\le i\le d.
\]

For the path fibration over \(X\), simple connectivity gives
\[
 E_2^{i,j}\cong H^i(X;\F_p)\otimes H^j(\Omega X;\F_p),
 \qquad i,j\ge0.
\]
Convergence to \(H^*(PX;\F_p)\)
and the contractibility of \(PX\) give
\begin{equation}\label{eq:path-vanishing}
 E_\infty^{i,j}=0\qquad\text{for }i+j>0.
\end{equation}

Let \(j>0\). Since no differential enters column zero, the rank of
\(d_r\colon E_r^{0,j}\to E_r^{r,j-r+1}\) is
\(\dim E_r^{0,j}-\dim E_{r+1}^{0,j}\).
By \eqref{eq:path-vanishing}, the sum of the ranks over \(r\ge2\)
is \(\dim E_2^{0,j}=b_j(\Omega X;\F_p)\).
Since \(E_r^{r,j-r+1}\) is a subquotient of \(E_2^{r,j-r+1}\), we obtain
\[
 b_j(\Omega X;\F_p)
 \le\sum_{r=2}^{\min(n,j+1)}b_r(X;\F_p)b_{j-r+1}(\Omega X;\F_p)
 \le\bigl(\dim\widetilde H^*(X)\bigr) B_{\Omega X}(j-1).
\]
Here \(\widetilde H^*\) denotes reduced cohomology.
Thus \(B_{\Omega X}(j)\le\bigl(\dim H^*(X)\bigr)B_{\Omega X}(j-1)\).
Since \(\Omega X\) is connected, induction gives
\begin{equation}\label{eq:based-exponential}
 B_{\Omega X}(N)\le\bigl(\dim H^*(X)\bigr)^N\qquad(N\ge0).
\end{equation}

For the second estimate, we claim that
\begin{equation}\label{eq:uniform-power}
 x^{p^n}=0\qquad\text{for every }x\in H^j(\Omega X),\quad j>0.
\end{equation}
The cohomological Serre spectral sequence of the path
fibration is multiplicative
(see \cite[p.~25]{Hat}).
The \(E_2\)-page is the graded tensor product
\(H^*(X)\otimes H^*(\Omega X)\) with the cup product on each
factor.
Each subsequent page inherits a graded-commutative product,
and the differentials satisfy the Leibniz rule
\[
 d_r(uv)=d_r(u)v+(-1)^{|u|}u\,d_r(v),
\]
where \(|u|=i+j\) is the total degree of \(u\in E_r^{i,j}\).

Since \(\dim X=n\), the column \(E_r^{i,*}\) vanishes unless
\(0\le i\le n\).
The differential \(d_r\) increases the column index by \(r\),
so no differential enters column zero. We may therefore identify
\(E_{r+1}^{0,*}\) with the subalgebra
\(\ker(d_r|_{E_r^{0,*}})\) of \(E_r^{0,*}\).
Let \(x\in E_r^{0,j}\). If \(p=2\) or \(j\) is even,
the Leibniz rule gives
\[
 d_r(x^p)=p x^{p-1}d_r(x)=0.
\]
If \(p\) and \(j\) are both odd, then \(x^2=0\) by graded
commutativity.
In either case, \(x^p\in E_{r+1}^{0,pj}\).

For \(j>0\) and \(x\in H^j(\Omega X)=E_2^{0,j}\),
it follows by induction on \(r\) that
\(x^{p^{r-2}}\in E_r^{0,p^{r-2}j}\).
For \(r>n\), all differentials leaving column zero vanish.
Taking \(r=n+2\), we obtain
\[
 x^{p^n}\in E_{n+2}^{0,p^n j}
              = E_\infty^{0,p^n j}=0.
\]
The last equality follows from \eqref{eq:path-vanishing}
since \(j>0\).

\subsection{Counting algebra generators}\label{subsec:converse}\label{sssec:borel}
To prove \(\textup{(\ref{itm:log-growth})}\Rightarrow
\textup{(\ref{itm:based-growth})}\) in Theorem~\ref{main}, we first
count the algebra generators of \(H^*(\Omega X)\). The number of
generators in a minimal homogeneous generating set is determined
in each degree by the space of indecomposables.
We recall some basic facts about connected graded Hopf algebras
(see \cite[\S\S1--4]{MM}).

A \emph{graded algebra} over \(\F_p\) is a unital associative
\(\F_p\)-algebra \(A\) with a decomposition
\mbox{\(A=\bigoplus_{j\ge0}A_j\)} such that
\[
 1\in A_0,\qquad A_iA_j\subseteq A_{i+j}\quad(i,j\ge0).
\]
Here \(A_iA_j\) denotes the linear span of the products \(xy\)
with \(x\in A_i\) and \(y\in A_j\).
An element \(x\in A_j\) is called \emph{homogeneous of degree \(j\)}.
For \(x\ne0\), we write \(|x|=j\).
We say that \(A\) is \emph{connected} if \(A_0=\F_p\cdot1\)
and of \emph{finite type} if each \(A_j\) is finite-dimensional.

Assume \(A\) is connected. The projection
\(\varepsilon\colon A\to A_0\cong\F_p\) is the \emph{augmentation}.
Its kernel
\[
 A^+=\ker\varepsilon=\bigoplus_{j>0}A_j
\]
is the \emph{augmentation ideal}.
We also denote the positive-degree part \(A^+\) by \(A_{>0}\) in
homological grading and by \(A^{>0}\) in cohomological grading.

The elements of
\[
 (A^+)^2=\operatorname{span}_{\F_p}\{xy:x,y\in A^+\}
\]
are called \emph{decomposable}.
The space of \emph{indecomposables} of \(A\) is defined by
\[
 \QQ A=A^+/(A^+)^2.
\]
For \(x\in A^+\), write \(\bar x\) for its class in \(\QQ A\).

Let \(S\subseteq A^+\) be a set of homogeneous elements.
If \(S\) generates \(A\) as an algebra, then the classes
\(\bar x\) with \(x\in S\) span \(\QQ A\).
Conversely, if these classes span \(\QQ A\), then
\[
 A_j=\operatorname{span}_{\F_p}(S\cap A_j)
     +\sum_{i=1}^{j-1}A_iA_{j-i},
 \qquad j\ge1.
\]
It follows by induction on \(j\) that \(S\) generates \(A\).
Consequently, \(S\) is a minimal set of homogeneous algebra
generators of \(A\) if and only if
\((\bar x)_{x\in S}\) is a basis of \(\QQ A\).

The tensor product \(A\otimes A\) is a graded algebra with
multiplication given by
\[
 (a\otimes b)(c\otimes d)
 =(-1)^{|b||c|}ac\otimes bd
\]
for homogeneous elements \(a,b,c,d\in A\).

A connected graded algebra \(A\) is a \emph{Hopf algebra}
if it is equipped with a unital graded algebra homomorphism
\(\Delta\colon A\to A\otimes A\), called the \emph{coproduct},
satisfying
\[
 (\Delta\otimes\id)\Delta=(\id\otimes\Delta)\Delta,
 \qquad
 (\varepsilon\otimes\id)\Delta
 =(\id\otimes\varepsilon)\Delta=\id.
\]
The first identity expresses coassociativity, and the second
says that \(\varepsilon\) is the counit.

The subspace of \emph{primitive elements} of \(A\) is
defined by
\[
 \PP A=\{x\in A^+:\Delta x=x\otimes1+1\otimes x\}.
\]

Recall that an \(H\)-space is a based space \(Y\) with a
multiplication \(\mu\colon Y\times Y\to Y\) for which the base
point is a two-sided unit up to homotopy.
All \(H\)-spaces considered below are homotopy associative.

Let \(Y\) be a path-connected \(H\)-space of finite type and let
\(\delta\colon Y\to Y\times Y\) be the diagonal map.
Under the K\"unneth isomorphisms, the product and coproduct
on \(H_*(Y)\) are \(\mu_*\) and \(\delta_*\), respectively.
Dually, the product on \(H^*(Y)\) is the cup product
\(\delta^*\), and the coproduct is \(\mu^*\).
These operations make \(H_*(Y)\) and \(H^*(Y)\) connected
graded Hopf algebras.

The based loop space \(\Omega X\) is an \(H\)-space under
loop concatenation
\[
 \mu\colon\Omega X\times\Omega X\longrightarrow\Omega X,
 \qquad (\alpha,\beta)\longmapsto\alpha*\beta,
\]
where \(\alpha*\beta\) traverses \(\alpha\) on the first half
of the unit interval and \(\beta\) on the second.
The constant loop at the base point is a unit up to homotopy.
The induced product
\[
 H_i(\Omega X)\otimes H_j(\Omega X)
 \xrightarrow{\ \times\ } H_{i+j}(\Omega X\times\Omega X)
 \xrightarrow{\ \mu_*\ } H_{i+j}(\Omega X)
\]
is called the \emph{Pontryagin product}.
Here \(\times\) denotes the homology cross product.

For a path-connected space \(Y\), we write
\(\QQ H^j(Y)\) for the degree-\(j\) part of \(\QQ(H^*(Y))\).
Now assume that \(Y\) is also an \(H\)-space of finite type.
Let \(\PP H_j(Y){}\subseteq H_j(Y)\) and
\(\PP H^j(Y){}\subseteq H^j(Y)\) denote the subspaces of
primitive elements.
For a graded vector space \(V\), write \(V^\#\) for its graded dual,
with \((V^\#)_j=\Hom_{\F_p}(V^j,\F_p)\) and \((V^\#)^j=\Hom_{\F_p}(V_j,\F_p)\).
The Kronecker pairing identifies
\(H_j(Y)\) and \(H^j(Y)\) as dual vector spaces.
Since the cup product is dual to the coproduct on homology,
a class in \(H_j(Y)\), \(j>0\), is primitive if and only if
it pairs trivially with every product of two cohomology
classes of positive degree.
Thus the Kronecker pairing induces a perfect pairing
\[
 \PP H_j(Y)\otimes\QQ H^j(Y)\longrightarrow\F_p.
\]
For each real \(N\ge0\), set
\[
 Q_{Y}(N)\mathrel{\coloneqq}\sum_{1\le j\le N}\dim\QQ H^j(Y)
       =\sum_{1\le j\le N}\dim\PP H_j(Y).
\]
An empty sum is understood to be zero. In any minimal set of
homogeneous algebra generators of \(H^*(Y)\), \(Q_{Y}(N)\) counts
the generators of degree at most \(N\).

We next compare \(Q_{\Omega X}(N)\) with
\(B_{\Omega X}(N)\) by counting basis monomials in \(H^*(\Omega X)\).
A graded algebra \(A\) is \emph{graded-commutative} if
\(ab=(-1)^{|a||b|}ba\) for all homogeneous \(a,b\in A\).
By Borel's structure theorem \cite[Theorem~7.11]{MM},
every connected graded-commutative Hopf algebra \(A\)
of finite type over \(\F_p\) is isomorphic, as a graded algebra,
to a tensor product of Hopf algebras, each generated
as an algebra by one homogeneous element.
Fix such a decomposition and choose a homogeneous generator of
positive degree in each nontrivial factor. We call these elements
the \emph{Borel generators} for this decomposition.
The height of \(v\in A^+\) is the least integer
\(h\ge1\) with \(v^h=0\), or \(\infty\) if none exists.
Now let \(v\) be a Borel generator.
If both \(p\) and \(|v|\) are odd, then \(v\) has height two.
In all other cases its height is either a power of \(p\) or
infinite (see \cite[Proposition~7.8]{MM}).

Since \(X\) is \(2\)-connected, \(\Omega X\) is simply connected.
Let \(\{x_{\ell}\}\) be a set of Borel generators of
\(H^*(\Omega X)\).
Let \(h_{\ell}\) denote the height of \(x_{\ell}\).
By \eqref{eq:uniform-power}, \(h_{\ell}\le p^n\) for every \(\ell\), and Borel's
theorem gives an isomorphism of graded algebras
\[
 H^*(\Omega X)\cong\bigotimes_{\ell}\F_p[x_{\ell}]/(x_{\ell}^{h_{\ell}}).
\]
The classes \(\bar x_{\ell}\) form a basis of
\(\QQ H^*(\Omega X)\).
For each integer \(N\ge0\), the universal coefficient theorem shows that \(B_{\Omega X}(N)\)
counts the basis monomials of degree at most \(N\).
These include the unit and the \(Q_{\Omega X}(N)\)
generators \(x_{\ell}\) of degree at most \(N\).
Only these generators can occur, each with exponent
less than \(p^n\). Consequently,
\begin{equation}\label{eq:generator-count}
 1+Q_{\Omega X}(N)\le B_{\Omega X}(N)
 \le p^{nQ_{\Omega X}(N)}.
\end{equation}

The lower bound in \eqref{eq:generator-count} shows that a polynomial
bound on \(Q_{\Omega X}\) is necessary for polynomial growth of
\(H_*(\Omega X)\). The upper bound does not give the converse,
since it is exponential in \(Q_{\Omega X}(N)\).

\subsection{The double cohomology suspension and the strategy of proof}\label{subsec:rank-kernel}
To estimate \(Q_{\Omega X}(N)\) in terms of \(B_{LX}\), we use
the double cohomology suspension on the indecomposables of
\(H^*(\Omega X)\). Its rank in each degree will be controlled by
the Betti numbers of \(LX\), and the dimension of its kernel by
the number of generators in lower degrees.

For the suspension constructions below, we use well-pointed
models, so that the inclusion of the base point is a cofibration.
The \emph{reduced suspension} of a space \(V\) with base point
\(*\) is
\[
 \Sigma V=(V\times I)/(V\times\partial I\cup\{*\}\times I),
 \qquad I=[0,1].
\]
The \emph{double suspension} is \(\Sigma^2 V=\Sigma(\Sigma V)\).
A based map \(f\colon V\to W\) induces the map
\(\Sigma f\colon\Sigma V\to\Sigma W\) given by
\([v,t]\mapsto[f(v),t]\). The suspension isomorphism and
its second iterate give
\[
 \widetilde H^j(\Sigma^i V)\cong\widetilde H^{j-i}(V),
 \qquad i=1,2,\quad j\ge i.
\]

For a based space \(Y\), the evaluation map
\(\operatorname{ev}_{Y}\colon\Sigma\Omega Y\to Y\),
\([\gamma,t]\mapsto\gamma(t)\), induces the cohomology
suspension (see \cite[\S0]{Watanabe})
\[
 \sigma_{Y}\colon\widetilde H^j(Y)
 \xrightarrow{\ \operatorname{ev}_{Y}^*\ }
 \widetilde H^j(\Sigma\Omega Y)
 \cong\widetilde H^{j-1}(\Omega Y).
\]
Since the reduced cup product on a suspension is zero,
\(\sigma_{Y}\) vanishes on products of positive-degree classes.
For path-connected \(Y\), it therefore factors through
\(\QQ H^j(Y)\) in each degree \(j\ge1\).
Write \(\mu\) for loop concatenation and
\(\operatorname{pr}_1,\operatorname{pr}_2\colon
\Omega Y\times\Omega Y\to\Omega Y\) for the projections.
For \(\alpha,\beta\in\Omega Y\), the composite
\(\operatorname{ev}_{Y}\circ\Sigma\mu\) sends
\([(\alpha,\beta),t]\) to \(\alpha(2t)\) for \(0\le t\le1/2\)
and to \(\beta(2t-1)\) for \(1/2\le t\le1\).
Pinching the suspension at \(t=1/2\) therefore gives
\[
 \mu^*\sigma_{Y}(a)
 =\operatorname{pr}_1^*\sigma_{Y}(a)+\operatorname{pr}_2^*\sigma_{Y}(a)
 \qquad\text{for }a\in\widetilde H^j(Y).
\]
Thus, if \(Y\) is simply connected and of finite type,
the image of \(\sigma_{Y}\) consists of primitive elements.

To apply the kernel estimate in Lemma~\ref{loop}, we need \(Y\)
to be a simply connected \(H\)-space of finite type.
For the first suspension we take \(Y=\Omega X\).
Since \(\pi_1(\Omega^2 X)\cong\pi_3(X)\) need not vanish,
for the second suspension we take \(Y=\widetilde{\Omega^2 X}\), where
\(\pi\colon\widetilde{\Omega^2 X}\to\Omega^2 X\) is the
universal covering map.
In Section~\ref{subsec:loop-cover} we use a topological group
model for \(\Omega^2 X\) and prove that its universal cover
is of finite type (Lemma~\ref{cover}).

For \(d\ge3\), we define the double cohomology suspension
to be the composite
\begin{equation}\label{double}
 H^{d}(\Omega X)\xrightarrow{\ \sigma_{\Omega X}\ }
 H^{d-1}(\Omega^2 X)
 \xrightarrow{\ \pi^*\ } H^{d-1}(\widetilde{\Omega^2 X})
 \xrightarrow{\ \sigma_{\widetilde{\Omega^2 X}}\ }
 H^{d-2}(\Omega\widetilde{\Omega^2 X}).
\end{equation}
We denote its rank by \(r(d)\). Under the suspension
isomorphisms, \eqref{double} is the pullback along
\[
 \Sigma^2\Omega\widetilde{\Omega^2 X}
 \xrightarrow{\ \Sigma\operatorname{ev}_{\widetilde{\Omega^2 X}}\ }
 \Sigma\widetilde{\Omega^2 X}
 \xrightarrow{\ \Sigma\pi\ }\Sigma\Omega^2 X
 \xrightarrow{\ \operatorname{ev}_{\Omega X}\ }\Omega X.
\]

Since \(\sigma_{\Omega X}\) vanishes on decomposable elements,
\eqref{double} factors through \(\QQ H^{d}(\Omega X)\).
The induced map
\[
 \QQ H^{d}(\Omega X)\longrightarrow
 H^{d-2}(\Omega\widetilde{\Omega^2 X})
\]
has rank \(r(d)\).
Since \(\Omega X\) is simply connected, \(\QQ H^1(\Omega X)=0\).
For each integer \(N\ge2\), summing the rank--nullity formula
over \(3\le d\le N\) gives
\begin{equation}\label{eq:rank-kernel}
\begin{aligned}
 Q_{\Omega X}(N)
   &=\dim\QQ H^2(\Omega X)+\sum_{d=3}^N r(d)\\
   &\quad+\sum_{d=3}^N\dim\ker\bigl(\QQ H^{d}(\Omega X)\longrightarrow
                  H^{d-2}(\Omega\widetilde{\Omega^2 X})\bigr).
\end{aligned}
\end{equation}

Assume condition~(\ref{itm:log-growth}) of Theorem~\ref{main}, i.e.,
\(\log B_{LX}(N)=O(N^\alpha)\) for some \(0<\alpha<1\).

To estimate the first sum in \eqref{eq:rank-kernel}, choose
\(r(d)\) classes of degree \(d\) in \(H^*(\Omega X)\) whose images
under \eqref{double} are linearly independent. In Section~\ref{sec:double}
we use the \(2^{r(d)}\) squarefree products of the chosen classes
to prove \eqref{one} without assuming that the classes extend to \(LX\).
The sum in \eqref{one} accounts for classes of degree less than
\(d\) in \(H^*(\Omega X)\). By \eqref{eq:based-exponential} and
\(r(d)\le B_{\Omega X}(d)\), the sum is at most \(\exp(O(d))\).
Hence
\[
 2^{r(d)}\le B_{LX}(d\cdot r(d))\exp\bigl(O(d)\bigr).
\]
Taking logarithms and using the hypothesis on \(B_{LX}\), we obtain
\[
 r(d)\le C_1d+C_2(d\cdot r(d))^\alpha.
\]
Since \(\alpha<1\), this yields a polynomial bound on \(r(d)\).

In Section~\ref{sec:susp} we bound the second sum in
\eqref{eq:rank-kernel} in terms of
\(Q_{\Omega X}(N')\) for \(0\le N'\le (N+1)/2\).
Combining the estimates for the two sums gives the recursive
inequality \eqref{eq:generator-recursion}. Induction on dyadic intervals
then gives a polynomial bound on \(Q_{\Omega X}\)
(Proposition~\ref{two}).

In Section~\ref{sec:depth} we use the finite depth of
\(H_*(\Omega X)\) and a Koszul argument to show that the number
of Borel generators of degree in \((N/2,N]\) is \(O(\log(2+N))\)
(see \eqref{thin}). We then deduce polynomial growth of \(H_*(\Omega X)\)
(Proposition~\ref{three}). We complete the proof of
Theorem~\proofref[3]{main} in Section~\ref{subsec:koszul}.

\section{The rank of the double cohomology suspension}\label{sec:double}

\subsection{The rank estimate and squarefree products}\label{subsec:products}
To estimate the first sum in \eqref{eq:rank-kernel}, we bound the
rank \(r(d)\) of \eqref{double} in terms of the Betti numbers of
\(LX\) and \(\Omega X\).

\begin{proposition}\label{prop:double}
\resultbookmark[3]{Proposition}{prop:double}
For every \(d\ge3\),
\begin{equation}\label{one}
 2^{r(d)}\le B_{LX}(d\cdot r(d))
      \sum_{i=0}^{\min(n,r(d))}\binom{r(d)}{i}B_{\Omega X}(d-1)^i .
\end{equation}
If \(\log B_{LX}(N)=O(N^\alpha)\) for some \(0<\alpha<1\), then
\(r(d)=O(d+d^{\alpha/(1-\alpha)})\).
\end{proposition}

Fix \(d\ge3\) with \(r=r(d)>0\).
Choose classes \(y_1,\ldots,y_r\in H^{d}(\Omega X)\) whose
images under \eqref{double} are linearly independent.
To prove that the \(2^r\) squarefree products of
\(y_1,\ldots,y_r\) are linearly independent, we construct a map
\(f\) of \(\mathbb E_2\)-algebras. We use the \(\mathbb E_2\)-structure
in Lemma~\ref{fiber} to factor \(f\).

The \(\mathbb E_\infty\)-structure on cochains restricts to an
\(\mathbb E_2\)-structure and hence to an \(\mathbb E_1\)-structure.
We use cohomological grading, so \(H^j(W[i])=H^{j+i}(W)\)
for a cochain complex \(W\). In this section we write
\(A=C^*(\Omega X;\F_p)\) and use derived tensor products
over \(\F_p\) unless otherwise indicated. Let
\(h\colon\Sigma^2\Omega\widetilde{\Omega^2 X}\to\Omega X\)
be the composite \(\operatorname{ev}_{\Omega X}\circ\Sigma\pi\circ
\Sigma\operatorname{ev}_{\widetilde{\Omega^2 X}}\).
Under the suspension isomorphisms, \(h^*\) agrees with \eqref{double}.
Thus \(h^*y_1,\ldots,h^*y_r\) are linearly independent.

By the theorem of Heuts and Land~\cite[Theorem~4.1]{HL}, the
augmented \(\mathbb E_2\)-algebra of cochains on the double
suspension \(\Sigma^2\Omega\widetilde{\Omega^2 X}\) is equivalent
to the square-zero extension of \(\F_p\) by the reduced cochains.
Over \(\F_p\), the reduced cochain complex is equivalent to its
cohomology with zero differential. We therefore obtain an
equivalence of augmented \(\mathbb E_2\)-algebras
\[
 C^*(\Sigma^2\Omega\widetilde{\Omega^2 X};\F_p)\simeq
 \F_p\oplus\widetilde H^*(\Sigma^2\Omega\widetilde{\Omega^2 X};\F_p)
\]
(see also \cite[Theorem~4.4]{HL}).
In the square-zero extension on the right, every graded
automorphism of the augmentation ideal extends by the identity
on \(\F_p\) to an automorphism of the augmented
\(\mathbb E_2\)-algebra. We may therefore choose the equivalence
to induce the identity on cohomology.

For \(1\le i\le r\), choose a linear functional \(\lambda_i\)
on the degree-\(d\) part of the augmentation ideal such that
\(\lambda_i(h^*y_j)=\delta_{ij}\) for all \(j\).
Extending \(\lambda_i\) by zero in all other degrees gives a graded map
\[
 \lambda_i\colon\widetilde H^*(\Sigma^2\Omega\widetilde{\Omega^2 X};\F_p)\longrightarrow\F_p[-d].
\]
Composing \(C^*(h)\) with the equivalence to the square-zero
extension and then with \(\id_{\F_p}\oplus\lambda_i\) gives a
map of augmented \(\mathbb E_2\)-algebras
\[
 f_i\colon A\longrightarrow \F_p\oplus \F_p[-d],\qquad
 H^{d}(f_i)(y_j)=\delta_{ij}t_i ,
\]
where \(t_i\) is the standard generator of the summand
\(\F_p[-d]\) in the target of \(f_i\).

Let \(\mu^{(r)}\colon(\Omega X)^r\to\Omega X\) denote concatenation of
\(r\) loops and put \(D=\bigotimes_{i=1}^r(\F_p\oplus\F_p[-d])\),
where each factor is the commutative square-zero extension
of \(\F_p\) by \(\F_p[-d]\).
Define \(f\) to be the composite of \(\mathbb E_2\)-algebra maps
\[
 A\xrightarrow{C^*(\mu^{(r)})}C^*((\Omega X)^r;\F_p)
   \simeq A^{\otimes r}
   \xrightarrow{\ \bigotimes_i f_i\ }D.
\]
For the middle arrow we use the inverse of the external product
\(A^{\otimes r}\to C^*((\Omega X)^r;\F_p)\).
The K\"unneth theorem applies since \(\Omega X\)
is connected and of finite type over \(\F_p\)
(Section~\ref{subsec:circle}).
We regard \(t_i\) as an element of \(D\) via the inclusion
of the \(i\)-th tensor factor.

The restriction of \(\mu^{(r)}\) to the \(i\)-th factor, with constant
loops in the other factors, is homotopic to the identity.
In the K\"unneth decomposition of \((\mu^{(r)})^*y_j\), the terms with
only one positive-degree factor therefore have \(y_j\) in that
factor and the unit elsewhere. A term with at least two positive-degree
factors has no factor of degree \(d\) and hence maps to zero under
\(\bigotimes_i H^*(f_i)\). It follows that
\(H^{d}(f)(y_j)=\sum_{i=1}^r\delta_{ij}t_i=t_j\).

For \(J\subseteq\{1,\ldots,r\}\), put
\[
 y_J=\prod_{j\in J}y_j,\qquad t_J=\prod_{j\in J}t_j.
\]
Both products are taken in increasing order of \(j\), with
the empty product equal to \(1\).
Since \(H^*(f)(y_J)=t_J\) and the \(t_J\) form a basis of
\(H^*(D)\), the \(2^r\) classes \(y_J\) are linearly independent.

\subsection{Local systems and the construction of sections}\label{subsec:sections}
If each \(y_j\) extended to a class in \(H^d(LX)\), the squarefree
products of the extensions would restrict to the linearly
independent classes \(y_J\) of Section~\ref{subsec:products}.
Since the products have degree at most \(d\cdot r\), we would
obtain \(2^r\le B_{LX}(d\cdot r)\).

In general, we associate to each \(y_J\) a section of degree
\(|J|d\) of a local system of cochain complexes on \(X\).
By Lemma~\ref{lift}, the classes represented by the sections lift
to the cohomology groups in Lemma~\ref{cube}. In
Section~\ref{subsec:independence} we prove that the \(2^r\) lifts
are linearly independent and deduce \eqref{one}.

The rank-one local systems in Section~\ref{subsec:equiv-morse}
are determined up to isomorphism by their monodromy characters.
For a local system of cochain complexes,
a homotopy of paths relative to their endpoints induces a homotopy
between the transport maps, and similarly for higher homotopies.
More precisely, a local system \(\mathcal E\) of cochain complexes
on \(X\) is a functor from the fundamental \(\infty\)-groupoid of
\(X\) to the stable \(\infty\)-category of cochain complexes over
\(\F_p\). For each \(j\), the local system
\(H^j(\mathcal E)\colon x\mapsto H^j(\mathcal E(x))\) is constant
since \(X\) is simply connected. The local system of complexes
\(\mathcal E\) need not be constant.

All limits and colimits of local systems are derived.
The complex of global sections \(\Gamma\mathcal E\) is the limit
of \(\mathcal E\). As a limit functor between stable
\(\infty\)-categories, \(\Gamma\) is exact.

For a space \(U\), let \((\F_p)_U\) denote the constant local
system on \(U\) with fiber \(\F_p\).
A section of \(\mathcal E\) of degree \(j\) is a map of local
systems \(s\colon(\F_p)_X[-j]\to\mathcal E\).
Since the constant local system functor is left adjoint to
\(\Gamma\), homotopy classes of such sections correspond to
elements of \(H^j(\Gamma\mathcal E)\).
Evaluation at \(x\in X\) sends \([s]\) to
\([s(x)]\in H^j(\mathcal E(x))\), where
\(s(x)\colon\F_p[-j]\to\mathcal E(x)\).

For the evaluation fibration \(\Omega X\to LX\to X\)
(Section~\ref{subsec:circle}), let \(\A\) be the local system
on \(X\) given by
\[
 \A(x)=C^*(\Omega_x X;\F_p).
\]
In particular, \(\A(*)=A\) at the base point \(*\) of \(X\).
Given a path from \(x\) to \(x'\), transport along the reverse
path gives a map \(\Omega_{x'}X\to\Omega_x X\).
The pullback on cochains defines transport
\(\A(x)\to\A(x')\) along the original path.

Since \(LX\) is the homotopy colimit of the fibers of the
evaluation fibration, taking cochains gives
\[
 \Gamma\A\simeq C^*(LX;\F_p).
\]
Evaluation \(\Gamma\A\to\A(*)=A\) corresponds to restriction
along \(\Omega X\hookrightarrow LX\).

The \(\mathbb E_\infty\)-algebra structure
on cochains makes \(\A\) a commutative algebra object in local
systems, with associativity and commutativity understood up to
coherent homotopy. The section \(X\to LX\) of constant loops
induces an augmentation \(\A\to(\F_p)_X\). On the fiber over
\(x\), evaluation at the constant loop induces the projection
\(H^*(\Omega_x X)\to H^0(\Omega_x X)\cong\F_p\).

We shall construct a map \(u\colon\A\to\M\) of \(\A\)-modules
such that, for every \(y\in H^d(\Omega X)\), the class
\(H^d(u(*))(y)\) lies in the image of evaluation
\(H^d(\Gamma\M)\to H^d(\M(*))\).

Truncations and cofibers of local systems are computed pointwise,
with cofibers represented by mapping cones.
For a cochain complex \(W\), the natural map
\(\tau_{\le j}W\to W\) induces an isomorphism on cohomology
in degrees at most \(j\), and \(H^i(\tau_{\le j}W)=0\) for \(i>j\).
The truncations of \(\mathcal E\) form its Postnikov filtration,
with cofiber sequences
\[
 \tau_{\le j-1}\mathcal E\longrightarrow
       \tau_{\le j}\mathcal E\longrightarrow H^j(\mathcal E)[-j].
\]

Let \(\overline{\A}\) be the homotopy fiber of the augmentation
\(\A\to(\F_p)_X\).
Thus \(H^*(\overline{\A}(*))\cong\widetilde H^*(\Omega X)\).
Put \(\V=\tau_{\le d-1}\overline{\A}\) and \(V=\V(*)\).
Since \(\Omega X\) is simply connected, we have
\begin{equation}\label{eq:truncated-fiber}
 H^j(V)\cong H^j(\Omega X)\quad(2\le j<d),\qquad
 H^j(V)=0\quad\text{otherwise}.
\end{equation}

Let \(\theta\colon\V\otimes\A\to\A\) be the \(\A\)-linear extension
of the canonical map \(\V\to\A\). Put \(\M=\cofib(\theta)\) in the
category of \(\A\)-modules and let \(u\colon\A\to\M\) be the
canonical map. We obtain a map of cofiber sequences
\begin{equation}\label{eq:section-cofibers}
\begin{array}{ccccc}
 \V&\longrightarrow&\tau_{\le d}\overline{\A}&\longrightarrow&
                   H^{d}(\overline{\A})[-d]\\
 \downarrow&&\downarrow&&\downarrow\\
 \V\otimes\A&\xrightarrow{\theta}&\A&\xrightarrow{u}&\M .
\end{array}
\end{equation}
The top row of \eqref{eq:section-cofibers} is the cofiber
sequence for the \(d\)-th stage of the Postnikov filtration
of \(\overline{\A}\) as a local system of complexes.
The left vertical map sends \(v\) to \(v\otimes1\),
and the middle vertical map is the canonical map
\(\tau_{\le d}\overline{\A}\to\A\). By the definition of \(\theta\), the
left square commutes and induces the right vertical map on
cofibers.

Since \(H^{d}(\overline{\A})\) is constant, each \(y\in H^{d}(\Omega X)\)
determines a section
\[
  s\colon(\F_p)_X[-d]\xrightarrow{\ y\ }H^{d}(\overline{\A})[-d]
    \longrightarrow\M,
\]
where the second arrow is the right vertical map in
\eqref{eq:section-cofibers}. Commutativity of the right square gives
\([s(*)]=H^d(u(*))(y)\). Choose a representative
\(\widetilde y\colon\F_p[-d]\to A\) of \(y\) and a homotopy
\(s(*)\simeq u(*)\circ\widetilde y\).

For the lifting argument in Section~\ref{subsec:lifting}, let
\(q\ge1\) and take arbitrary classes \(y_1,\ldots,y_q\in H^d(\Omega X)\).
Fix \(J\subseteq\{1,\ldots,q\}\).
For \(j\in J\), let \(s_j\) be the section of degree \(d\)
associated with \(y_j\). For \(j\notin J\), take \(s_j\) to be
the degree-zero section obtained by applying \(u\) to the unit
section of \(\A\), with lift \(1\in A\) at \(*\).
Tensoring the sections \(s_j\) over \(\F_p\) and then composing
with the canonical map to the relative tensor product gives a section
of degree \(|J|d\)
\begin{equation}\label{eq:section-product}
  (\F_p)_X[-|J|d]\xrightarrow{\ \bigotimes_j s_j\ }
  \M^{\otimes q}\longrightarrow\M^{\otimes_\A q}.
\end{equation}

\subsection{A cubical filtration and the lifting lemma}\label{subsec:lifting}
To lift the classes represented by \eqref{eq:section-product},
we filter \(\M^{\otimes_\A q}\) using the \(q\)-cube obtained by
tensoring \(q\) copies of \(u\colon\A\to\M\) over \(\A\).
For \(I\subseteq\{1,\ldots,q\}\), the vertex \(\T_I\) is the
tensor product over \(\A\) with \(\M\) in the positions indexed
by \(I\) and \(\A\) elsewhere.
For \(I\subseteq K\), the map \(\T_I\to\T_K\) applies \(u\) in
the positions indexed by \(K\setminus I\) and the identity in
the other positions. For \(0\le i\le q\), the \(i\)-th stage
of the filtration is
\[
 \T_{\le i}=\operatorname{colim}_{|I|\le i}\T_I.
\]
In particular, \(\T_{\le0}=\A\) and
\(\T_{\le q}\simeq\M^{\otimes_\A q}\).
Put \(\ell=\min(n,q)\), where \(n=\dim X\).

\begin{lemma}\label{cube}
\resultbookmark[3]{Lemma}{cube}
For every integer \(N\ge0\), we have
\[
 \sum_{j\le N}\dim H^{j}(\Gamma\T_{\le \ell})
 \le B_{LX}(N)\sum_{i=0}^{\ell}\binom{q}{i}B_{\Omega X}(d-1)^i.
\]
\end{lemma}
\begin{proof}
For \(1\le i\le\ell\), we obtain \(\T_{\le i}\) from
\(\T_{\le i-1}\) by attaching each \(\T_I\) with \(|I|=i\)
along \(\operatorname{colim}_{K\subsetneq I}\T_K\).
Since no two distinct subsets of size \(i\) are comparable,
the cofiber of \(\T_{\le i-1}\to\T_{\le i}\) is the direct sum,
over \(|I|=i\), of the iterated cofibers of the subcubes
\((\T_K)_{K\subseteq I}\).
Each subcube is the tensor product over \(\A\) of \(i\) copies
of \(u\). Since tensoring preserves cofibers in each variable,
each summand is equivalent to
\[
  \bigl(\cofib(u)\bigr)^{\otimes_\A i}\simeq\A\otimes(\V^{\otimes i})[i],
\]
where \(\cofib(u)\simeq(\V\otimes\A)[1]\) by the bottom row of
\eqref{eq:section-cofibers}.

By \eqref{eq:truncated-fiber} and the K\"unneth formula,
the cohomology of each fiber of
\(\V^{\otimes i}[i]\) is concentrated in nonnegative degrees
and has total dimension at most \(B_{\Omega X}(d-1)^i\).
Since \(X\) is simply connected, each layer of the finite Postnikov
filtration of \(\V^{\otimes i}[i]\) is a shift of a constant local system.
A layer of rank \(m\) in degree \(a\ge0\) gives \(m\) copies of
\((\Gamma\A)[-a]\) after tensoring with \(\A\) and taking global
sections. By Section~\ref{subsec:sections}, \(\Gamma\A\simeq C^*(LX;\F_p)\).
Thus the total dimension of the cohomology of the direct sum
through degree \(N\) is
\[
  m\sum_{0\le j\le N-a} b_j(LX;\F_p)\le mB_{LX}(N),
\]
where the sum is zero if \(a>N\). The long exact cohomology
sequences of the Postnikov filtration now give
\[
 \sum_{j\le N}\dim H^j\bigl(\Gamma(\A\otimes(\V^{\otimes i})[i])\bigr)
 \le B_{LX}(N)B_{\Omega X}(d-1)^i.
\]
The initial stage \(\T_{\le0}=\A\) contributes \(B_{LX}(N)\).
By exactness of \(\Gamma\), summing over the \(\binom qi\) subsets
of each size \(0\le i\le\ell\) gives the asserted bound.
\end{proof}

\begin{lemma}\label{lift}
\resultbookmark[3]{Lemma}{lift}
For each \(J\subseteq\{1,\ldots,q\}\), the class represented
by \eqref{eq:section-product} lies in the image of
\[
 H^{|J|d}(\Gamma\T_{\le\ell})\longrightarrow
 H^{|J|d}(\Gamma(\M^{\otimes_\A q})).
\]
\end{lemma}
\begin{proof}
Fix \(J\subseteq\{1,\ldots,q\}\).

\emph{Step~1. A cellular approximation to the diagonal.}
Collapsing a maximal tree
in the \(1\)-skeleton, we may take a CW model for \(X\) of dimension
at most \(n\) with a single vertex \(*\). Put
\[
 X_I=\{(x_1,\ldots,x_q)\in X^q:x_j=*\text{ for }j\notin I\},
 \qquad X_{\le\ell}=\bigcup_{|I|\le\ell} X_I.
\]
Each cell of \(X^q\) of dimension at most \(n\) has at most \(n\)
positive-dimensional factors. Hence \(X_{\le\ell}\) contains the
\(n\)-skeleton of \(X^q\). By cellular approximation, the diagonal
\(\delta_q\colon X\to X^q\) is homotopic to \(\iota_{\le\ell}\circ\delta'_q\)
for some \(\delta'_q\colon X\to X_{\le\ell}\), where \(\iota_{\le\ell}\colon X_{\le\ell}\hookrightarrow X^q\)
is the inclusion.

\emph{Step~2. A map of cubes.}
For \(I\subseteq\{1,\ldots,q\}\), let \(\T_I^{\boxtimes}\)
be the external tensor product on \(X^q\) over \(\F_p\) with \(\M\)
in the positions indexed by \(I\) and \(\A\) elsewhere.
The maps of the cube are induced by \(u\).

To construct compatible sections of \(\T_I^{\boxtimes}|_{X_I}\)
of degree \(|J|d\), we use left Kan extension along the inclusions
\(\iota_I\colon X_I\hookrightarrow X^q\). For a map \(\varphi\colon S\to U\),
write \(\varphi_!\) for the left adjoint of restriction \(\varphi^*\).
For a local system \(\mathcal E\) on \(U\), a section of
\(\varphi^*\mathcal E\) of degree \(b\) corresponds to a map
\(\varphi_!(\F_p)_S[-b]\to\mathcal E\).

Let \(\iota\colon\{*\}\hookrightarrow X\) be the inclusion.
The degree \(|s_j|\) of \(s_j\) is \(d\) for \(j\in J\) and zero otherwise.
For each \(j\), we have a homotopy commutative square
\[
 \begin{array}{ccc}
 \iota_!\F_p[-|s_j|]&\longrightarrow&(\F_p)_X[-|s_j|]\\
 \downarrow&&\downarrow s_j\\
 \A&\xrightarrow{\ u\ }&\M .
 \end{array}
\]
The top arrow is adjoint to the identity of \(\F_p[-|s_j|]\).
For \(j\in J\), the left vertical map is adjoint to
\(\widetilde y_j\), and the homotopy in the square is adjoint to
the homotopy \(s_j(*)\simeq u(*)\circ\widetilde y_j\) chosen in
Section~\ref{subsec:sections}. For \(j\notin J\), we use the
adjoint of the unit \(\F_p\to A\) and the constant homotopy.

Taking the external tensor product of the \(q\) squares gives
a map of cubes with components
\[
 (\iota_I)_!(\F_p)_{X_I}[-|J|d]\longrightarrow\T_I^{\boxtimes}.
\]
Indeed, \(\iota_I\) is the product of \(\id_X\) in the coordinates
indexed by \(I\) and \(\iota\) in the other coordinates. The formula
for the source follows by computing left Kan extensions pointwise,
since tensoring over \(\F_p\) preserves colimits in each variable.

By adjunction, the component at \(I\) corresponds to the external
tensor product over \(X_I\) of the sections \(s_j\) for \(j\in I\)
and the chosen lifts of \(s_j(*)\) for \(j\notin I\).
For \(I\subseteq K\), the map of cubes identifies the image
of the section over \(X_I\) in \(\T_K^{\boxtimes}|_{X_I}\)
with the restriction of the section over \(X_K\), up to
coherent homotopy.

\emph{Step~3. Construction of the lift.}
For \(I\subseteq K\), the inclusion \(X_I\hookrightarrow X_K\)
is a cofibration since \(X_I\) is a subcomplex of \(X_K\).
Since \(X_I\cap X_K=X_{I\cap K}\), the union \(X_{\le\ell}\) is the
homotopy colimit of the \(X_I\) with \(|I|\le\ell\). Thus
\[
 \operatorname{colim}_{|I|\le\ell}(\iota_I)_!(\F_p)_{X_I}[-|J|d]
 \simeq (\iota_{\le\ell})_!(\F_p)_{X_{\le\ell}}[-|J|d].
\]
Indeed, by adjunction, maps from either side to a local system
on \(X^q\) correspond to homotopy coherent families of sections
of degree \(|J|d\) over the \(X_I\) with \(|I|\le\ell\).

Put \(\T_{\le\ell}^{\boxtimes}
=\operatorname{colim}_{|I|\le\ell}\T_I^{\boxtimes}\).
Taking the colimit of the map of cubes in Step~2 over
\(|I|\le\ell\) gives a map
\((\iota_{\le\ell})_!(\F_p)_{X_{\le\ell}}[-|J|d]\to\T_{\le\ell}^{\boxtimes}\),
adjoint to a section of \(\iota_{\le\ell}^*\T_{\le\ell}^{\boxtimes}\)
of degree \(|J|d\). Under the canonical map
\(\iota_{\le\ell}^*\T_{\le\ell}^{\boxtimes}\to
\iota_{\le\ell}^*\M^{\boxtimes q}\),
the section over \(X_{\le\ell}\) maps to the restriction of
\(s_1\boxtimes\cdots\boxtimes s_q\).

Pull back the section of \(\iota_{\le\ell}^*\T_{\le\ell}^{\boxtimes}\)
along \(\delta'_q\colon X\to X_{\le\ell}\). Transport along the homotopy
\(\iota_{\le\ell}\circ\delta'_q\simeq\delta_q\) of Step~1 gives a section of
\(\delta_q^*\T_{\le\ell}^{\boxtimes}\).
For each \(I\), the map \(\delta_q^*\T_I^{\boxtimes}\to\T_I\)
is the canonical map from the tensor product over \(\F_p\)
to the tensor product over \(\A\). Since pullback preserves colimits,
we obtain a map
\[
 \delta_q^*\T_{\le\ell}^{\boxtimes}\longrightarrow\T_{\le\ell}.
\]
Pulling back \(s_1\boxtimes\cdots\boxtimes s_q\) along
\(\delta_q\) gives the first arrow in \eqref{eq:section-product}.
The comparison map at the terminal vertex of the full cube gives
the second. Thus the induced section of \(\T_{\le\ell}\)
represents the required lift.
\end{proof}

\subsection{Linear independence of the lifted classes}\label{subsec:independence}
Put \(M=\M(*)\). Evaluating the map \(\T_{\le0}\to\T_{\le q}\) of
Section~\ref{subsec:lifting} at the base point \(*\) gives
\[
 u_q\colon A\simeq A^{\otimes_{A} q}
       \xrightarrow{\ u(*)^{\otimes_{A} q}\ }M^{\otimes_{A} q}.
\]
To compare the lifts given by Lemma~\ref{lift}, consider the
composite induced by \(\Gamma\T_{\le\ell}\to\Gamma\T_{\le q}\)
and evaluation at \(*\),
\begin{equation}\label{eq:lift-evaluation}
 H^*(\Gamma\T_{\le\ell})\longrightarrow
 H^*(\Gamma(\M^{\otimes_\A q}))\longrightarrow
 H^*(M^{\otimes_{A} q}).
\end{equation}

By construction (Section~\ref{subsec:sections}),
\(s_j(*)\simeq u(*)\circ\widetilde y_j\) for \(j\in J\),
whereas \(s_j(*)\) is the unit \(\F_p\to A\) followed by
\(u(*)\) for \(j\notin J\). The composite
\(A^{\otimes q}\to A^{\otimes_{A} q}\simeq A\) sends the tensor product
of the \(\widetilde y_j\) for \(j\in J\) and the units in the remaining
factors to a representative of \(\prod_{j\in J}y_j\). Hence \eqref{eq:lift-evaluation} sends
every lift of the class represented by \eqref{eq:section-product}
to \(H^*(u_q)(\prod_{j\in J}y_j)\).

For \(q=r\) and \(y_1,\ldots,y_r\) as in Section~\ref{subsec:products},
we shall prove that the classes \(H^*(u_r)(y_J)\) are linearly
independent. Since \(H^*(f)(y_J)=t_J\), it suffices to factor
\(f\) through \(u_r\).

\begin{lemma}\label{fiber}
\resultbookmark[3]{Lemma}{fiber}
Let \(D\) be a commutative algebra object in complexes over \(\F_p\), and
let \(f\colon A\to D\) be a map of the underlying \(\mathbb E_2\)-algebras.
If the composite \(V\to A\to D\) is nullhomotopic as a map of complexes,
then for every \(q\ge1\) there is a map \(g\colon M^{\otimes_{A} q}\to D\)
in the derived category of \(\F_p\)-modules such that \(g\circ u_q=f\).
\end{lemma}
\begin{proof}
Put \(M_D=D\otimes_{A} M\). Evaluating the bottom row of
\eqref{eq:section-cofibers} at \(*\) gives the cofiber sequence
\(V\otimes A\xrightarrow{\theta(*)}A\xrightarrow{u(*)}M\),
where \(\theta(*)\) is the \(A\)-linear extension of the canonical
map \(V\to A\) induced by \(\V\to\A\). Extending scalars along
the underlying \(\mathbb E_1\)-algebra map \(f\) gives
\(V\otimes D\to D\to M_D\).
The \(D\)-linear map \(V\otimes D\to D\) is nullhomotopic
since its adjoint \(V\to A\xrightarrow{f}D\) is nullhomotopic
by hypothesis. We may thus choose a \(D\)-linear retraction
of \(D\to M_D\).

To obtain a left inverse of \(D\otimes_{A} u_q\), we compare
\(D\otimes_{A} M^{\otimes_{A} q}\) with \(M_D^{\otimes_D q}\).
By Dunn additivity~\cite[Theorem~5.1.2.2]{HA}, we may regard
\(f\) as a morphism of associative algebra objects in
\(\mathbb E_1\)-algebras. Let \(\mu_A\) and \(\mu_D\) denote
the \(q\)-fold multiplications of the commutative algebras \(A\)
and \(D\). The following square of \(\mathbb E_1\)-algebras
therefore commutes up to coherent homotopy.
\[
\begin{array}{ccc}
 A^{\otimes q}&\xrightarrow{\ \mu_A\ }&A\\
 \downarrow f^{\otimes q}&&\downarrow f\\
 D^{\otimes q}&\xrightarrow{\ \mu_D\ }&D .
\end{array}
\]

Let \(\iota_j\colon A\to A^{\otimes q}\)
be the inclusion into the \(j\)-th tensor factor.
As an $A^{\otimes q}$-module, $M^{\otimes q}$ is the
tensor product over $A^{\otimes q}$ of the modules
$A^{\otimes q}\otimes_{A,\iota_j}M$ for $1\le j\le q$.
Since \(\mu_A\) is a map of commutative algebras, extension
of scalars along \(\mu_A\) is symmetric monoidal and, by
\(\mu_A\circ\iota_j=\id_{A}\), sends each factor to \(M\). Hence
\[
 A\otimes_{A^{\otimes q}} M^{\otimes q}\simeq M^{\otimes_{A} q}.
\]
The same argument for \(\mu_D\) gives
\(D\otimes_{D^{\otimes q}}M_D^{\otimes q}\simeq M_D^{\otimes_D q}\).

Extending scalars along \(f^{\otimes q}\) takes \(M^{\otimes q}\)
to \(M_D^{\otimes q}\). Since
\(f\circ\mu_A\simeq\mu_D\circ f^{\otimes q}\) as maps of
\(\mathbb E_1\)-algebras, transitivity of extension of scalars
gives
\[
 D\otimes_{A} M^{\otimes_{A} q}
 \simeq D\otimes_{A^{\otimes q}}M^{\otimes q}
 \simeq D\otimes_{D^{\otimes q}}M_D^{\otimes q}
 \simeq M_D^{\otimes_D q}.
\]
Naturality with respect to \(u(*)\colon A\to M\) identifies
\(D\otimes_{A} u_q\) with the \(q\)-fold tensor product over \(D\)
of the map \(D\to M_D\).
The \(q\)-fold tensor product of the chosen retraction
therefore gives a left inverse of \(D\otimes_{A} u_q\).
Under the adjunction between extension and restriction of scalars
along \(f\), the left inverse corresponds to a map
\(g\colon M^{\otimes_{A} q}\to D\) with \(g\circ u_q=f\).
\end{proof}

\begin{proof}[Proof of Proposition~\ref{prop:double}]
\proofbookmark[3]{Proposition}{prop:double}
If \(r(d)=0\), both sides of \eqref{one} are one.
Assume \(r(d)>0\) and write \(r\) for \(r(d)\).
Take \(y_1,\ldots,y_r\), \(D\) and \(f\colon A\to D\) as in
Section~\ref{subsec:products}.

By \eqref{eq:truncated-fiber}, \(H^j(V)=0\) unless
\(2\le j<d\). Since \(H^*(D)\) is concentrated in degrees
divisible by \(d\), the composite \(V\to A\xrightarrow{f}D\)
induces zero on cohomology. Over \(\F_p\) the composite is
therefore nullhomotopic as a map of complexes.

By Lemma~\ref{fiber} with \(q=r\), there is a map \(g\colon M^{\otimes_{A} r}\to D\)
in the derived category of \(\F_p\)-modules such that \(g\circ u_r=f\).

By Lemma~\ref{lift}, for each \(J\subseteq\{1,\ldots,r\}\) we may
choose a lift
\(\eta_J\in H^{|J|d}(\Gamma\T_{\le\min(n,r)})\) of the class
represented by \eqref{eq:section-product}.
Composing \eqref{eq:lift-evaluation} with \(H^*(g)\), we obtain
\[
  \eta_J\longmapsto H^*(g)H^*(u_r)(y_J)=H^*(f)(y_J)=t_J.
\]
Since the \(t_J\) form a basis of \(H^*(D)\), the \(2^r\)
classes \(\eta_J\) are linearly independent. Each \(\eta_J\) has
degree \(|J|d\le d\cdot r\). Hence
\[
 2^r\le\sum_{j\le d\cdot r}\dim H^j(\Gamma\T_{\le\min(n,r)}).
\]
Lemma~\ref{cube} with \(q=r\) and \(N=d\cdot r\) gives \eqref{one}.

For the second assertion, suppose that \(\log B_{LX}(N)=O(N^\alpha)\) for some
\(0<\alpha<1\). It suffices to consider \(d\) with \(r(d)>0\),
in which case \(d\cdot r(d)\ge d\).
Since \(\binom{r(d)}{i}\le r(d)^i\) for \(0\le i\le\min(n,r(d))\),
the binomial theorem bounds the sum in \eqref{one} by
\((1+r(d) B_{\Omega X}(d-1))^n\).
Since \(r(d)\le B_{\Omega X}(d)\) and \(n\) is fixed,
\eqref{eq:based-exponential} gives
\[
 n\log\bigl(1+r(d) B_{\Omega X}(d-1)\bigr)=O(d).
\]
Taking logarithms in \eqref{one} and using
\(\log B_{LX}(d\cdot r(d))=O((d\cdot r(d))^\alpha)\), we obtain
\[
 r(d)\le C_1d+C_2(d\cdot r(d))^\alpha.
\]
If \(r(d)>2C_1d\), then \(r(d)^{1-\alpha}\le 2C_2d^\alpha\).
Thus \(r(d)=O(d+d^{\alpha/(1-\alpha)})\).
\end{proof}

\section{The kernel of the double cohomology suspension}\label{sec:susp}

\subsection{Factorization through primitives and indecomposables}\label{subsec:double-kernel}
Under condition~(\ref{itm:log-growth}) of Theorem~\ref{main},
Proposition~\ref{prop:double} gives a polynomial bound on
\(\sum_{d=3}^N r(d)\). To bound \(Q_{\Omega X}(N)\), it remains
to estimate the sum of the kernel dimensions in \eqref{eq:rank-kernel}.

\begin{proposition}\label{two}
\resultbookmark[3]{Proposition}{two}
If \(r(d)\) is polynomially bounded in \(d\), then
\(Q_{\Omega X}(N)\) is polynomially bounded in \(N\).
\end{proposition}

By Section~\ref{subsec:rank-kernel}, both suspensions in
\eqref{double} vanish on decomposable elements, and the image of
\(\sigma_{\Omega X}\) consists of primitive elements.
We also write \(\sigma_Y\) for the induced map on indecomposables.
In the group model of Section~\ref{subsec:loop-cover}, \(\pi\) is a
homomorphism, so \(\pi^*\) preserves primitives.
Thus for \(d\ge3\) the map induced by \eqref{double} factors as
{\thickmuskip=3mu\relax
\begin{equation}\label{eq:susp-factorization}
 \QQ H^{d}(\Omega X)
   \xrightarrow{\sigma_{\Omega X}} \PP H^{d-1}(\Omega^2 X)
   \xrightarrow{\pi^*} \PP H^{d-1}(\widetilde{\Omega^2 X})
   \longrightarrow \QQ H^{d-1}(\widetilde{\Omega^2 X})
   \xrightarrow{\sigma_{\widetilde{\Omega^2 X}}} H^{d-2}(\Omega\widetilde{\Omega^2 X}).
\end{equation}}
The kernel of the composite in \eqref{eq:susp-factorization}
has dimension at most the sum of the four kernel dimensions.
We sum the kernel dimensions for each map over
\(3\le d\le N+1\).
For the first arrow, \eqref{loss} with \(Y=\Omega X\) gives a bound
in terms of \(Q_{\Omega X}(N')\) for \(N'\le 1+N/2\).
For \(\pi^*\), \eqref{eq:cover-kernel} gives a logarithmic bound.
For the last two arrows we apply
\eqref{decomp} and \eqref{loss}, respectively, with
\(Y=\widetilde{\Omega^2 X}\). Both bounds involve
\(Q_{\widetilde{\Omega^2 X}}(N')\) only for \(N'\le N/2\).

By \eqref{eq:cover-generators},
\(Q_{\widetilde{\Omega^2 X}}(N')\le Q_{\Omega^2 X}(N')+O(1)\).
Applying \eqref{qa} with \(Y=\Omega X\) to \(Q_{\Omega^2 X}(N')\)
gives \eqref{eq:universal-cover-generators}. For \(1\le N'\le N/2\)
we therefore need only the values of \(Q_{\Omega X}\) through degree
\(1+N'\le 1+N/2\).
In Section~\ref{subsec:recursive} we use \eqref{eq:rank-kernel}
to derive the recursive inequality
\eqref{eq:generator-recursion} for \(Q_{\Omega X}(N+1)\) and then
prove Proposition~\ref{two} by induction on dyadic intervals.

We begin with the third arrow \(x\mapsto\bar x\), whose
kernel consists of the decomposable primitives. For odd \(p\) we
also use the following monomial argument in Step~2 of the proof of
Lemma~\ref{loop}.

Let \(A\) be a connected graded-commutative Hopf algebra of finite
type over \(\F_p\). We filter \(A\) by the powers \(\mathcal F^sA=(A^+)^s\)
of its augmentation ideal, with \(\mathcal F^0A=A\). The associated graded
algebra is
\[
 \gr A=\bigoplus_{s\ge0}\mathcal F^sA/\mathcal F^{s+1}A.
\]
Give \(A\otimes A\) the filtration
\[
 \mathcal F^s(A\otimes A)=\sum_{i+j=s}\mathcal F^iA\otimes \mathcal F^jA.
\]
Since \(\Delta(\mathcal F^sA)\subseteq \mathcal F^s(A\otimes A)\) for every \(s\ge0\),
\(\Delta\) induces a coproduct on \(\gr A\). For each Borel generator \(v\),
\[
 \Delta v-v\otimes1-1\otimes v
 {}\in A^+\otimes A^+\subseteq \mathcal F^2(A\otimes A).
\]
The class \(\bar v\in\QQ A=\mathcal F^1A/\mathcal F^2A\) is therefore primitive
in \(\gr A\).
Fix an ordering of the Borel generators.
The length of a monomial is the number of factors counted with
multiplicity. By the Borel decomposition in Section~\ref{sssec:borel},
the nonzero ordered monomials of length at least \(s\) form a basis
of \(\mathcal F^sA\), and those of length exactly \(s\) project to a basis
of \(\mathcal F^sA/\mathcal F^{s+1}A\).

The primitive subspace of $\gr A$ is spanned by
the nonzero powers $\bar v^{p^a}$, where $v$ ranges over the Borel
generators of $A$ and $a\ge0$. Indeed, the coproduct of a basis
monomial involving at least two variables contains a mixed term.
In each mixed term, the two monomial factors multiply to the
original monomial up to sign. Thus mixed terms from distinct
basis monomials cannot cancel.
For $m\ge1$ with $\bar v^m\ne0$, the binomial formula shows that
the coproduct of $\bar v^m$ has no mixed terms precisely when $m$
is a power of $p$.

The leading term of a nonzero decomposable primitive in \(A\) is
primitive in \(\gr A\) and has filtration degree at least two.
Thus the associated graded space of
\(\ker(\PP A\to\QQ A)=\PP A\cap \mathcal F^2A\) is contained
in the span of the powers \(\bar v^{p^a}\) with \(a\ge1\).

Now let \(Y\) be a path-connected \(H\)-space of finite type
and take \(A=H^*(Y)\), so that \(A^+=H^{>0}(Y)\).
For each \(a\ge1\), the degree bound \(p^a|v|\le N\) leaves at most
\(Q_Y(N/p^a)\) choices of \(v\). Since the filtration is finite
in each degree, we obtain for every \(N\ge0\)
\begin{equation}\label{decomp}
 \sum_{1\le j\le N}\dim\ker\bigl(\PP H^j(Y)\longrightarrow\QQ H^j(Y)\bigr)
       \le \sum_{a\ge1} Q_{Y}(N/p^a).
\end{equation}

\subsection{Two estimates from the Eilenberg--Moore spectral sequence}\label{subsec:em-estimates}
Let \(Y\) be a simply connected based space of finite type.
For the path fibration \(\Omega Y\to PY\to Y\), the Eilenberg--Moore
spectral sequence computes \(H^*(\Omega Y)\) from the cochains on
\(Y\) (see \cite[\S2.4, in particular Example~2.7]{NS}).

We filter the reduced bar construction on \(C^*(Y;\F_p)\)
by tensor length. The \(\ell\)-th stage is spanned by tensors
of length at most \(\ell\). The cochain differential induces the
length-preserving part \(d_0\) of the bar differential.
Taking cohomology with respect to \(d_0\) gives
\[
 E_1^{-\ell,m}\cong\bigl(\widetilde H^*(Y)^{\otimes\ell}\bigr)^m,
 \qquad \ell\ge0,
\]
where the term of length zero is \(\F_p\) in degree zero.
A tensor \([a_1\mid\cdots\mid a_\ell]\) of homogeneous classes
has length \(\ell\), internal degree \(m=\sum_{i=1}^\ell |a_i|\)
and total degree \(s=m-\ell\). The differential \(d_1\) is the
signed sum of the maps that replace
two adjacent factors \(a_i\mid a_{i+1}\) by \(a_i\smile a_{i+1}\).
Since \((E_1,d_1)\) is the reduced bar complex of \(H^*(Y)\),
we obtain
\[
 E_2^{-\ell,m}\cong\Tor^{H^*(Y)}_\ell(\F_p,\F_p)_m
 \quad\Longrightarrow\quad H^{m-\ell}(\Omega Y).
\]
Since \(\widetilde H^j(Y)=0\) for \(j<2\), every nonzero homogeneous
tensor of length \(\ell\) on the \(E_1\)-page has internal degree
\(m\ge2\ell\). Hence \(E_1^{-\ell,s+\ell}=0\) for \(\ell>s\).
Each \(E_1^{-\ell,s+\ell}\) is finite-dimensional because \(Y\)
is of finite type.
Thus \(E_r\) is finite-dimensional in each total degree for
\(r\ge1\), and the filtration on \(H^s(\Omega Y)\) is finite.
In particular, \(\Omega Y\) is of finite type.

Suppose now that \(Y\) is also an \(H\)-space and let \(j\ge2\).
Every tensor \([a]\) is a \(d_1\)-cycle. Since
\(d_1[a\mid b]=\pm[a\smile b]\), a tensor \([a]\) is a
\(d_1\)-boundary if and only if \(a\) is decomposable.
For \(r\ge2\), the target of \(d_r\colon E_r^{-1,j}\to E_r^{r-1,j-r+1}\)
is zero. Since the length-zero term is concentrated in degree zero,
\(E_\infty^{0,j-1}=0\). By \cite[Proposition~2.3]{Kr}, the cohomology
suspension on indecomposables is the edge homomorphism
\[
 \sigma_Y\colon \QQ H^j(Y)\cong E_2^{-1,j}
 \twoheadrightarrow E_\infty^{-1,j}
 \hookrightarrow H^{j-1}(\Omega Y).
\]
For each real \(N\ge0\), put
\[
 \kappa_Y(N)\mathrel{\coloneqq}\sum_{2\le j\le N}
       \dim\ker\bigl(\sigma_Y\colon\QQ H^j(Y)\to H^{j-1}(\Omega Y)\bigr).
\]

\begin{lemma}\label{loop}
\resultbookmark[3]{Lemma}{loop}
Let \(Y\) be a simply connected \(H\)-space of finite type.
For \(N\ge1\) we have
\begin{align}
 Q_{\Omega Y}(N)&\le 2\sum_{\substack{a\ge0\\p^a\le N}}
                         Q_{Y}(1+N/p^a), \label{qa}\\
 \kappa_{Y}(N)&\le 2\sum_{\substack{a\ge1\\p^a\le N-2}}
                         Q_{Y}(1+(N-2)/p^a). \label{loss}
\end{align}
\end{lemma}

In Step~2 of the proof of Lemma~\ref{loop} we write the graded
dual of \((E_r,d_r)\), \(r\ge2\), as a direct sum of Koszul complexes.
We recall the construction for a finite sequence (see \cite[\S4.5]{Weibel}).
Let \(a_1,\ldots,a_m\) be
central elements of a ring \(R\). The \emph{Koszul chain complex}
\(K_\bullet\) on \(a_1,\ldots,a_m\) is the tensor product over \(R\)
of the two-term complexes
\[
 0\longrightarrow R\xrightarrow{a_i}R\longrightarrow 0
 \qquad (1\le i\le m)
\]
in degrees one and zero. For \(I\subseteq\{1,\ldots,m\}\), let
\(e_I\) be the tensor whose \(i\)-th factor is \(1\in R\) in degree
one for \(i\in I\) and in degree zero for \(i\notin I\). Then
\[
 K_j=\bigoplus_{|I|=j}e_I R,\qquad
 d_K e_I=\sum_{\nu=1}^j(-1)^{\nu-1}e_{I\setminus\{i_\nu\}}a_{i_\nu}
 \quad\text{for }I=\{i_1<\cdots<i_j\}.
\]
The sequence \(a_1,\ldots,a_m\) is \emph{regular} if
\((a_1,\ldots,a_m)\ne R\) and multiplication by \(a_i\) is injective on
\(R/(a_1,\ldots,a_{i-1})\) for each \(i\).
For a regular sequence, \cite[Corollary~4.5.5]{Weibel} gives
\[
 H_0(K_\bullet)\cong R/(a_1,\ldots,a_m),\qquad
 H_j(K_\bullet)=0\quad (j>0).
\]

For a right \(R\)-module \(U\), the \emph{Koszul cochain complex}
used in Section~\ref{subsec:koszul} is \(\Hom_R(K_\bullet,U)\)
with differential \(\delta f=f\circ d_K\). No regularity assumption
on \(a_1,\ldots,a_m\) is needed to define \(\delta\).
Under the identification
\(\Hom_R(K_j,U)\cong\bigoplus_{|I|=j}U\), a cochain \(\mathbf z_j\)
has coordinates \(z_I=\mathbf z_j(e_I)\), and
\(\delta\) is given by
\begin{equation}\label{eq:koszul-differential}
 (\delta\mathbf z_j)_J
 =\sum_{\nu=1}^{j+1}(-1)^{\nu-1}z_{J\setminus\{i_\nu\}}a_{i_\nu},
 \qquad J=\{i_1<\cdots<i_{j+1}\}.
\end{equation}

\begin{proof}[Proof of Lemma~\ref{loop}]
We use the Hopf algebra structure on the Eilenberg--Moore
spectral sequence described in
\cite[\S2, (2.1)--(2.5)]{Kane} and
\cite[\S2, (2.1), Proposition~2.3 and Theorem~2.4]{Kr}.
For a related calculation, see \cite[pp.~72--73]{Cl}.

\emph{Step~1. The dual spectral sequence and the structure of \(E_2^\#\).}
Dualizing in each total degree gives a spectral sequence
\((E_r^\#,d_r^\#)\) converging to \(H_*(\Omega Y)\).
In terms of bar length \(\ell\) and total degree \(s=m-\ell\), we have
\[
 (E_r^\#)_{\ell,s}=(E_r^{-\ell,s+\ell})^\#,\qquad
 d_r^\#\colon (E_r^\#)_{\ell,s}\longrightarrow (E_r^\#)_{\ell+r,s-1}.
\]
The filtration on \(H_*(\Omega Y)\) is dual to the bar filtration
on \(H^*(\Omega Y)\). Since the coproduct on \(H_*(\Omega Y)\)
is dual to the cup product, \(\gr H_*(\Omega Y)\cong E_\infty^\#\)
as graded coalgebras.

For \(j\ge2\), we have \((E_2^\#)_{1,j-1}\cong(\QQ H^j(Y))^\#\).
Since no differential enters \((E_r^\#)_{1,j-1}\) for \(r\ge2\),
dualizing the edge homomorphism \(\sigma_Y\) gives
\begin{equation}\label{eq:susp-kernel-ranks}
 \dim\ker\bigl(\sigma_Y\colon\QQ H^j(Y)\to H^{j-1}(\Omega Y)\bigr)
 =\sum_{r\ge2}\rank\bigl(d_r^\#\colon (E_r^\#)_{1,j-1}
       \longrightarrow (E_r^\#)_{r+1,j-2}\bigr).
\end{equation}
To estimate the ranks in \eqref{eq:susp-kernel-ranks}, we first
compute \(E_2^\#\) using the Borel decomposition of \(H^*(Y)\)
in Section~\ref{sssec:borel}. On the cohomological \(E_2\)-page,
the product is the shuffle product and the coproduct is deconcatenation.
A Borel generator \(v\) of height \(h\) contributes a primitive
generator of \(E_2^\#\) in bidegree \((1,|v|-1)\).
For \(h=2\), the bar
construction on the factor generated by \(v\) gives a divided
power Hopf algebra, so the length-one generator of \(E_2^\#\)
is polynomial.
For \(h>2\), including \(h=\infty\), the length-one generator
is exterior. If \(2<h<\infty\), the class dual to
\([v\mid v^{h-1}]\) gives a second primitive generator of
bidegree \((2,h|v|-2)\). The length-two generator is polynomial
and has even total degree.

For odd \(p\), the generators of even total degree are polynomial
and those of odd total degree are exterior.

For \(p=2\), we take as polynomial variables the length-two
generators and the squares of the polynomial generators of
length one. The squarefree products of the length-one generators
form a basis of \(E_2^\#\) over the polynomial algebra in the
length-two variables.
Since squaring is additive, the square of any linear combination
of length-one generators is a linear form, possibly zero, in the
length-two variables. After a homogeneous change of basis in length
one, the squarefree products of the new basis elements therefore
span \(E_2^\#\) over the polynomial algebra.
Multiplying the new squarefree products by monomials in the
length-two variables gives a spanning family with as many elements
in each bidegree as the original basis.
Hence the new squarefree products form a basis over
the polynomial algebra and remain a basis after quotienting
by powers of the length-two variables.

\emph{Step~2. Primitive elements on successive pages.}
We prove by induction on \(r\ge2\) that, after homogeneous changes
of basis, a monomial basis of \(E_r^\#\) is obtained from the basis
in Step~1 by omitting some length-one generators and truncating
some polynomial variables at powers of \(p\). We also prove that
\(\PP(E_r^\#)\) is spanned by the surviving length-one generators
and the nonzero powers \(x^{p^a}\) of the polynomial variables \(x\),
with \(a\ge0\).

For \(r=2\) and odd \(p\), we apply the monomial argument
of Section~\ref{subsec:double-kernel}.
For \(p=2\), expand the exponents of the length-two variables
in base two. By Step~1, each basis monomial is then a product of
distinct length-one generators and distinct powers \(x^{2^a}\)
of length-two variables \(x\). Since each factor is primitive,
the coproduct is a sum over all choices of factors for the left
tensor component. Distinct choices give distinct basis tensors,
and each basis tensor determines the original monomial.
Hence no mixed terms cancel.

For the induction step, let \(u\) be a bihomogeneous primitive
generator of \(E_r^\#\) with \(d_r^\#u\ne0\). Since \(d_r^\#\) preserves
primitives and increases length by \(r\), \(d_r^\#u\) is primitive
of length at least \(r+1\ge3\). By the induction hypothesis,
\(d_r^\#u\) is a linear combination of powers \(x^{p^a}\) of even
total degree. Since \(d_r^\#\) lowers total degree by one,
\(u\) has odd total degree and hence length one.

The length \(r+1\) of \(d_r^\#u\) determines the common
exponent \(p^a\) of the powers in \(d_r^\#u\). For odd \(p\), the lengths \(p^a\)
and \(2p^b\) have opposite parity. For \(p=2\), all polynomial
variables have length two. Each relation \(x^{p^b}=0\) imposed by an
earlier differential \(d_t^\#\) has length \(t+1<r+1\).
Any power of \(x\) of length \(r+1\) is therefore divisible by
\(x^{p^b}\) and vanishes in \(E_r^\#\).
Hence only untruncated variables occur in \(d_r^\#u\).

Choose a homogeneous basis of the length-one subspace of odd
total degree adapted to \(\ker d_r^\#\). Let \(u_i\) denote the
basis elements with \(d_r^\#u_i\ne0\). Since \(\F_p\) is perfect,
each \(d_r^\#u_i\) is the \(p^a\)-th power of a linear form in
the untruncated variables. The independence of the \(d_r^\#u_i\)
implies that the linear forms are independent. We can therefore
take the linear forms as part of a new homogeneous system of
polynomial variables.

Since the \(u_i\) have odd total degree, the Leibniz rule gives
\[
 d_r^\#(u_{i_1}\cdots u_{i_k})
 =\sum_{\nu=1}^k(-1)^{\nu-1}
 u_{i_1}\cdots\widehat{u}_{i_\nu}\cdots u_{i_k}\,d_r^\#u_{i_\nu}
 \qquad(i_1<\cdots<i_k).
\]
On squarefree products of the \(u_i\), \(d_r^\#\) agrees with the
Koszul differential for the sequence \((d_r^\#u_i)_i\).
The remaining length-one generators and the polynomial variables
are \(d_r^\#\)-cycles. For \(p=2\), each \(u_i^2\) is a cycle and,
by Step~1, a linear form in the length-two variables.

We grade the basis monomials by the number of factors \(u_i\).
By Step~1 and the induction hypothesis, \((E_r^\#,d_r^\#)\) then
splits as a direct sum of copies of the Koszul complex on
\((d_r^\#u_i)_i\) over the subalgebra of \(E_r^\#\) generated by the
polynomial variables, with the truncation relations imposed on
earlier pages.
The summands are indexed by squarefree products of the
remaining exterior generators for odd \(p\) and of the remaining
length-one generators for \(p=2\).
Since the \(d_r^\#u_i\) are powers of distinct untruncated
variables, every finite subsequence is regular.
Applying \cite[Corollary~4.5.5]{Weibel} to each finite
subsequence and passing to the filtered colimit, we conclude that
the homology of each summand is concentrated in Koszul degree zero.

By the formula for \(H_0(K_\bullet)\), we obtain a monomial
basis of \(E_{r+1}^\#\) by
omitting the \(u_i\) and imposing the relations \(d_r^\#u_i=0\)
on the polynomial variables.
Each tensor factor in the coproduct of a basis monomial
divides the monomial, so truncation introduces no new
cancellations. The coproduct calculation for \(E_2^\#\)
therefore applies to \(E_{r+1}^\#\), completing the induction.
Every element of \(\bigl[\PP(E_{r+1}^\#)\bigr]_{\ell,s}\) is thus represented
by a \(d_r^\#\)-cycle in \(\bigl[\PP(E_r^\#)\bigr]_{\ell,s}\). It follows that
\begin{equation}\label{eq:primitive-dimensions}
 \dim\bigl[\PP(E_{r+1}^\#)\bigr]_{\ell,s}\le
 \dim\bigl[\PP(E_r^\#)\bigr]_{\ell,s}\qquad(r\ge2).
\end{equation}

\emph{Step~3. Proof of \eqref{qa} and \eqref{loss}.}
The leading term of a nonzero primitive in \(H_*(\Omega Y)\)
is primitive in \(\gr H_*(\Omega Y)\cong E_\infty^\#\).
By the perfect pairing in Section~\ref{sssec:borel} and
\eqref{eq:primitive-dimensions},
\[
 Q_{\Omega Y}(N)=\sum_{1\le s\le N}\dim\PP H_s(\Omega Y)
 \le \sum_{\substack{1\le s\le N\\ \ell\ge1}}
       \dim\bigl[\PP(E_2^\#)\bigr]_{\ell,s}.
\]

Since all elements of length one are primitive and \(d_r^\#\)
preserves primitives, \(d_r^\#\) maps \((E_r^\#)_{1,j-1}\)
into \(\bigl[\PP(E_r^\#)\bigr]_{r+1,j-2}\). Distinct pairs \((r,j)\) give distinct
bidegrees. Summing \eqref{eq:susp-kernel-ranks} over \(2\le j\le N\)
and applying \eqref{eq:primitive-dimensions}, we obtain
\[
 \kappa_Y(N)\le
 \sum_{\substack{0\le s\le N-2\\ \ell\ge3}}
     \dim\bigl[\PP(E_2^\#)\bigr]_{\ell,s}.
\]
By Step~2, \(\PP(E_2^\#)\) is spanned by the nonzero powers
\(x^{p^a}\), where \(x\) ranges over the primitive generators
of \(E_2^\#\) in Step~1 and \(a\ge0\).
For \(p=2\) and a polynomial generator \(x\) of length one, we
count \((x^2)^{2^a}=x^{2^{a+1}}\) among the powers of \(x\).

Each Borel generator \(v\) of \(H^*(Y)\) contributes at most two
primitive generators of \(E_2^\#\), each of length at most two
and total degree at least \(|v|-1\). A \(p^a\)-th power contributes
to the bound for \(Q_{\Omega Y}(N)\) only if
\(p^a(|v|-1)\le N\). Since \(|v|\ge2\), we have \(p^a\le N\)
and at most \(Q_Y(1+N/p^a)\) choices of \(v\) for each \(a\).
Summing over \(a\ge0\) gives \eqref{qa}. For \(\kappa_Y(N)\), the
restriction \(\ell\ge3\) excludes \(a=0\), and the degree bound
becomes \(p^a(|v|-1)\le N-2\). Summing over \(a\ge1\) with
\(p^a\le N-2\) gives \eqref{loss}.
\end{proof}

\subsection{Passage to the universal cover of \texorpdfstring{\(\Omega^2 X\)}{\unichar{937}\texttwosuperior X}}\label{subsec:loop-cover}
To apply \eqref{decomp} and \eqref{loss} to the last two arrows in
\eqref{eq:susp-factorization}, we must first show that
\(\widetilde{\Omega^2 X}\) is of finite type. We use cyclic covers
to compare \(Q_{\widetilde{\Omega^2 X}}\) with \(Q_{\Omega^2 X}\)
and to estimate the kernel of \(\pi^*\) on primitives.

The group \(\pi_1(\Omega^2 X)\) is finitely generated.
Indeed, \(X\) is a finite \(2\)-connected CW complex, so
\(\pi_1(\Omega^2 X)\cong\pi_3(X)\cong H_3(X;\Z)\) by the Hurewicz
theorem.
Since \(\Omega X\) is simply connected and of finite type,
\(\Omega^2 X\) is of finite type over \(\F_p\)
by Section~\ref{subsec:em-estimates}.

We model \(\Omega^2 X\) by the connected topological group obtained
by realizing the simplicial loop group of a reduced simplicial model
of \(\Omega X\). The loop group equivalence respects
multiplication up to homotopy and hence identifies the Hopf
algebra structures. By naturality of the cohomology suspension,
we may use the group model in \eqref{eq:susp-factorization}.
The universal covering homomorphism \(\pi\colon\widetilde{\Omega^2 X}\to\Omega^2 X\)
has discrete central kernel.

\begin{lemma}\label{cover}
\resultbookmark[3]{Lemma}{cover}
The universal cover $\widetilde{\Omega^2 X}$ is of finite type over \(\F_p\).
For \(N\ge0\) we have
\begin{gather}
 Q_{\widetilde{\Omega^2 X}}(N)\le Q_{\Omega^2 X}(N)+O(1), \label{eq:cover-generators}\\
 \sum_{1\le j\le N}\dim\ker\bigl(\pi^*\colon
       \PP H^j(\Omega^2 X)\to\PP H^j(\widetilde{\Omega^2 X})\bigr)
       =O(\log(2+N)). \label{eq:cover-kernel}
\end{gather}
\end{lemma}
\begin{proof}
Write \(\pi_1(\Omega^2 X)\) as a finite direct sum of cyclic groups.
Starting with \(Y=\Omega^2 X\), we pass at each step to the
connected cover \(Y'\to Y\) corresponding to the kernel of the
projection of \(\pi_1(Y)\) onto one cyclic summand. Each covering
map is a homomorphism of connected topological groups.
The composite of the cyclic covers is \(\pi\).
For each finite cyclic cover we apply the first identity in
\eqref{eq:primitive-ideal} to the Gysin sequence of an associated
circle bundle. We use the second identity to prove
\eqref{eq:cover-kernel}.

\smallskip
\noindent
\textbf{Claim.}
Let \(A\) be a connected graded-commutative Hopf algebra and let
\(v\in\PP A\) be homogeneous of height \(h\).
Then
\begin{equation}\label{eq:primitive-ideal}
 \ann(v)=
 \begin{cases}
 (v^{h-1}) & h<\infty,\\
 0 & h=\infty,
 \end{cases}
 \qquad
 \PP A\cap(v)=\operatorname{span}_{\F_p}\{v^{p^a}:a\ge0\}.
\end{equation}

\begin{proof}[Proof of the claim.]
\renewcommand{\qedsymbol}{\(\scriptstyle\blacksquare\)}%
For \(v=0\), \eqref{eq:primitive-ideal} follows from \(h=1\).
Suppose \(v\ne0\). Write any nonzero homogeneous element of \(A\)
as \(v^jy\), where \(j\) is maximal and \(y\) is homogeneous.
Let \(q\colon A\to A/(v)\) be the quotient map.
For \(k\in\{j,j+1\}\), primitivity of \(v\) implies that the
component of \((q\otimes\id_A)\Delta(v^ky)\) in bidegree
\((|y|,k|v|)\) is
\[
 (-1)^{k|v||y|}q(y)\otimes v^k.
\]
Since \(j\) is maximal, \(q(y)\ne0\).
Taking \(k=j+1\), we see that \(v^{j+1}y=0\) if and only if
\(v^{j+1}=0\), proving the first identity in \eqref{eq:primitive-ideal}.

For the second identity in \eqref{eq:primitive-ideal}, suppose
that \(j>0\) and \(v^jy\) is primitive. Taking \(k=j\) gives a
nonzero component in bidegree \((|y|,j|v|)\). Since \(j|v|>0\),
primitivity forces \(|y|=0\), so \(y\in\F_p\).
By the binomial formula, a nonzero power \(v^j\) is primitive
precisely when \(j\) is a power of \(p\).
\end{proof}

Suppose first that the chosen summand of \(\pi_1(Y)\) is
infinite cyclic.
The projection \(\pi_1(Y)\to\Z\) is induced by a map \(Y\to S^1\) with homotopy
fiber \(Y'\). The deck transformations are translations in the
connected group \(Y'\) and hence act trivially on \(H^*(Y')\).
Let \(\eta\in H^1(Y)\) be the pullback of a generator of \(H^1(S^1)\).
By Section~\ref{sssec:loop-fibrations}, the Serre spectral sequence
of \(Y'\to Y\to S^1\) has only two nonzero columns and collapses
at \(E_2\). Pullback along \(Y'\to Y\) is the edge homomorphism
\[
 H^j(Y)\longrightarrow E_\infty^{0,j}=E_2^{0,j}\cong H^j(Y').
\]
Multiplication by \(\eta\) induces an isomorphism
\(E_\infty^{0,j}\to E_\infty^{1,j}\) for each \(j\).
Since the filtration has only two steps, pullback induces an
isomorphism \(H^*(Y)/(\eta)\cong H^*(Y')\).

If the chosen summand has finite order \(m\), we identify it
with the group
\(\mu_m\subset S^1\) of \(m\)th roots of unity.
Let \(\chi\colon\pi_1(Y)\to\mu_m\) be the projection and put
\[
 P=(\widetilde Y\times S^1)/
       \{(g,\chi(g)^{-1}):g\in\pi_1(Y)\}.
\]
The projection \(P\to Y\) is a principal circle bundle.
The map \(z\mapsto[z,1]\) descends to an isomorphism from
\(Y'=\widetilde Y/\ker\chi\) onto the kernel of the homomorphism
\(P\to S^1\) given by \([z,t]\mapsto t^m\). The composite
\(Y'\hookrightarrow P\to Y\) is the covering map. Thus pullback factors as
\[
 H^*(Y)\longrightarrow H^*(P)\longrightarrow H^*(Y').
\]
Since \(P\to S^1\) is a principal \(Y'\)-bundle with \(Y'\)
connected, the monodromy acts trivially on \(H^*(Y')\).
As in the infinite cyclic case, the Serre spectral sequence of
\(Y'\to P\to S^1\) shows that the restriction
\(H^*(P)\to H^*(Y')\) is surjective with kernel generated by
the pullback of a generator of \(H^1(S^1)\) along \(P\to S^1\).

Let $L$ be the line bundle associated with $P\to Y$ and
\(\mu\colon Y\times Y\to Y\) the multiplication map. Since
$\chi(\mu_*(g_1,g_2))=\chi(g_1)\chi(g_2)$ for $g_1,g_2\in\pi_1(Y)$,
we have $\mu^*L\cong L\boxtimes L$. Thus the Euler class $e\in H^2(Y)$ of $P\to Y$ is primitive.

Let $h$ be the height of $e$. The Gysin sequence for $P\to Y$
identifies the kernel of $H^*(Y)\to H^*(P)$ with $(e)$ and the image
of integration along the fiber with \(\ann(e)\).
If \(h=\infty\), then \(\ann(e)=0\) by \eqref{eq:primitive-ideal},
so \(H^*(Y)\to H^*(P)\) is surjective.
If \(h<\infty\), then \(\ann(e)=(e^{h-1})\). Choose
\(u\in H^{2h-1}(P)\) whose integral along the fiber is \(e^{h-1}\).
The projection formula now shows that \(u\) and the image of
\(H^*(Y)\) generate \(H^*(P)\) as an algebra.

For each cyclic cover \(Y'\to Y\) in the construction, \(H^*(Y')\)
is generated by the image of \(H^*(Y)\) and at most one additional
homogeneous class. Hence \(Y'\) is of finite type over \(\F_p\)
whenever \(Y\) is, and \(Q_{Y'}(N)\le Q_Y(N)+1\).
Iterating over the finitely many cyclic covers shows that
\(\widetilde{\Omega^2 X}\) is of finite type and gives
\eqref{eq:cover-generators}.

We factor \(\pi^*\) using the pullback \(H^*(Y)\to H^*(Y')\)
for each infinite cyclic cover and the two maps
\(H^*(Y)\to H^*(P)\to H^*(Y')\) for each finite cyclic cover.
Each map is induced by a group homomorphism and hence preserves
primitives.
The kernel of each map is the ideal \((v)\) generated by a
primitive element \(v\), either the Euler class \(e\) or a class of degree one.
For \(v\ne0\), the second identity in \eqref{eq:primitive-ideal}
shows that the kernel on primitives in degrees at most \(N\)
is spanned by the powers \(v^{p^a}\) with \(p^a|v|\le N\).
There are \(O(\log(2+N))\) possible values of \(a\).
Summing the kernel dimensions over the finitely many factors
of \(\pi^*\) gives
\eqref{eq:cover-kernel}.
\end{proof}

\subsection{A recursive estimate for the number of generators}\label{subsec:recursive}

\begin{proof}[Proof of Proposition~\ref{two}]
\proofbookmark[3]{Proposition}{two}
Suppose that \(r(d)=O(d^\beta)\) for some \(\beta\ge0\).

\emph{Step~1. Derivation of the recursive inequality.}
Let \(N\ge1\) be real. Summing the kernel dimensions of the first
suspension in \eqref{eq:susp-factorization} over \(3\le d\le N+1\)
gives at most \(\kappa_{\Omega X}(N+1)\), since the sum defining
\(\kappa_{\Omega X}\) starts in degree two.
For the remaining three arrows we sum over \(2\le d-1\le N\).
By \eqref{eq:cover-kernel}, the sum for \(\pi^*\) is
\(O(\log(2+N))\).
For the third arrow we use \eqref{decomp} with \(Y=\widetilde{\Omega^2 X}\).
The kernel dimensions of the second suspension sum to
\(\kappa_{\widetilde{\Omega^2 X}}(N)\).
Thus \eqref{eq:rank-kernel} with upper limit \(\lfloor N+1\rfloor\) gives
\begin{equation}\label{eq:four-kernel-bounds}
 \begin{aligned}
 Q_{\Omega X}(N+1)&\le \sum_{3\le d\le N+1}r(d)
       +\kappa_{\Omega X}(N+1)+O(\log(2+N))\\
     &\qquad+\sum_{a\ge1} Q_{\widetilde{\Omega^2 X}}(N/p^a)
             +\kappa_{\widetilde{\Omega^2 X}}(N).
 \end{aligned}
\end{equation}
The term \(O(\log(2+N))\) includes \(\dim\QQ H^2(\Omega X)\).
By \eqref{eq:cover-generators} and \eqref{qa} with \(Y=\Omega X\),
\begin{equation}\label{eq:universal-cover-generators}
 Q_{\widetilde{\Omega^2 X}}(N')\le C+
        2\sum_{b\ge0}Q_{\Omega X}(1+N'/p^b)\qquad(N'\ge1).
\end{equation}
The terms with \(p^b>N'\) in \eqref{eq:universal-cover-generators}
vanish since \(\QQ H^1(\Omega X)=0\).

To bound the last two terms in \eqref{eq:four-kernel-bounds}
by a single sum, put \(\lambda_a=\min\{1/2,\,2p^{-a}\}\)
for \(a\ge1\).
By definition, \(N/p^a\le\lambda_a N\) and, for \(p^a\le N-2\),
\[
 1+\frac{N-2}{p^a}\le\min\left\{\frac N2,\frac{2N}{p^a}\right\}
 =\lambda_a N.
\]
By \eqref{loss} with \(Y=\Omega X\) and the monotonicity of
\(Q_{\Omega X}\),
\[
 \kappa_{\Omega X}(N+1)\le 2\sum_{a\ge1}Q_{\Omega X}(1+N/p^a)
 \le 2\sum_{a\ge1}Q_{\Omega X}(1+\lambda_a N).
\]
Since \(Q_{\widetilde{\Omega^2 X}}(N/p^a)=0\) for \(p^a>N\),
\eqref{loss} with \(Y=\widetilde{\Omega^2 X}\) and the monotonicity
of \(Q_{\widetilde{\Omega^2 X}}\) give
\[
 \sum_{a\ge1}Q_{\widetilde{\Omega^2 X}}(N/p^a)
 +\kappa_{\widetilde{\Omega^2 X}}(N)
 \le 3\sum_{\substack{a\ge1\\p^a\le N}}
 Q_{\widetilde{\Omega^2 X}}(\lambda_a N).
\]
Since \(\lambda_a N\ge N/p^a\ge1\) for \(p^a\le N\), we may
apply \eqref{eq:universal-cover-generators} with \(N'=\lambda_a N\).
The constant terms contribute
\(3C\lfloor\log_p N\rfloor=O(\log(2+N))\).
In the double sum we extend the range of \(a\) to all \(a\ge1\)
and absorb the bound
for \(\kappa_{\Omega X}(N+1)\) into the terms with \(b=0\).
Since \(\sum_{3\le d\le N+1}r(d)=O(N^{\beta+1})\),
\eqref{eq:four-kernel-bounds} now gives
\begin{equation}\label{eq:generator-recursion}
 Q_{\Omega X}(N+1)\le C_1 N^{\beta+1}
    +C_2\sum_{a\ge1,\ b\ge0}Q_{\Omega X}\left(1+\frac{\lambda_a N}{p^b}\right).
\end{equation}

\emph{Step~2. Induction on dyadic intervals.}
Since \(\lambda_a/p^b\le1/2\) and
\(\sum_{a\ge1,\,b\ge0}\lambda_a/p^b<\infty\), we may choose
\(m>\beta+1\) such that
\[
 C_2\sum_{a\ge1,\,b\ge0}\left(\frac{\lambda_a}{p^b}\right)^m<\frac12.
\]
Fix \(C_3\ge2C_1\). We prove by induction on \(i\ge0\) that
\(Q_{\Omega X}(N+1)\le C_3N^m\) for \(0\le N<2^i\).
For \(i=0\), simple connectivity of \(\Omega X\) gives
\(Q_{\Omega X}(N+1)=0\) for \(0\le N<1\).

For the induction step, let \(2^i\le N<2^{i+1}\).
Then \(\lambda_a N/p^b<2^i\) for all \(a\ge1\) and \(b\ge0\).
Hence \eqref{eq:generator-recursion} and the induction hypothesis give
\[
 Q_{\Omega X}(N+1)\le C_1N^{\beta+1}+\tfrac12 C_3N^m\le C_3N^m.\qedhere
\]
\end{proof}

\section{Polynomial growth of based loop homology}\label{sec:depth}

\subsection{Reduction to a dyadic estimate}\label{subsec:dyadic}
By Propositions~\ref{prop:double} and~\ref{two}, condition~(\ref{itm:log-growth})
of Theorem~\ref{main} gives a polynomial bound on \(Q_{\Omega X}\).
The upper bound for \(B_{\Omega X}(N)\) in
\eqref{eq:generator-count}, however, is exponential in \(Q_{\Omega X}(N)\).

\begin{proposition}\label{three}
\resultbookmark[3]{Proposition}{three}
If \(Q_{\Omega X}\) is polynomially bounded, then so is \(B_{\Omega X}\).
\end{proposition}

For odd \(p\), Proposition~\ref{three} follows from earlier
results whenever \(H_*(\Omega X;\F_p)\) is isomorphic as a graded
Hopf algebra to the universal enveloping algebra \(U(L)\) of a graded
Lie algebra \(L\). Since \(X\) is \(2\)-connected, Halperin's
theorem~\cite{Hal92} gives such an isomorphism for every odd prime
\(p\) with \(n\le 2p\). The algebra \(U(L)\) has finite
depth~\cite[Theorem~A]{FHLT} and hence finite
polydepth~\cite[(1)]{FHT03}. If \(Q_{\Omega X}\) is polynomially
bounded, then \(L\) has polynomial growth because
\(L\) embeds in \(\PP H_*(\Omega X;\F_p)\).
Thus \(L\) is solvable by~\cite[Theorem~5]{FHT03},
and \cite[Theorem~3]{FHT03} implies that \(U(L)\) has polynomial
growth. The proof below applies to every prime \(p\) and requires
no such isomorphism.

For each integer \(N\ge1\), the difference
\(Q_{\Omega X}(N)-Q_{\Omega X}(N/2)\) counts the Borel
generators \(x_{\ell}\) chosen in Section~\ref{sssec:borel} whose
degrees lie in \((N/2,N]\).
To prove Proposition~\ref{three}, it suffices to show
that a polynomial bound on \(Q_{\Omega X}\) implies
\begin{equation}\label{thin}
 Q_{\Omega X}(N)-Q_{\Omega X}(N/2)=O(\log(2+N)).
\end{equation}
Indeed, for \(2^{k-1}<N\le 2^k\), summing \eqref{thin} over
the powers of two \(2^i\), \(0\le i\le k\), gives
\[
 Q_{\Omega X}(N)\le Q_{\Omega X}(2^k)
 =O\bigl((k+1)^2\bigr)=O\bigl(\log^2(2+N)\bigr).
\]
By \eqref{eq:generator-count},
\[
             B_{\Omega X}(N)\le p^{nQ_{\Omega X}(N)}
                       \le\exp\big(O(\log^2(2+N))\big).
\]
Since \(\log^2(2+N)=o(\sqrt N)\), for every \(c>0\) we have
\(B_{\Omega X}(N)<\exp(c\sqrt N)\) for all sufficiently large \(N\).
The growth alternative of F\'elix, Halperin and Thomas~\cite[Theorem~A]{FHT}
therefore implies that \(B_{\Omega X}\) is polynomially bounded.

Throughout this section, we write \(H^*=H^*(\Omega X;\F_p)\) and
\(H_*=H_*(\Omega X;\F_p)\). Since \(\Omega X\) is of finite type, the
Kronecker pairing identifies \(H_*\) with \((H^*)^\#\) and
\(H^*\) with \((H_*)^\#\) (see Section~\ref{sssec:borel}).

In Section~\ref{subsec:quotients} we construct a finite-dimensional Hopf
quotient \(A_*(N)\) of \(H_*\) and a graded-commutative subalgebra
\(C_*(N)\subseteq A_*(N)\) with one generator for each \(x_\ell\)
of degree in \((N/2,N]\).
We prove \eqref{thin} in Section~\ref{subsec:koszul} by combining
the Ext calculations of Section~\ref{subsec:finite-depth} with the
Koszul argument of Lemma~\ref{koszul}.

\subsection{Finite-dimensional Hopf quotients}\label{subsec:quotients}
For each integer $N\ge 1$, put
\[
 A^*(N)=\bigl\langle x_{\ell} : |x_{\ell}|\le N\bigr\rangle_{\mathrm{alg}}\subseteq H^*,
 \qquad B^*(N)=H^*/\bigl(A^{>0}(N)H^*\bigr).
\]
Since the Borel generators of degree at most \(N\) form a minimal
set of homogeneous algebra generators of \(A^*(N)\)
(see Section~\ref{sssec:borel}), we have
\[
 \dim_{\F_p}\QQ(A^*(N))=Q_{\Omega X}(N).
\]
By \eqref{eq:uniform-power}, each \(x_\ell\) has height
\(h_\ell\le p^n\). Thus \(A^*(N)\) is finite-dimensional, with top degree
\begin{equation}\label{eq:top-degree}
 t(N)=\max\{j:A^j(N)\ne0\}
     =\sum_{|x_{\ell}|\le N}(h_{\ell}-1)|x_{\ell}|
     \le p^n N Q_{\Omega X}(N).
\end{equation}
For \(|x_\ell|\le N\), the coproduct \(\Delta x_\ell\) lies in
\(A^*(N)\otimes A^*(N)\) because \(A^j(N)=H^j\) for \(j\le N\).
Thus \(A^*(N)\) is a Hopf subalgebra of \(H^*\). Graded commutativity of \(H^*\)
implies that \(A^{>0}(N)H^*\) is a Hopf ideal. The basis monomials of \(H^*\)
involving only generators of degree greater than \(N\) project
to a basis of \(B^*(N)\). Write \(A_*(N)=(A^*(N))^\#\) and
\(B_*(N)=(B^*(N))^\#\) for the graded duals. The inclusion and
quotient maps and their duals give
\[
 A^*(N)\hookrightarrow H^*\twoheadrightarrow B^*(N),
 \qquad
 B_*(N)\hookrightarrow H_*\xrightarrow{\pi_N} A_*(N).
\]

For each \(x_{\ell}\) with \(N/2<|x_{\ell}|\le N\), let
\(\xi_{\ell}\in A_{|x_\ell|}(N)\) be the functional dual to \(x_{\ell}\) with
respect to the monomial basis of \(A^*(N)\). Put
\[
 C_*(N)=\bigl\langle \xi_\ell:N/2<|x_\ell|\le N\bigr\rangle_{\mathrm{alg}}
 \subseteq A_*(N).
\]

\begin{lemma}\label{struct}
\begin{enumerate}
\renewcommand{\theenumi}{\roman{enumi}}
\renewcommand{\labelenumi}{\textup{(\theenumi)}}
\item\label{itm:hopf-quotients}
\resultbookmark[3]{Lemma}{struct}
The algebra \(H_*\) is free both as a left and as a right
\(B_*(N)\)-module. The map \(\pi_N\) induces isomorphisms
\[
 \frac{H_*}{B_{>0}(N)H_*}\cong A_*(N)\cong
 \frac{H_*}{H_*B_{>0}(N)}.
\]
\item\label{itm:hopf-pairing}
Multiplication in \(A_*(N)\) induces a perfect pairing
\[
 A_j(N)\otimes A_{t(N)-j}(N)
 \longrightarrow A_{t(N)}(N)\cong \F_p
 \qquad (0\le j\le t(N)).
\]
\item\label{itm:hopf-generators}
The algebra \(A_*(N)\) is free as a right \(C_*(N)\)-module.
Moreover, \(C_*(N)\) is the graded tensor product of truncated
polynomial algebras of height \(p\) on the even \(\xi_{\ell}\) and
exterior algebras on the odd \(\xi_{\ell}\). For \(p=2\) all the
generators have height two.
\end{enumerate}
\end{lemma}
\begin{proof}
We filter \(H_*\) by
\[
 \mathcal F_jH_*=(\mathcal F^{j+1}H^*)^\perp
 =((H^{>0})^{j+1})^\perp
\]
and equip \(B_*(N)\) and \(A_*(N)\) with the induced and
quotient filtrations, respectively.
The filtration of \(H_*\) is finite
in each internal degree, and \(\gr H_*\) is dual to \(\gr H^*\)
for the filtration by powers of \(H^{>0}\).
By Section~\ref{subsec:double-kernel}, the classes \(\bar x_{\ell}\)
of the \(x_{\ell}\) in \(\gr H^*\) are primitive.

Suppose that \(h_{\ell}=p^b\). For \(a+c<p^b\), the product of
the functionals dual to \(\bar x_{\ell}^a\) and \(\bar x_{\ell}^c\) is
\(\binom{a+c}{a}\) times the functional dual to \(\bar x_{\ell}^{a+c}\).
The coefficient is nonzero in \(\F_p\) precisely when the addition
of \(a\) and \(c\) in base \(p\) involves no carries. Thus the
graded dual of \(\F_p[\bar x_{\ell}]/(\bar x_{\ell}^{p^b})\) is a
tensor product of \(b\) truncated polynomial algebras of height
\(p\), with generators dual to \(\bar x_{\ell}^{p^i}\), \(0\le i<b\). The dual of an exterior factor is
again exterior. The tensor product of the dual factors with
\(|x_\ell|>N\) gives \(\gr B_*(N)\), while the tensor product
over \(|x_\ell|\le N\) gives \(\gr A_*(N)\).

\textup{(\ref{itm:hopf-quotients})}
Under the tensor product decomposition
\[
 \gr H_*\cong \gr B_*(N)\otimes\gr A_*(N),
\]
the elements \(1\otimes u\), where \(u\) ranges over the basis monomials
of \(\gr A_*(N)\), form a basis of \(\gr H_*\) both as a left and as
a right \(\gr B_*(N)\)-module. Choose a homogeneous lift of each
\(1\otimes u\) to \(H_*\). Induction on the filtration in each
internal degree shows that the lifts form a left and right
\(B_*(N)\)-basis of \(H_*\).
For \(h\in B_*(N)\), we have
\(\pi_N(h)=\varepsilon(h)1_{A_*(N)}\), so \(\pi_N\) induces
surjections from the two quotients in \textup{(\ref{itm:hopf-quotients})}
onto \(A_*(N)\). In each quotient the images of the lifts form a basis
of cardinality \(\dim\gr A_*(N)=\dim A_*(N)\).
Thus both surjections are isomorphisms.

\textup{(\ref{itm:hopf-pairing})}
For each basis monomial \(u\) in \(\gr A_*(N)\), there is a
unique basis monomial \(v\) such that \(uv\) spans the top component.
Thus multiplication pairs degrees \(j\) and \(t(N)-j\) perfectly in
\(\gr A_*(N)\). For \(0\ne z\in A_j(N)\), choose
\(w\in A_{t(N)-j}(N)\) lifting a monomial that pairs
nontrivially with the leading term of \(z\).
Then \(0\ne zw\in A_{t(N)}(N)\).
Since \(A_j(N)\) and \(A_{t(N)-j}(N)\) have equal dimension,
the pairing is perfect.

\textup{(\ref{itm:hopf-generators})}
Each \(\xi_{\ell}\) vanishes on products of positive-degree
elements of \(A^*(N)\) and is therefore primitive. The graded
commutators of the \(\xi_{\ell}\), the \(p\)-th powers of the even
\(\xi_{\ell}\) and the squares of the odd \(\xi_{\ell}\) are also
primitive. As in Section~\ref{sssec:borel}, the primitive
subspace of \(A_*(N)\) is dual to \(\QQ(A^*(N))\), which is
concentrated in degrees at most \(N\). The commutators and powers
vanish since \(|\xi_\ell|>N/2\) for every generator of \(C_*(N)\).

Fix an order on the \(\xi_{\ell}\) and consider ordered monomials
with exponents less than \(p\) on even generators and at most
one on odd generators. The leading terms of the \(\xi_\ell\) are dual to the
\(\bar x_\ell\) and generate distinct tensor factors of
\(\gr A_*(N)\). Thus the leading terms of the ordered monomials
are nonzero multiples of distinct basis monomials, proving
linear independence. As in \textup{(\ref{itm:hopf-quotients})},
homogeneous lifts of the monomials in the remaining tensor factors
of \(\gr A_*(N)\) form a right \(C_*(N)\)-basis of \(A_*(N)\).
\end{proof}

By Lemma~\ref{struct}\textup{(\ref{itm:hopf-generators})}, the classes
of the \(\xi_\ell\) form a basis of \(\QQ(C_*(N))\). Hence
\[
 \dim_{\F_p}\QQ(C_*(N))=Q_{\Omega X}(N)-Q_{\Omega X}(N/2).
\]

\subsection{Finite depth and Ext estimates}\label{subsec:finite-depth}
To prove \eqref{thin}, we use the finite depth of \(H_*\) to
choose a nonzero Ext class in a bidegree independent of \(N\).
Lemma~\ref{ext} shows that for some \(N_0\ge1\) the class
remains nonzero after the change of coefficients
\(\pi_{N_0}\colon H_*\to A_*(N_0)\).

Put
\[
 r=\operatorname{depth} H_*
 =\inf\{j\ge0:\Ext_{H_*}^j(\F_p,H_*)_s\ne0\text{ for some }s\in\Z\}.
\]
Here \(j\) and \(s\) denote the resolution and internal degrees,
respectively. For graded left modules, a homomorphism \(f\) of internal
degree \(s\) shifts degrees by \(s\) and satisfies \(f(av)=af(v)\)
with no sign. Resolution differentials have internal degree zero.
By \cite[Theorem~A]{FHLT}, \(r\) is finite.

Choose a graded free resolution \(P_\bullet\) of the trivial left
\(H_*\)-module \(\F_p\) with finitely many free generators in each
internal degree, for instance the normalized bar resolution.
Choose \(s_0\in\Z\) and a cocycle
\(\phi\colon P_r\to H_*\) of internal degree \(s_0\) representing a
nonzero class
\begin{equation}\label{depth}
 [\phi]\in\Ext_{H_*}^r(\F_p,H_*)_{s_0}.
\end{equation}

We regard \(A_*(N)\) as a left \(H_*\)-module via \(\pi_N\).
Let \(W(N)\) be the cochain complex with
\[
 W^j(N)=\bigoplus_s\Hom_{H_*}(P_j,A_*(N))_s.
\]
On both \(\Hom_{H_*}(P_\bullet,H_*)\) and \(W(N)\), we write
\(\partial\) for the cochain differential given in degree \(j\)
by precomposition with the resolution differential \(P_{j+1}\to P_j\).
Thus \(H^j(W(N))_s\cong\Ext_{H_*}^j(\F_p,A_*(N))_s\).

\begin{lemma}\label{ext}
\resultbookmark[3]{Lemma}{ext}
For some integer \(N_0\ge1\), the class
\([\pi_{N_0}\circ\phi]\in H^r(W(N_0))_{s_0}\) is nonzero.
\end{lemma}
\begin{proof}
For \(j\le N\), restriction \(\pi_N\colon H_j\to A_j(N)\)
is an isomorphism since \(A^j(N)=H^j\).
If \(r=0\), choose a homogeneous \(v\in P_0\) with \(\phi(v)\ne0\).
Then \((\pi_{N_0}\circ\phi)(v)\ne0\) for \(N_0>|v|+s_0\).

Suppose that \(r>0\) and that \(\pi_N\circ\phi\) is a coboundary
for every \(N\). Fix homogeneous free bases of \(P_r\) and \(P_{r-1}\).
We seek an \(H_*\)-linear map \(\psi\colon P_{r-1}\to H_*\)
of internal degree \(s_0\) with \(\partial\psi=\phi\).
For each basis element \(v\) of \(P_r\), the equation
\[
 (\partial\psi)(v)=\phi(v)
\]
involves only finitely many of the unknowns \(\psi(u)\), where
\(u\) ranges over the basis of \(P_{r-1}\). Each equation thus
defines a closed subset of the product \(\prod_u H_{|u|+s_0}\)
of finite discrete spaces.

For any finite subsystem, choose \(N\) larger than all degrees
\(|u|+s_0\) and \(|v|+s_0\) occurring in the equations.
Write \(\pi_N\circ\phi=\partial\psi_N\) with \(\psi_N\in W^{r-1}(N)_{s_0}\).
For each unknown \(\psi(u)\) in the finite subsystem, take the unique lift of \(\psi_N(u)\)
to \(H_{|u|+s_0}\). Injectivity of \(\pi_N\) in degrees \(|v|+s_0\)
shows that the lifts solve the finite subsystem.
Compactness of \(\prod_u H_{|u|+s_0}\) now gives a solution of
\(\partial\psi=\phi\), contrary to \([\phi]\ne0\) in \eqref{depth}.
\end{proof}

Put
\[
 M(N)=\bigoplus_{\substack{0\le j\le r\\s\ge s_0}}H^j(W(N))_s.
\]
The right action \((f\cdot a)(v)=f(v)a\) of \(A_*(N)\) on
\(W(N)\) commutes with \(\partial\). Since \(A_*(N)\) is concentrated
in nonnegative degrees, the induced action on cohomology preserves \(M(N)\).

\begin{lemma}\label{lem:ext-dimension}
\resultbookmark[3]{Lemma}{lem:ext-dimension}
For every integer \(N\ge1\), we have
\begin{equation}\label{extbound}
 \dim M(N)\le \bigl(1+nQ_{\Omega X}(t(N)+|s_0|)\bigr)^r.
\end{equation}
\end{lemma}
\begin{proof}
Let
\(\operatorname{tr}\colon A_*(N)\to A_{t(N)}(N)\cong\F_p\)
be the projection onto the top component followed by a fixed isomorphism.

\emph{Step~1. Reduction to \(\Tor\) over \(B_*(N)\).}
By Lemma~\ref{struct}\textup{(\ref{itm:hopf-quotients})}, every
\(B_*(N)\)-linear map \(H_*\to\F_p\) factors uniquely through \(\pi_N\).
It follows from the perfect pairing in
Lemma~\ref{struct}\textup{(\ref{itm:hopf-pairing})} that the map
\[
 z\longmapsto\big(h\longmapsto
                 \operatorname{tr}(\pi_N(h)z)\big)
\]
is an \(H_*\)-linear isomorphism of internal degree \(-t(N)\)
from \(A_*(N)\) to the coinduced module
\(\Hom_{B_*(N)}(H_*,\F_p)\), where the \(H_*\)-action is given
by \((h\cdot f)(u)=f(uh)\).
For \(z\in A_j(N)\), the functional
\(h\mapsto\operatorname{tr}(\pi_N(h)z)\) vanishes outside degree
\(t(N)-j\) and hence has internal degree \(j-t(N)\).

Since \(H_*\) is free as a left \(B_*(N)\)-module by
Lemma~\ref{struct}\textup{(\ref{itm:hopf-quotients})}, \(P_\bullet\)
remains a free resolution of \(\F_p\) over \(B_*(N)\).
For each \(s\), the adjunction between restriction and
coinduction gives an isomorphism of cochain complexes
\[
 \Hom_{H_*}(P_\bullet,A_*(N))_s
 \xrightarrow{\ \cong\ }\Hom_{B_*(N)}(P_\bullet,\F_p)_{s-t(N)},
 \qquad f\longmapsto\operatorname{tr}\circ f.
\]
Taking cohomology and using degreewise duality, we obtain
\[
 H^j(W(N))_s
 \cong\Ext^j_{B_*(N)}(\F_p,\F_p)_{s-t(N)}
 \cong\bigl(\Tor^{B_*(N)}_j(\F_p,\F_p)_{t(N)-s}\bigr)^\#.
\]
Since \(\Tor^{B_*(N)}_j(\F_p,\F_p)\) is concentrated in
nonnegative internal degrees, the substitution \(u=t(N)-s\) gives
\[
 \dim M(N)=\sum_{j=0}^{r}\sum_{u=0}^{t(N)-s_0}
              \dim\Tor^{B_*(N)}_j(\F_p,\F_p)_u.
\]

\emph{Step~2. Estimates for the \(\Tor\) groups.}
Filter the normalized bar complex of \(B_*(N)\) by the
sum of the filtration degrees of the tensor factors, using the
filtration in the proof of Lemma~\ref{struct}. The associated
graded complex is the normalized bar complex of \(\gr B_*(N)\).
Since the filtration is finite in each internal degree, the
spectral sequence gives
\[
 \dim\Tor^{B_*(N)}_j(\F_p,\F_p)_u\le\dim\Tor^{\gr B_*(N)}_j(\F_p,\F_p)_u.
\]
We resolve \(\F_p\) over \(\gr B_*(N)\) by taking the tensor
product over \(\F_p\) of the free resolutions for the factors
\(\F_p[y]/(y^h)\). For each factor we use one generator in each
resolution degree, with differentials alternating between
multiplication by \(y\) and by \(y^{h-1}\). Each generator in positive
resolution degree has internal degree at least \(|y|\).

A generator of the tensor product resolution in bidegree \((j,u)\)
with \(j\le r\) and \(u\le t(N)-s_0\) has positive resolution degree
in at most \(j\) factors, all with \(|y|\le u\le t(N)+|s_0|\).
By \eqref{eq:uniform-power} and the decomposition of
\(\gr B_*(N)\) in the proof of Lemma~\ref{struct}, each
\(x_\ell\) with \(|x_\ell|>N\) contributes at most \(n\) factors.
The generator \(y\) of each such factor is dual to \(\bar x_\ell^{p^i}\)
for some \(i\ge0\), so \(|y|=p^i|x_\ell|\ge |x_\ell|\). Hence at most
\(nQ_{\Omega X}(t(N)+|s_0|)\) factors satisfy \(|y|\le t(N)+|s_0|\).
For any fixed set of \(k\le r\) factors, there are
\(\binom{r}{k}\) ways to assign positive resolution degrees
with sum at most \(r\). Summing over all choices of \(k\) factors and over \(0\le k\le r\), we obtain
\[
 \dim M(N)\le
 \sum_{k=0}^r \binom{nQ_{\Omega X}(t(N)+|s_0|)}{k}\binom{r}{k}.
\]
The estimate \eqref{extbound} follows from \(\binom{m}{k}\le m^k\)
for \(1\le k\le r\) and the binomial theorem.
\end{proof}

\subsection{A Koszul argument and the proof of Theorem~\ref*{main}}\label{subsec:koszul}

Fix a homogeneous basis of \(P_j\) over \(H_*\).
For \(f\in W^j(N)_s\) and any basis element \(v\), we have
\(f(v)=0\) unless \(-s\le |v|\le t(N)-s\).
By the choice of \(P_\bullet\), only finitely many basis elements
satisfy the inequalities. Evaluation on the basis therefore
identifies \(W^j(N)\) with a direct sum of degree shifts of \(A_*(N)\).
By Lemma~\ref{struct}\textup{(\ref{itm:hopf-generators})},
\(W^j(N)\) is free as a right \(C_*(N)\)-module.

Fix \(N_0\) as in Lemma~\ref{ext} and let \(N>2N_0\).
No basis monomial of \(A^*(N_0)\) involves an \(x_\ell\) with
\(|x_\ell|>N/2\). Hence each generator \(\xi_\ell\) of \(C_*(N)\)
vanishes on \(A^*(N_0)\) by definition (Section~\ref{subsec:quotients}).
The restriction map \(A_*(N)\to A_*(N_0)\) therefore kills \(C_{>0}(N)\)
and induces a cochain map \(W(N)\to W(N_0)\) that factors through
\(W(N)/W(N)C_{>0}(N)\). Passing to cohomology gives
\begin{equation}\label{eq:quotient-factorization}
 H^r(W(N))_{s_0}\longrightarrow H^r\bigl(W(N)/W(N)C_{>0}(N)\bigr)_{s_0}
          \longrightarrow H^r(W(N_0))_{s_0}.
\end{equation}
By Lemma~\ref{ext}, the composite in \eqref{eq:quotient-factorization}
sends \([\pi_N\circ\phi]\) to \([\pi_{N_0}\circ\phi]\ne0\).

\begin{lemma}\label{koszul}
\resultbookmark[3]{Lemma}{koszul}
Fix integers \(r\ge0\) and \(s_0\).
Let $D_1,\ldots,D_{r+1}$ be finite-dimensional connected
graded-commutative $\F_p$-algebras.
Set \(C=\bigotimes_{i=1}^{r+1}D_i\).
Let \((W,\partial)\) be a cochain complex of graded free right
\(C\)-modules with \(W^j=0\) for \(j<0\).
Assume that \(\partial\) is \(C\)-linear and has internal degree zero.
Suppose there are homogeneous elements \(b_{it}\in D_i\)
of positive even degree, \(1\le i,t\le r+1\), such that
\[
 a_i=\prod_{v=1}^{r+1}b_{iv}\ne0
 \quad\text{for each }i,\qquad
 \left(\bigoplus_{0\le j\le r,\ s\ge s_0}H^j(W)_s\right)b_{it}=0
 \quad\text{for each }i,t.
\]
Then the quotient map induces the zero map
\(H^r(W)_{s_0}\to H^r(W/WC_{>0})_{s_0}\).
\end{lemma}

\begin{proof}
Let \(z\in W^r_{s_0}\) be a cocycle.
Since the \(a_i\) have even degree, they are central in \(C\).
For each \(q\), take the Koszul cochain complex of Section~\ref{subsec:em-estimates}
on \(a_1,\ldots,a_{r+1}\) with coefficients in \(W^q\).
By \eqref{eq:koszul-differential} and the \(C\)-linearity of \(\partial\),
we have \(\partial\delta=\delta\partial\).

\emph{Step~1. Construction of the cochains.}
We seek Koszul cochains \(\mathbf{z}_j\) with
coefficients in \(W^{r-j}\), \(0\le j\le r\), such that
\begin{equation}\label{stair}
 \mathbf{z}_0=z,\qquad \delta \mathbf{z}_{j-1}=\partial \mathbf{z}_j\quad(1\le j\le r),
 \qquad \delta \mathbf{z}_r=0.
\end{equation}

For \(0\le t\le r+1\), put \(a_i^{(t)}=\prod_{v=1}^t b_{iv}\) and
let \(\delta^{(t)}\) be the Koszul differential on
\(a_1^{(t)},\ldots,a_{r+1}^{(t)}\).
Thus \(a_i^{(0)}=1\) and \(\delta^{(r+1)}=\delta\).
Starting with \(\mathbf{z}_0^{(0)}=z\), we proceed by induction on \(t\).
For \(1\le t\le r+1\), put
\[
 z_I^{(t)}=z_I^{(t-1)}\prod_{i\in I} b_{it}
 \qquad (|I|<t).
\]
For \(1\le j\le t\) and \(|J|=j\), \eqref{eq:koszul-differential} gives
\[
 (\delta^{(t)}\mathbf{z}_{j-1}^{(t)})_J
 =(\delta^{(t-1)}\mathbf{z}_{j-1}^{(t-1)})_J\prod_{i\in J}b_{it}.
\]
For \(1\le j<t\), induction and the \(C\)-linearity of
\(\partial\) now give
\(\delta^{(t)}\mathbf{z}_{j-1}^{(t)}=\partial\mathbf{z}_j^{(t)}\).

For \(|J|=t\), the component
\((\delta^{(t-1)}\mathbf{z}_{t-1}^{(t-1)})_J\) is a
\(\partial\)-cocycle of cochain degree \(r-t+1\) and internal
degree \(s_0+\sum_{i\in J}|a_i^{(t-1)}|\ge s_0\).
For \(t=1\) the component equals \(z\). For \(t>1\) the cocycle
condition follows from
\(\partial\mathbf{z}_{t-1}^{(t-1)}=\delta^{(t-1)}\mathbf{z}_{t-2}^{(t-1)}\)
and \((\delta^{(t-1)})^2=0\). Since \(0\le r-t+1\le r\), each \(b_{it}\)
with \(i\in J\) annihilates the class of the cocycle. Hence
\((\delta^{(t)}\mathbf{z}_{t-1}^{(t)})_J\) is a
\(\partial\)-coboundary.
For $t\le r$, choose $z_J^{(t)}\in W^{r-t}$ of internal degree
$s_0+\sum_{i\in J}|a_i^{(t)}|$ such that
$\partial z_J^{(t)}=(\delta^{(t)}\mathbf{z}_{t-1}^{(t)})_J$.
For $t=r+1$, $\delta \mathbf{z}_r^{(r+1)}$ is a
\(\partial\)-coboundary in $W^0$ and hence vanishes.
Taking \(\mathbf{z}_j=\mathbf{z}_j^{(r+1)}\) gives \eqref{stair}.

\emph{Step~2. Specialization and descending induction.}
We show that \(z\) becomes a \(\partial\)-coboundary in
\(W/WC_{>0}\). We may disregard the internal grading since projection
onto internal degree \(s_0\) commutes with \(\partial\).

We start with \eqref{stair} for \(k=r+1\). For each \(k\),
we write \(\delta\) for
the Koszul differential on \(a_1,\ldots,a_k\). In cochain degree \(q\),
the coefficient module is \(W^q/\sum_{i=k+1}^{r+1}W^q(D_i)_{>0}\).
For \(1\le k\le r+1\), we require cochains
\(\mathbf{z}_j\) of Koszul degree \(j\) and cochain degree
\(r-j\), \(0\le j<k\), such that \(\mathbf{z}_0\) represents
the image of \([z]\) in
\(H^r(W/\sum_{i=k+1}^{r+1}W(D_i)_{>0})\) and
\[
 \delta\mathbf{z}_{j-1}=\partial\mathbf{z}_j
 \quad(1\le j<k),\qquad \delta\mathbf{z}_{k-1}=0.
\]

To pass from \(k\) to \(k-1\), we \emph{specialize} by
omitting the components indexed by subsets containing \(k\)
and applying to each remaining component the quotient map
\[
 \frac{W^q}{\displaystyle\sum_{i=k+1}^{r+1}W^q(D_i)_{>0}}
 \longrightarrow
 \frac{W^q}{\displaystyle\sum_{i=k}^{r+1}W^q(D_i)_{>0}}
\]
induced by the augmentation \(D_k\to\F_p\).
Specialization, denoted by a bar, commutes with \(\delta\) by
\eqref{eq:koszul-differential} and with \(\partial\) by \(C\)-linearity.

Since \(W^q\) is free over \(C\), the coefficient module is free
over \(D_1\otimes\cdots\otimes D_{k}\). Thus the Koszul complex is
a direct sum of copies of the tensor product over \(\F_p\) of the
complexes \(D_i\xrightarrow{a_i}D_i\), \(1\le i\le k\).
On the factor \(D_{k}\xrightarrow{a_{k}}D_{k}\), specialization is zero
in degree one. In degree zero the augmentation vanishes on
\(\ann_{D_{k}}(a_{k})\), since \(a_{k}\ne0\) and every element outside
the nilpotent ideal \((D_{k})_{>0}\) is a unit. By the K\"unneth formula,
specialization therefore induces the zero map on Koszul cohomology.

For \(k>1\), the \(\delta\)-cocycle \(\mathbf{z}_{k-1}\) thus
specializes to a coboundary
\(\bar{\mathbf{z}}_{k-1}=\delta\mathbf{y}_{k-2}\).
Since \(\partial\delta=\delta\partial\), we obtain
\[
 \delta(\bar{\mathbf{z}}_{k-2}-\partial \mathbf{y}_{k-2})=
 \partial\bar{\mathbf{z}}_{k-1}-\partial\delta \mathbf{y}_{k-2}=0.
\]
Since \(\partial^2=0\), subtracting \(\partial\mathbf{y}_{k-2}\)
from \(\bar{\mathbf{z}}_{k-2}\) preserves the relations
\(\delta\bar{\mathbf{z}}_{j-1}=\partial\bar{\mathbf{z}}_j\)
for \(1\le j\le k-2\).
For \(k=2\), the corrected cochain
\(\bar{\mathbf{z}}_0-\partial\mathbf{y}_0\) still represents
the image of \([z]\).

For \(k=1\) (the initial case if \(r=0\)), the last
specialization sends the \(\delta\)-cocycle \(\mathbf{z}_0\)
to zero, since there are no nonzero Koszul coboundaries in degree
zero. Hence the image of \([z]\) in \(H^r(W/WC_{>0})_{s_0}\) vanishes.
\end{proof}

\begin{proof}[Proof of Proposition~\ref{three}]
\proofbookmark[3]{Proposition}{three}
Fix \(N>2N_0\), where \(N_0\) is as in Lemma~\ref{ext}.
Distribute the generators \(\xi_\ell\) of \(C_*(N)\) among \((r+1)^2\)
possibly empty sets whose sizes differ by at most one.
Let \(u\) be the minimum size.
Index the sets by the pairs \((i,t)\) in Lemma~\ref{koszul}.
Let \(D_i\) be the subalgebra of \(C_*(N)\) generated by the union of the
sets with first index \(i\). Then \(C_*(N)=\bigotimes_{i=1}^{r+1}D_i\).

We claim that
\[
 2^{u-1}\le 1+\bigl(\dim M(N)\bigr)^2.
\]
Indeed, by Lemma~\ref{struct}\textup{(\ref{itm:hopf-generators})},
each set of generators yields at least \(2^u\) linearly independent
squarefree monomials. If all the generators in a set have even degree,
so do all the monomials. Otherwise, pairing monomials that differ
by a fixed odd generator shows that exactly half have even degree.
Excluding the unit leaves at least \(2^{u-1}-1\) monomials of
positive even degree.

Suppose, to the contrary, that
\[
 2^{u-1}-1>(\dim M(N))^2=\dim\operatorname{End}_{\F_p}(M(N)).
\]
For each pair \((i,t)\), the squarefree monomials of positive even
degree in the corresponding generators induce linearly dependent
endomorphisms of \(M(N)\). Choose a nonzero linear combination
\(b_{it}\) of the monomials such that \(M(N)b_{it}=0\).
Since the action on \(M(N)\) is graded, each homogeneous component
of \(b_{it}\) also annihilates \(M(N)\). We may therefore replace
\(b_{it}\) by any nonzero homogeneous component.
For fixed \(i\), the elements \(b_{it}\) involve disjoint sets
of generators of \(D_i\). Hence \(\prod_t b_{it}\ne0\) by the
tensor product decomposition in Lemma~\ref{struct}\textup{(\ref{itm:hopf-generators})}.

We apply Lemma~\ref{koszul} with \(C=C_*(N)\) and \(W=W(N)\), so that
the direct sum in the hypothesis is \(M(N)\). The first map in \eqref{eq:quotient-factorization}
therefore vanishes, so \([\pi_{N_0}\circ\phi]=0\), contrary to
Lemma~\ref{ext}.

Since \(r\) is fixed, the claim gives
\[
 Q_{\Omega X}(N)-Q_{\Omega X}(N/2)
 =\dim\QQ(C_*(N))<(r+1)^2(u+1)
 =O(\log(2+\dim M(N))).
\]

If \(Q_{\Omega X}\) is polynomially bounded, then so is \(\dim M(N)\)
by \eqref{eq:top-degree} and \eqref{extbound}. Thus \eqref{thin}
holds, completing the proof by the reduction in Section~\ref{subsec:dyadic}.
\end{proof}

\begin{proof}[Proof of Theorem~\ref{main}]
\proofbookmark[3]{Theorem}{main}
By Section~\ref{subsec:main-reduction}, it remains to prove
\(\textup{(\ref{itm:log-growth})}\Rightarrow
\textup{(\ref{itm:based-growth})}\) for a finite \(2\)-connected
CW complex \(X\). Under \textup{(\ref{itm:log-growth})},
Propositions~\ref{prop:double} and~\ref{two} imply that \(Q_{\Omega X}\)
is polynomially bounded. Proposition~\ref{three} then gives
\textup{(\ref{itm:based-growth})}.
\end{proof}

\medskip
\noindent
\textbf{Acknowledgements.}
Both authors were partially supported by the National Natural Science
Foundation of China (NSFC) under grants 12631007 and 12271268.
H.~Duan was also supported by the NSFC under grant
12361141812 and by the Natural Science Foundation of Tianjin
(25JCZDJC01030).

\medskip
\noindent
\textbf{Use of generative AI.}
The authors proved Theorem~\ref{thm:main} without AI assistance,
settling the case of Theorem~\ref{thm:integral} in which \(\pi_2(M)\)
is finite and nontrivial.
During extensive discussions with the authors, OpenAI's ChatGPT
(GPT-6.2 Astra and GPT-6.3 Astra) explored a wide range of approaches
and ultimately developed key arguments for the remaining cases,
particularly for the proof of Theorem~\ref{main} and the deduction
of Theorem~\ref{thm:ordinary} from it.
ChatGPT was also used to locate relevant references and correct imprecise wording.
The authors take full responsibility for the content of this paper.

\begingroup
\hypersetup{hidelinks}
\renewcommand{\baselinestretch}{1}

\endgroup

\begin{thebibliography}{FHLT89}
\raggedright

\bibitem[AFO17]{AFO}
P. Albers, U. Frauenfelder, and A. Oancea,
\emph{Local systems on the free loop space and finiteness of the
Hofer--Zehnder capacity},
Math. Ann. 367 (2017), 1403--1428.
\doi{10.1007/s00208-016-1401-6}.

\bibitem[BaH84]{BH}
V. Bangert and N. Hingston,
\emph{Closed geodesics on
manifolds with infinite abelian fundamental group},
J. Differential Geom. 19 (1984), 277--282.
\doi{10.4310/jdg/1214438679}.

\bibitem[BCEL25]{BCEL}
Y. Barnea, R. Camina, M. Ershov, and M. L. Lewis,
\emph{On groups that can be covered by conjugates of finitely many cyclic or
procyclic subgroups},
Math. Ann. 392 (2025), 1747--1779.
\doi{10.1007/s00208-025-03119-4}.

\bibitem[BiJ11]{BJ}
L. Biliotti and M. A. Javaloyes,
\emph{\(t\)-periodic light rays in conformally stationary spacetimes via Finsler geometry},
Houston J. Math. 37 (2011), 127--146.

\bibitem[CDZ26a]{CDZ}
Z. Chen, S. Deng, and H. Zhang,
\emph{Infinitely many closed geodesic images on simply connected compact rank-one symmetric spaces},
\href{https://arxiv.org/pdf/2610.21054v2}{arXiv:2610.21054v2} (2026).

\bibitem[CDZ26b]{CDZfinite}
Z. Chen, S. Deng, and H. Zhang,
\emph{Infinitely many closed geodesics on manifolds with finite fundamental group},
\arxiv{2612.19995v1} (2026).

\bibitem[Cla65]{Cl}
A. Clark,
\emph{Homotopy commutativity and the Moore spectral sequence},
\href{https://msp.org/pjm/1965/15-1/pjm-v15-n1-p09-p.pdf}{Pacific J. Math. 15 (1965), 65--74}.

\bibitem[CoM25]{CM}
G. Contreras and M. Mazzucchelli,
\emph{Closed geodesics
and the first Betti number},
Proc. Lond. Math. Soc. (3) 131 (2025), e70085.
\doi{10.1112/plms.70085}.

\bibitem[FHLT89]{FHLT}
Y. F\'elix, S. Halperin, J.-M. Lemaire, and J.-C. Thomas,
\emph{Mod-\(p\) loop space homology},
Invent. Math. 95 (1989), 247--262.

\bibitem[FHT93]{FHT}
Y. F\'elix, S. Halperin, and J.-C. Thomas,
\emph{Elliptic spaces II},
\href{https://www.e-periodica.ch/cntmng?pid=ens-001:1993:39::9}{Enseign. Math. (2) 39 (1993), 25--32}.

\bibitem[FHT03]{FHT03}
Y. F\'elix, S. Halperin, and J.-C. Thomas,
\emph{Graded Lie algebras with finite polydepth},
Ann. Sci. \'Ecole Norm. Sup. (4) 36 (2003), 793--804.
\doi{10.1016/j.ansens.2003.01.002}.

\bibitem[Fet52]{Fet}
A. I. Fet,
\emph{Variational problems on closed manifolds},
\href{https://www.mathnet.ru/eng/sm5432}{Mat. Sb. (N.S.) 30(72)
(1952), 271--316} (in Russian).

\bibitem[FLS15]{FLS}
U. Frauenfelder, C. Labrousse, and F. Schlenk,
\emph{Slow volume growth for Reeb flows on spherizations and contact Bott--Samelson theorems},
J. Topol. Anal. 7 (2015), 407--451.
\doi{10.1142/S1793525315500168}.

\bibitem[GrM69]{GM}
D. Gromoll and W. Meyer,
\emph{Periodic geodesics on compact
Riemannian manifolds},
J. Differential Geom. 3 (1969), 493--510.
\doi{10.4310/jdg/1214429070}.

\bibitem[GHLL26]{GHLL}
Y. Guo, R. Huang, J. Liu, and Y. Liu,
\emph{Exponential growth in the homology of free loop spaces},
\arxiv{2612.37517v1} (2026).

\bibitem[Hal92]{Hal92}
S. Halperin,
\emph{Universal enveloping algebras and loop space homology},
J. Pure Appl. Algebra 83 (1992), 237--282.
\doi{10.1016/0022-4049(92)90046-I}.

\bibitem[HaV91]{HV}
S. Halperin and M. Vigu\'e-Poirrier,
\emph{The homology of a
free loop space},
Pacific J. Math. 147 (1991), 311--324.
\doi{10.2140/pjm.1991.147.311}.

\bibitem[Hat04]{Hat}
A. Hatcher,
\emph{Spectral Sequences in Algebraic Topology},
Chapter~1, \href{https://pi.math.cornell.edu/~hatcher/SSAT/SSch1.pdf}
{\emph{The Serre Spectral Sequence}}, 2004.

\bibitem[HeL24]{HL}
G. Heuts and M. Land,
\emph{Formality of \(\mathbb E_n\)-algebras and cochains on spheres},
\arxiv{2407.00790v2} (2024).

\bibitem[Ike05]{Ikenaga}
B. Ikenaga,
\emph{Almost cyclic groups},
\href{https://arxiv.org/abs/math/0511400}{arXiv:math/0511400} (2005).

\bibitem[JoM16]{JM}
J. D. S. Jones and J. McCleary,
\emph{String homology, and
closed geodesics on manifolds which are elliptic spaces},
Algebr. Geom. Topol. 16 (2016), 2677--2690.
\doi{10.2140/agt.2016.16.2677}.

\bibitem[Kan75]{Kane}
R. Kane,
\emph{On loop spaces without \(p\) torsion},
\href{https://msp.org/pjm/1975/60-1/pjm-v60-n1-p18-p.pdf}{Pacific J. Math. 60 (1975), 189--201}.

\bibitem[Kat73]{Katok}
A. B. Katok,
\emph{Ergodic perturbations of degenerate
integrable Hamiltonian systems},
Math. USSR-Izv. 7 (1973), 535--571.
\doi{10.1070/IM1973v007n03ABEH001958}.

\bibitem[Kli78]{Kli}
W. Klingenberg,
\emph{Lectures on Closed Geodesics},
Grundlehren der mathematischen Wissenschaften, vol.~230,
Springer-Verlag, Berlin, 1978.
\doi{10.1007/978-3-642-61881-9}.

\bibitem[Kra77]{Kr}
D. Kraines,
\emph{The kernel of the loop suspension map},
Illinois J. Math. 21 (1977), 91--108.
\doi{10.1215/ijm/1256049505}.

\bibitem[Lam01]{Lambrechts}
P. Lambrechts,
\emph{The Betti numbers of the free
loop space of a connected sum},
J. London Math. Soc. (2) 64 (2001), 205--228.
\doi{10.1017/S0024610701002198}.

\bibitem[Lu16]{Lu}
G. Lu,
\emph{Splitting lemmas for the Finsler energy functional
on the space of \(H^1\)-curves},
Proc. Lond. Math. Soc. (3) 113 (2016), 24--76.
\doi{10.1112/plms/pdw022}.

\bibitem[Lur17]{HA}
J.~Lurie, \href{https://www.math.ias.edu/~lurie/papers/HA.pdf}
{\emph{Higher Algebra}},  preprint, 2017.

\bibitem[LyF51]{LF}
L. A. Lyusternik and A. I. Fet,
\emph{Variational problems
on closed manifolds},
Dokl. Akad. Nauk SSSR (N.S.) 81 (1951),
17--18 (in Russian).

\bibitem[McZ87]{MZ}
J. McCleary and W. Ziller,
\emph{On the free loop space
of homogeneous spaces},
Amer. J. Math. 109 (1987), 765--781.
\doi{10.2307/2374612}.

\bibitem[McZ91]{MZcorr}
J. McCleary and W. Ziller,
\emph{Corrections to
\textquotedblleft On the free loop space of homogeneous spaces\textquotedblright},
Amer. J. Math. 113 (1991), 375--377.
\doi{10.2307/2374911}.

\bibitem[McL12]{McLean}
M. McLean,
\emph{Local Floer homology and infinitely many simple Reeb orbits},
Algebr. Geom. Topol. 12 (2012), 1901--1923.
\doi{10.2140/agt.2012.12.1901}.

\bibitem[Mil56]{Milnor1956}
J. Milnor,
\emph{On manifolds homeomorphic to the \(7\)-sphere},
Ann. of Math. (2) 64 (1956), 399--405.
\doi{10.2307/1969983}.

\bibitem[MiM65]{MM}
J.~W.~Milnor and J.~C.~Moore,
\emph{On the structure of Hopf algebras},
Ann. of Math. (2) 81 (1965), 211--264.
\doi{10.2307/1970615}.

\bibitem[NdT10]{NT}
B. Ndombol and J.-C. Thomas,
\emph{A contribution to the closed
geodesic problem},
J. Pure Appl. Algebra 214 (2010), 937--949.
\doi{10.1016/j.jpaa.2009.09.003}.

\bibitem[NeS24]{NS}
F. Neumann and M. Szymik,
\emph{Preludes to the Eilenberg--Moore and the Leray--Serre
spectral sequences},
Doc. Math. 29 (2024), 1319--1339.
\doi{10.4171/DM/978}.

\bibitem[Ope26]{OpenAI}
OpenAI,
\href{https://github.com/openai/math/tree/main/preprints/Infinitely-many-closed-geodesic-images-on-every-Riemannian-sphere-September-24-2026}{\emph{Infinitely many closed geodesic images on every Riemannian sphere}},
preprint, September 2026.

\bibitem[Rad92]{RadM}
H.-B. Rademacher,
\href{https://www.math.uni-leipzig.de/~rademacher/Paper/Rademacher_Habil.pdf}{\emph{Morse-Theorie und geschlossene Geod\"atische}},
Bonner Mathematische Schriften 229 (1992).

\bibitem[Rad94]{RadFR}
H.-B. Rademacher,
\emph{The Fadell--Rabinowitz index and
closed geodesics},
J. London Math. Soc. (2) 50 (1994), 609--624.
\doi{10.1112/jlms/50.3.609}.

\bibitem[RaT22a]{RT3}
H.-B. Rademacher and I. A. Taimanov,
\emph{Closed
geodesics on connected sums and \(3\)-manifolds},
J. Differential Geom. 120 (2022), 557--573.
\doi{10.4310/jdg/1649953350}.

\bibitem[RaT22b]{RTgeneric}
H.-B. Rademacher and I. A. Taimanov,
\emph{The second closed geodesic, the fundamental group, and generic Finsler metrics},
Math. Z. 302 (2022), 629--640.
\doi{10.1007/s00209-022-03062-z}.

\bibitem[Rit09]{Rit}
A. F. Ritter,
\emph{Novikov-symplectic cohomology and exact Lagrangian embeddings},
Geom. Topol. 13 (2009), 943--978.
\doi{10.2140/gt.2009.13.943}.

\bibitem[San11]{San}
S. Saneblidze,
\emph{On the homology theory of the closed
geodesic problem},
\href{https://www.viam.science.tsu.ge/enl_ses/vol25/saneblidze.pdf}
{Rep. Enlarged Sess. Semin. I. Vekua Inst. Appl. Math. 25 (2011), 113--116}.
Expanded version, \href{https://arxiv.org/abs/1110.5233v2}{arXiv:1110.5233v2}.

\bibitem[ShZ26]{SZ}
E. Shelukhin and J. Zhang,
\emph{Remark on non-contractible
closed geodesics and homotopy groups},
\href{https://arxiv.org/abs/2307.13877v2}{arXiv:2307.13877v2} (2026).

\bibitem[Tai93]{Taimanov}
I. A. Taimanov,
\emph{Closed geodesics on non-simply-connected manifolds},
Siberian Math. J. 34 (1993), 1154--1160.
\doi{10.1007/BF00973480}.

\bibitem[Vig84]{VPgrowth}
M. Vigu\'e-Poirrier,
\emph{Homotopie rationnelle et croissance du nombre de
g\'eod\'esiques ferm\'ees},
Ann. Sci. \'Ecole Norm. Sup. (4) 17 (1984), 413--431.
\doi{10.24033/asens.1477}.

\bibitem[ViS76]{VS}
M. Vigu\'e-Poirrier and D. Sullivan,
\emph{The homology theory
of the closed geodesic problem},
J. Differential Geom. 11 (1976), 633--644.
\doi{10.4310/jdg/1214433729}.

\bibitem[PuW19]{vPW}
T. von Puttkamer and X. Wu,
\emph{Linear groups, conjugacy growth, and classifying spaces for families of subgroups},
Int. Math. Res. Not. IMRN (2019), no.~10, 3130--3168.
\doi{10.1093/imrn/rnx215}.

\bibitem[Wan20]{Wang}
W. Wang,
\emph{Two closed geodesics on compact bumpy
Finsler manifolds},
Asian J. Math.
24 (2020), 985--994.
\doi{10.4310/AJM.2020.v24.n6.a2}.

\bibitem[Wan26]{YiWang}
Y. Wang, \emph{A solution to the closed geodesic problem for simply
connected manifolds}, \arxiv{2612.26942v1} (2026).

\bibitem[Wat83]{Watanabe}
T. Watanabe,
\emph{An application of the iterated loop space theory to
cohomology suspensions},
Osaka J. Math. 20 (1983), 399--438.
\doi{10.18910/10918}.

\bibitem[Wei94]{Weibel}
C. A. Weibel,
\emph{An Introduction to Homological Algebra},
Cambridge Studies in Advanced Mathematics 38,
Cambridge University Press, Cambridge, 1994.
\doi{10.1017/CBO9781139644136}.

\bibitem[Zil83]{Ziller}
W. Ziller,
\emph{Geometry of the Katok examples},
Ergodic Theory Dynam. Systems 3 (1983), 135--157.
\doi{10.1017/S0143385700001851}.

\end{thebibliography}
\end{document}